\documentclass[10pt,a4paper,reqno]{amsart}
\usepackage[T1]{fontenc}
\usepackage[utf8]{inputenc}
\usepackage{lmodern,amsmath,amssymb,mathtools,amsthm,bm,mathrsfs}
\usepackage{microtype,enumitem,booktabs,array,longtable,geometry}
\usepackage{xcolor}
\usepackage[font=small,labelfont=bf,labelsep=period,skip=6pt]{caption}
\microtypesetup{protrusion=true,expansion=true}
\usepackage{tikz,pgfplots}
\usepackage{tabularx,float,flafter,needspace}
\usetikzlibrary{arrows.meta,positioning,calc}
\pgfplotsset{compat=1.18}
\tikzset{
 every picture/.style={line width=.65pt,font=\small},
 thin/.style={line width=.55pt},
 thick/.style={line width=.95pt}
}
\pgfplotsset{every axis/.append style={
 tick label style={font=\small},
 label style={font=\small},
 axis line style={line width=.65pt},
 major tick style={line width=.65pt}
}}
\usepackage[hidelinks]{hyperref}
\hypersetup{pdftitle={Partial collisions and Morse index in the gravitational N-body problem},pdfauthor={Xijun Hu; Alessandro Portaluri; Li Wu},pdfkeywords={partial collision, Morse index, Maslov index, equivariance, critical level, Tanaka, Yu, Hardy inequality},bookmarksdepth=2}
\usepackage[nameinlink,noabbrev]{cleveref}
\setlist[enumerate]{itemsep=2pt,topsep=4pt}
\newtheorem{theorem}{Theorem}[section]
\newtheorem{maintheorem}{Theorem}

\crefname{maintheorem}{Theorem}{Theorems}
\Crefname{maintheorem}{Theorem}{Theorems}
\newtheorem{proposition}[theorem]{Proposition}
\newtheorem{lemma}[theorem]{Lemma}
\newtheorem{corollary}[theorem]{Corollary}
\theoremstyle{definition}
\newtheorem{definition}[theorem]{Definition}
\newtheorem{example}[theorem]{Example}
\theoremstyle{remark}
\newtheorem{remark}[theorem]{Remark}
\AddToHook{env/proposition/begin}{\crefalias{theorem}{proposition}}
\AddToHook{env/lemma/begin}{\crefalias{theorem}{lemma}}
\AddToHook{env/corollary/begin}{\crefalias{theorem}{corollary}}
\AddToHook{env/definition/begin}{\crefalias{theorem}{definition}}
\AddToHook{env/example/begin}{\crefalias{theorem}{example}}
\AddToHook{env/remark/begin}{\crefalias{theorem}{remark}}
\newcommand{\R}{\mathbb R}

\newcommand{\cX}{\mathcal X}
\newcommand{\cC}{\mathcal C}
\newcommand{\cD}{\mathcal D}
\newcommand{\cP}{\mathcal P}

\newcommand{\cQ}{\mathcal Q}
\newcommand{\dd}{\,\mathrm d}
\newcommand{\Mor}{\operatorname{ind}_{\mathrm{Mor}}}
\newcommand{\ind}{\operatorname{ind}}
\newcommand{\spec}{\operatorname{spec}}
\newcommand{\diag}{\operatorname{diag}}

\newcommand{\sflo}{\operatorname{sf}}

\newcommand{\ip}[2]{\langle#1,#2\rangle}
\newcommand{\nminus}{n^-}

\renewcommand{\paragraph}[1]{%
  \par\addvspace{1.0\baselineskip}%
  \noindent{\normalfont\small\bfseries #1}\par\nobreak\smallskip%
}
\title[Partial collisions and Morse index]{Partial collisions and Morse index in the gravitational $N$-body problem}
\author{Xijun Hu}
\address{School of Mathematics, Shandong University, Jinan 250100, P.~R.~China}
\email{xjhu@sdu.edu.cn}
\author{Alessandro Portaluri}
\address{DISAFA, Universit\`a di Torino, Largo Braccini 2, Grugliasco, Italy}
\email{alessandro.portaluri@unito.it}
\author{Li Wu}
\address{School of Mathematics, Shandong University, Jinan 250100, P.~R.~China}
\email{vvvli@sdu.edu.cn}
\thanks{X.~Hu is partially supported by the National Natural Science Foundation of China (Grant No.~12521001) and the Taishan Scholars Climbing Program of Shandong Province (Grant No.~TSPD20240802). A.~Portaluri is partially supported by Progetto di Ricerca GNAMPA--INdAM. L.~Wu is partially supported by the National Natural Science Foundation of China (Grant No.~12171281).}
\date{}

\makeatletter
\newcommand{\printabstractmetadata}{%
  \par\medskip\noindent\@setkeywords\par
  \smallskip\noindent\@setsubjclass\par}
\let\standardadminfootnotes\@adminfootnotes
\renewcommand{\@adminfootnotes}{%
  \begingroup
  \let\@keywords\@empty \let\@subjclass\@empty
  \standardadminfootnotes
  \endgroup}
\makeatother
\begin{document}
\begin{abstract}
We study how partial collisions contribute to the Morse index of Newtonian trajectories.
At an isolated collision with a finite limiting configuration, the spectra of the
scaled cluster Hessians give strict criteria for coercivity and infinite index.
We compute the leading logarithmic growth of the truncated Dirichlet index;
its coefficient is the sum of the contributions from simultaneous colliding clusters.
An averaged counting formula extends the analysis to bounded symmetric matrix
coefficients that vary slowly on fixed logarithmic intervals, even when the
coefficients have no limit and their eigenvalues cross.

For weak critical points obtained by inverse-square strong-force regularization
in dimension $d\ge3$, we show that negative directions surviving away from
collisions add to those concentrating at binary collisions. Under finite symmetry
constraints we identify the admissible cluster spaces; for centred binary encounters
with finite closest-approach ratio, we compute the even and odd indices of the normal
profile variations. For collision-free, fixed-period spatial four-body solutions with
unit masses, bounded action, and full periodic Morse index at most three, we obtain a
uniform bound on the ratio of the largest to the smallest triple radius during a visit
near a fixed Euler configuration, provided the triple stays small and the fourth body
stays uniformly separated, uniformly down to zero regularization strength.
\printabstractmetadata
\end{abstract}

\maketitle

\setcounter{secnumdepth}{2}
\setcounter{tocdepth}{1}
\begingroup
\small
\makeatletter
\def\l@subsection#1#2{}
\def\l@subsubsection#1#2{}
\def\l@paragraph#1#2{}
\makeatother
\tableofcontents
\endgroup

\section{Introduction}\label{sec:intro}

Collisions can occur along finite-action trajectories of the Newtonian
$N$-body problem, including limits of collision-free critical points.
Local deformations can exclude collisions from minimizers \cite{Marchal,FT04},
but do not directly apply to the saddle points produced by min--max constructions.
We ask which partial-collision patterns are compatible with a finite Morse-index bound.

Near a partial collision, a constant mass-orthogonal decomposition separates
the second variation into singular internal operators for the collapsing
clusters and a bounded interaction between them. We use this decomposition to
obtain a Hardy threshold, additive logarithmic index growth, and collision
obstructions for finite-index constructions. Wang--Yu's recent convergence
theorem \cite{WY26} supplies a fixed normalized configuration for each
isolated Newtonian collision cluster; separately, an abstract averaged
counting theorem covers slowly varying matrix coefficients that need not
converge.

\paragraph{Relation to previous work.}
Spectral criteria for the non-minimality of colliding trajectories go back to
Barutello--Secchi \cite{BS08}, while index theories for total collisions and
asymptotic motions were developed by Barutello--Hu--Portaluri--Terracini
\cite{BHPT20} and Hu--Ou--Yu \cite{HOY21}; the singular-operator framework
used here builds on Hu--Portaluri--Wu \cite{HPW}. For weak-force and
Newtonian regularized limits, concentrated binary-collision index bounds are
due to Tanaka \cite{Tanaka93a,Tanaka93b,Tanaka94a,Tanaka94b} and Yu
\cite{Yu19}, whereas Ferrario--Terracini \cite{FT04} excluded collisions from
equivariant minimizers via nonlinear rotating-circle deformations.

Beyond total collisions, the present paper treats the full second variation at
an isolated one-sided partial collision with a finite limiting configuration,
separating all collapsing clusters from their bounded external coupling and
proving that leading logarithmic index densities add across simultaneous
clusters (\Cref{thm:main}). At the operator level,
\Cref{thm:main-extensions} removes convergence and smooth-eigenbasis
assumptions via an averaged counting theorem for slowly varying symmetric
matrices. For regularized collision limits, \Cref{thm:main-budget} combines
surviving collision-free negative directions with concentrated binary-profile
directions into a single additive bound rather than separate lower bounds, and
Section~\ref{sec:equivariant} extends both mechanisms to finite symmetry
groups, including even and odd normal profile counts for centred binary
reflections with finite closest-approach ratio. Finally, \Cref{thm:main-euler} passes from asymptotic collision
limits to a uniform, non-asymptotic contraction bound near an Euler triple for
fixed-period regularized four-body orbits such as Moulahi's \cite{Moulahi01},
valid down to $\epsilon=0$.

\paragraph{Geometric setting.}
For positive masses $m_1,\ldots,m_N$ in $\R^d$, $d\ge2$, let
\[
 U(q)=\sum_{1\le i<j\le N}\frac{m_im_j}{|q_i-q_j|},
 \qquad
 \cX=\left\{q:\sum_i m_iq_i=0\right\}.
\]
We consider a classical collision-free solution on
$(T-\varepsilon_*,T)$ with a finite limiting configuration $q(T)$.
Thus $T$ is an \emph{isolated collision time from the left}. Bodies
with the same limiting position form a cluster $\cC$; distinct
clusters have distinct limiting positions. No isolation of the
normalized central configurations is assumed.

Let $\Delta$ denote the set of configurations with at least one collision.
For a cluster $\cC$, put
$M_{\cC}=\diag(m_iI_d)_{i\in\cC}$ and
$\cX_{\cC}=\{y\in(\R^d)^{|\cC|}:\sum_{i\in\cC}m_i y_i=0\}$.
Write $\Delta_{\cC}$ for the internal collision set in $\cX_{\cC}$.

For a nontrivial cluster $\cC$, define its total mass, barycentre,
internal configuration, mass radius, and normalized configuration by
\[
 m_{\cC}=\sum_{i\in\cC}m_i,\qquad
 c_{\cC}=\frac1{m_{\cC}}\sum_{i\in\cC}m_iq_i,
 \qquad y_{\cC}=(q_i-c_{\cC})_{i\in\cC},
\]
\[
 r_{\cC}=|y_{\cC}|_{M_{\cC}},\qquad
 \theta_{\cC}=\frac{y_{\cC}}{r_{\cC}},\qquad
 |y|_{M_{\cC}}^2=\sum_{i\in\cC}m_i|y_i|^2.
\]
Thus $\theta_{\cC}$ lies on the mass unit sphere in the internal
centre-of-mass space; its physical orientation has \emph{not} been
removed. The function $U_{\cC}$ denotes the potential formed by
pairs of bodies belonging to $\cC$.

\paragraph{Collision threshold and logarithmic growth.}
Wang--Yu \cite[Theorem~1.5 and Remark~1.6]{WY26} prove that, in the
isolated collision setting above, each normalized internal configuration
converges in a fixed inertial frame to a single normalized central
configuration $a_{\cC}$, in every dimension $d\ge2$, without an
isolation assumption on central configurations. We denote this
established limiting property by \textbf{(LC)}:
\[
 \theta_{\cC}(t)\longrightarrow a_{\cC},\qquad
 |a_{\cC}|_{M_{\cC}}=1,\qquad
 \nabla_M U_{\cC}(a_{\cC})
 =-U_{\cC}(a_{\cC})a_{\cC}.
\]
Here $\nabla_M$ is the gradient for the mass metric. Classical
collision asymptotics then give the radial $2/3$ law. Define the
mass-selfadjoint internal operator
$B_{\cC}
 =\frac{2}{9U_{\cC}(a_{\cC})}
 M_{\cC}^{-1}D^2U_{\cC}(a_{\cC})$
on the internal centre-of-mass space. Write
$\mathcal N(\rho,\varepsilon)$ for the Dirichlet Morse index of the
\emph{full} second variation on
$(T-\varepsilon,T-\rho)$.

\begin{maintheorem}[Partial-collision threshold and index growth]
\label{thm:main}
For an isolated collision in the geometric setting above, if every
eigenvalue of every $B_{\cC}$ is
strictly above $-1/4$, the second variation is coercive on a
sufficiently small one-sided collision neighbourhood. If any
$B_{\cC}$ has an eigenvalue strictly below $-1/4$, its
compact-support index is infinite on every such neighbourhood.
Moreover,
\begin{equation}\label{eq:growth-intro}
 \lim_{\rho\downarrow0}
 \frac{\mathcal N(\rho,\varepsilon)}
 {\log(\varepsilon/\rho)}
 =
 \frac1\pi
 \sum_{\cC}
 \sum_{\substack{b\in\spec(B_{\cC})\\ b<-1/4}}
 \sqrt{-b-\frac14},
\end{equation}
where eigenvalues are counted with multiplicity.
\end{maintheorem}

The leading densities of simultaneous clusters add, although bounded
interactions can change their finite indices. The strict threshold criteria of
\Cref{thm:main} do not classify general Newtonian partial collisions at exact
equality $b=-1/4$: in the abstract scalar operator class, both zero and
infinite local indices occur for the same leading coefficient $-1/4$
(\Cref{prop:critical}), whereas for a genuine Newtonian five-body partial
collision at equality we construct an orbit
(Proposition~\ref{prop:tidal-euler} in Appendix~\ref{sec:examples}) whose
exterior tidal field lowers the scaled Hessian strictly below $-1/4$ on both
critical bending directions by an $O((T-t)^2)$ correction while leaving the
one-sided local index equal to zero.

\paragraph{An abstract averaged counting theorem.}
The logarithmic counting argument itself is a general spectral principle that
requires far less than convergence of the matrix coefficient. Let
$\operatorname{Sym}(n)$ denote the real symmetric $n\times n$ matrices. For
$K\in\operatorname{Sym}(n)$ set
\[
 \Phi(K)=\frac1\pi\sum_{j=1}^n\sqrt{(-\lambda_j(K))_+},
 \qquad a_+=\max\{a,0\},
\]
where the eigenvalues are counted with multiplicity.

\begin{maintheorem}[Averaged index for slowly varying matrices]
\label{thm:main-extensions}
Let $n\ge1$ and let $K:[s_0,\infty)\to\operatorname{Sym}(n)$ be bounded and continuous.
Assume that, for every fixed $L>0$,
\[
 \sup_{0\le u\le L}\|K(s+u)-K(s)\|\longrightarrow0
 \qquad(s\to\infty).
\]
For $S>s_0$, let $N_K(S)$ be the negative index of
$\int_{s_0}^S(|v'|^2+\langle K(s)v,v\rangle)\,\dd s$
on $H_0^1((s_0,S);\R^n)$. Then
\begin{equation}\label{eq:intro-average}
 N_K(S)=\int_{s_0}^S\Phi(K(s))\,\dd s+o(S-s_0).
\end{equation}
The same leading formula holds after adding any continuous symmetric
matrix perturbation $Z(s)\to0$.
\end{maintheorem}

Theorem~\ref{thm:main-extensions} is an independent spectral theorem allowing
nonconvergent coefficients, crossing eigenvalues, and rotating eigenspaces,
without assuming any differentiable eigenbasis. The proof freezes the matrix on
fixed windows, counts its scalar Dirichlet eigenvalues, and bounds the cut error
by the trace dimension. Section~\ref{sec:beyond} gives operator examples showing
that neither averaging nor slow variation can be omitted, and also derives the
collision formula directly from the classical cluster asymptotics without
invoking fixed-frame convergence. In the standing Newtonian setting,
logarithmic time sends the cluster coefficients in constant mass-orthonormal
coordinates to the matrices representing $B_{\cC}+I/4$ while the bounded
external coupling vanishes, so \Cref{thm:main-extensions} recovers the constant
density in \Cref{thm:main}.

\paragraph{Variational collision budget.}
To distinguish the index of a singular limit from the index of its
approximants, let $\Delta$ be the set of configurations with at
least one collision, let $I$ be the variational time interval, and
write
$\Mor(q)=
 \nminus\bigl(
 Q_q;C_c^\infty(I\setminus q^{-1}(\Delta),\cX)
 \bigr).$
Here $Q_q$ is the second-variation quadratic form on the
collision-free part of $q$, and $\nminus$ is the maximal dimension
of a negative-definite subspace.

For the strong-force regularization
\[
 U_\epsilon(q)=U(q)+
 \epsilon\sum_{i<j}\frac{m_im_j}{|q_i-q_j|^2},
\]
consider admissible sequences $\epsilon_j\downarrow0$ of
collision-free critical points $q_j$ of the regularized actions
$\mathcal A_{\epsilon_j}$, having bounded action and converging
weakly in $H^1$ to $q$ as in Yu's framework. Each action is the time integral of kinetic energy plus the regularized potential. Denote by
$\ind_D$ the Dirichlet Morse index of the regularized second
variation and define
\[
 m_Y(q)=
 \inf_{\{(\epsilon_j,q_j)\}}
 \liminf_{j\to\infty}
 \ind_D\bigl(d^2\mathcal A_{\epsilon_j}(q_j)\bigr).
\]
The infimum is over those admissible regularizing sequences. 
Thus $m_Y(q)$ is the least lower limiting index among admissible
approximations; convergence of the indices and attainment of the
infimum are not required.
Finally,
$\mathcal B(q)$ is the number of binary collision \emph{clusters}
occurring at times strictly inside $I$; distinct simultaneous
binary pairs at different positions are counted separately.

\begin{maintheorem}[Additive binary-collision index bound]
\label{thm:main-budget}
For a weak critical point in Yu's Newtonian regularization
framework, in dimension $d\ge3$,
\begin{equation}\label{eq:intro-budget}
 \Mor(q)+(d-2)\mathcal B(q)\le m_Y(q).
\end{equation}
Consequently, if $m_Y(q)\le k$ and $\Mor(q)\ge r$,
then
$\mathcal B(q)\le
 \left\lfloor\frac{k-r}{d-2}\right\rfloor.$
\end{maintheorem}

The first index detects negative directions surviving away from
collisions; the second also detects directions concentrating on
the regularization scale. The new additive step is to show that
these two families can be used simultaneously. The underlying
binary profile lower bound itself is due to Tanaka and Yu
\cite{Tanaka93a,Yu19}.

\paragraph{Uniform contraction near an Euler triple.}
A further application concerns collision-free $T$-periodic critical points of
$\mathcal A_\epsilon$ for four unit masses in $\R^3$ (in the centre-of-mass
space $\cX$), such as the fixed-period solutions of Moulahi
\cite[Theorem~1.1 and Section~2.2]{Moulahi01}, built on the degree class of
Majer--Terracini \cite{MajerTerracini93}, which carry a uniform action bound
and full periodic Morse index at most three. For the labelled triple
$\cC=\{1,2,3\}$ (whose mass norm coincides with the Euclidean norm for unit
masses), write $r=r_{\cC}$ for its radius, $\theta_{\cC}$ for its normalized
configuration, and $a=(-e_1,0,e_1)/\sqrt2$ for the unit Euler configuration
along a fixed unit vector $e_1\in\R^3$.

\begin{maintheorem}[Radius ratio during a near-Euler visit]
\label{thm:main-euler}
Fix $T,E,d_*,\epsilon_0>0$. There exist constants $R,C>0$, depending only on
$T,E,d_*,\epsilon_0$, such that for every collision-free $T$-periodic critical
point $q$ of $\mathcal A_\epsilon$ ($0\le\epsilon\le\epsilon_0$) with
$\mathcal A_\epsilon(q)\le E$ and full periodic Morse index at most three,
and every interval $J$ of length less than $T$ embedded in one period,
\begin{equation}\label{eq:intro-euler}
 r\le R,\quad |\theta_{\cC}-a|\le 10^{-3},\quad
 \min_{i\in\cC}|q_i-q_4|\ge d_*\ \text{ on } J
 \quad\Longrightarrow\quad
 \frac{\max_J r}{\min_J r}\le C.
\end{equation}
\end{maintheorem}

The proof introduces the two-scale clock
$\dd\tau = r^{-2}\sqrt{r+\epsilon}\,\dd t$, which bridges the Newtonian
($\epsilon=0$) and strong-force ($\epsilon>0$) regimes uniformly and permits
radial turning points. On the two-dimensional transverse bending plane of an
Euler triple in $\R^3$, any visit whose elapsed clock duration
$L_J=\int_J r^{-2}\sqrt{r+\epsilon}\,\dd t$ is too large yields four negative
periodic variations, contradicting the index bound of three.
\Cref{thm:euler-radius} in Section~\ref{sec:euler-radius} gives the precise
bounds on $L_J$ and $\max_J r/\min_J r$, together with the restriction on two
disjoint visits.

\paragraph{Symmetry and proof strategy.}
A finite symmetry group restricts the admissible variation space.
Symmetry-related simultaneous clusters compress to one independent block per
cluster orbit on the stabilizer-fixed internal space (\Cref{thm:equivariant},
with critical-level version \Cref{cor:equivariant-level}), and
\Cref{thm:equiv-binary-budget} gives the corresponding equivariant binary
index budget. For centred binary encounters with finite closest-approach ratio
at a reflection-fixed time, \Cref{prop:binary-parity} computes the even and
odd indices of the normal profile variations, providing a lower bound for the
full local equivariant profile index; Section~\ref{sec:equivariant} also
clarifies how these index obstructions differ from Ferrario--Terracini's
rotating-circle method \cite{FT04}.

The proofs start from a constant mass-orthogonal cluster decomposition
separating singular internal Hessians from bounded external coupling. The
radial collision law produces inverse-square Bessel coefficients; Hardy's
inequality and logarithmic time yield the strict dichotomy and leading
logarithmic growth. Friedrichs exhaustion and Morse--Maslov theory handle
finite subcritical indices, while disjoint-support localization and a
two-scale blow-up argument combine surviving and concentrated negative
directions. The local endpoint conclusions concern the stated isolated
one-sided collision setting; they do not automatically extend to accumulating
collision times or to arbitrary higher-order subcritical collisions.

Sections~\ref{sec:geometry}--\ref{sec:hardy} carry out the cluster reduction,
establish the Hardy dichotomy and logarithmic growth, and complete the proof
of \Cref{thm:main}; Section~\ref{sec:variational} then develops index
transfer, recalls the Tanaka--Yu blow-up scaling, and proves the two-scale
localization lemma and \Cref{thm:main-budget}. The remaining sections can be
read modularly: Section~\ref{sec:localization} treats finite-index coupling,
gluing, and Morse--Maslov theory; Section~\ref{sec:beyond} proves
\Cref{thm:main-extensions} and derives the collision formula from the weaker
critical-level input \textbf{(AS)}; Section~\ref{sec:equivariant} treats
equivariant collisions; and Section~\ref{sec:euler-radius} is self-contained
and proves \Cref{thm:main-euler} (as \Cref{thm:euler-radius}).
Appendix~\ref{sec:examples} collects explicit cluster-spectrum computations
and the five-body critical tidal construction
(Proposition~\ref{prop:tidal-euler}), while Appendix~\ref{app:technical}
summarizes the scalar Bessel endpoint conventions.

\subsection*{Standing hypotheses and notation}
\label{app:notation}

The local endpoint results concern a classical solution with a finite
configuration limit at $T$ and no collision on $(T-\varepsilon_*,T)$.
Clusters are the classes of equal limiting positions, and distinct classes
stay separated near $T$. For each nontrivial cluster, write
$y_{\cC}=r_{\cC}\theta_{\cC}$ after subtracting its mass barycentre,
where $r_{\cC}=|y_{\cC}|_{M_{\cC}}$ and
$|\theta_{\cC}|_{M_{\cC}}=1$. Put $x=T-t$ and
$h_{\cC}=\tfrac12|\mathrm dy_{\cC}/\mathrm dt|_{M_{\cC}}^2-U_{\cC}(y_{\cC})$.

\medskip\noindent
\begin{minipage}{\linewidth}
\hrule\smallskip
\textbf{(LC) The fixed-frame limiting property.}
\phantomsection\label{hyp:LC}
For every colliding cluster,
$\theta_{\cC}(t)\to a_{\cC}$ as $t\uparrow T$, where
$a_{\cC}\in\cX_{\cC}\setminus\Delta_{\cC}$ is a normalized central
configuration:
\[
 |a_{\cC}|_{M_{\cC}}=1,\qquad
 \nabla_M U_{\cC}(a_{\cC})=-U_{\cC}(a_{\cC})a_{\cC}.
\]
The frame is fixed in physical space, and the limit contains no internal collision.
\smallskip\hrule
\end{minipage}

\medskip
In the standing Newtonian setting, \textbf{(LC)} holds by
\cite[Theorem~1.5]{WY26}, while Section~\ref{sec:beyond} formulates the
weaker critical-level asymptotic input \textbf{(AS)} used independently of
fixed-frame convergence. For more general singular curves or matrix forms,
the corresponding convergence or asymptotic hypotheses must be imposed
explicitly.

\section{Cluster geometry and the singular reduction}\label{sec:geometry}
The collision partition induces a time-independent mass-orthogonal
decomposition of the variation space in which the kinetic form splits exactly,
the singular Hessians act only on the internal cluster variables, and all
inter-cluster interactions enter as a bounded zeroth-order perturbation.

\subsection{The index along a colliding trajectory}
Let
\[
 M=\diag(m_1I_d,\ldots,m_NI_d),\qquad
 \cX=\left\{q\in(\R^d)^N:\sum_i m_iq_i=0\right\},
 \qquad n=\dim\cX=d(N-1).
\]
Write $\ip{u}{v}_M=\ip{Mu}{v}$ and $|u|_M^2=\ip{u}{u}_M$. The collision set is $\Delta=\bigcup_{i<j}\{q_i=q_j\}$. We consider a solution
\[
 q\in C^2((t_0,T),\cX\setminus\Delta)\cap C^0([t_0,T],\cX),
 \qquad M\frac{\mathrm d^2q}{\mathrm dt^2}=\nabla U(q),
\]
with $q(T)\in\Delta$; whenever a global finite-index conclusion is made on this interval, $t_0$ is assumed regular, whereas all local conclusions require only a left neighbourhood of $T$.

For $\xi\in C_c^\infty((t_0,T),\cX)$ define
\begin{equation*}
 \cQ_q[\xi]=\int_{t_0}^T\left(
 \left|\frac{\mathrm d\xi}{\mathrm dt}\right|_M^2
 +D^2U(q(t))[\xi,\xi]\right)\dd t.
\end{equation*}
For a quadratic form $Q$ on a real vector space $\mathscr D$, let
$\nminus(Q;\mathscr D)\in\mathbb N\cup\{0,+\infty\}$ denote the supremum of
dimensions of subspaces on which $Q$ is negative definite, and set
\begin{equation}\label{eq:Mor-def}
 \Mor(q)=\nminus(\cQ_q;C_c^\infty((t_0,T),\cX)).
\end{equation}
Because every variation in $C_c^\infty((t_0,T),\cX)$ vanishes near both
endpoints (and in particular near the collision), it perturbs $q$ only on a
regular subinterval where $U$ is smooth; thus \eqref{eq:Mor-def} requires no
second derivative of the action across colliding paths.

Under the reduction below (\Cref{thm:bessel}), the associated differential
expression has leading inverse-square term $B/x^2$ in the reversed time
$x=T-t$, perturbed by a remainder $x^{-2}\mathcal R(x)$ with
$\mathcal R(x)\to0$ and a bounded coupling term $E(x)$. When the
collision is strictly subcritical, the form closure has domain $H_0^1$ (with
$C_c^\infty$ as a form core) and shares the same negative index
(\Cref{prop:friedrichs}); in the supercritical regime the form is not
semibounded and admits no Friedrichs realization, yet the compact-support
index \eqref{eq:Mor-def} remains well defined.

\begin{remark}[Boundary conditions and constraints]
\label{rem:boundary}
Definition~\eqref{eq:Mor-def} is independent of any choice of selfadjoint
realization at the singular endpoint. In the strictly subcritical regime
$\lambda_{\min}(B)>-1/4$, Hardy's inequality makes the quadratic form
semibounded from below, so it admits a Friedrichs closure whose negative
index agrees with \eqref{eq:Mor-def}, and on a sufficiently small collision
neighbourhood the strict Hardy margin yields coercivity.

Changing the boundary conditions at regular endpoints can alter a finite
Morse index. Moreover, the Morse index of any global variational problem whose
admissible variation space contains $C_c^\infty((t_0,T),\cX)$ bounds
\eqref{eq:Mor-def} from above; when constraints or symmetries restrict the
variation space, admissibility of the test variations must be checked first.
\end{remark}

\begin{remark}[Spectral interpretation]\label{rem:spectral-index}
Whenever the quadratic form has a specified closed semibounded
selfadjoint realization $L$, its Morse index has the equivalent spectral
description $\nminus(Q) = \dim\operatorname{Ran}\mathbf 1_{(-\infty,0)}(L).$ We use this interpretation on regular Dirichlet truncations and for the
Friedrichs realization in the strictly subcritical regime. It is not
taken as the definition at a singular collision endpoint, because in the
supercritical regime the form is not semibounded and no canonical
Friedrichs realization is available.
\end{remark}

For several isolated collision times, the same definition is made using
smooth variations compactly supported in the collision-free set. Negative
spaces supported in disjoint time intervals are independent, so their
dimensions add. An interior collision can be studied separately from the
left and from the right, reversing time when convenient. For quick reference,
Table~\ref{tab:indices} summarizes the Morse-index quantities used throughout
the paper.

\begin{table}[tbp]
\centering
\small
\begin{tabularx}{\linewidth}{@{}l>{\raggedright\arraybackslash}p{4.9cm}>{\raggedright\arraybackslash}Xl@{}}
\toprule
Symbol & Variation space & Definition / role & Defined in \\
\midrule
$\Mor(q)$ & $C_c^\infty(I\setminus q^{-1}(\Delta),\cX)$ & Surviving negative directions away from collisions & \eqref{eq:Mor-def} \\
$\mathcal N(\rho,\varepsilon)$ & $H_0^1((T-\varepsilon,T-\rho),\cX)$ & Truncated regular Dirichlet index & Section~\ref{sec:growth} \\
$m_T^{\rm loc}$ & $C_c^\infty((0,\varepsilon),\R^n)$ & $\inf_{\varepsilon>0}\nminus(Q)$; local index ($0$ or $+\infty$) & Definition~\ref{def:collision-neighborhood-index} \\
$m_Y(q)$ & $H_0^1(I,\cX)$ on each $q_j$ (own endpoints fixed) & $\inf\liminf_j\ind_D(d^2\mathcal A_{\epsilon_j}(q_j))$; surviving $+$ binary scales & Definition~\ref{def:Yu-index} \\
$\Mor^G(q)$ & $G$-equivariant $C_c^\infty$ avoiding collisions & Symmetry-admissible surviving directions & Section~\ref{sec:equivariant} \\
Periodic index & $H^1(\R/T\mathbb Z,\cX)$ on regular $q$ & Full periodic Morse index ($\le 3$ in \Cref{thm:main-euler}) & Section~\ref{sec:euler-radius} \\
\bottomrule
\end{tabularx}
\caption{Summary of the main Morse-index quantities used in the paper.}
\label{tab:indices}
\end{table}

\subsection{Collision partition and mass-orthogonal coordinates}

Define $i\sim_T j$ when $q_i(T)=q_j(T)$, and let
$\cP(T)=\{1,\ldots,N\}/\!\sim_T$ be the resulting collision partition.

The collection of actual colliding clusters is $\cP_{\rm coll}(T) = \left\{ \cC\in\cP(T):|\cC|\ge2 \right\}.$ Thus singleton classes correspond to bodies that remain separated from
all the others at time $T$.
For each cluster $\cC\in\cP(T)$, define
\begin{equation*}
 m_{\cC}=\sum_{i\in\cC}m_i,\qquad
 c_{\cC}=m_{\cC}^{-1}\sum_{i\in\cC}m_iq_i,\qquad
 y_i=q_i-c_{\cC},\quad i\in\cC.
\end{equation*}
The corresponding internal configuration space and internal Newtonian
potential are
\begin{align*}
 \cX_{\cC}
 &=
 \left\{
 y\in(\R^d)^{|\cC|}:
 \sum_{i\in\cC}m_i y_i=0
 \right\},
\\
 U_{\cC}(y)
 &=
 \sum_{\substack{i<j\\ i,j\in\cC}}
 \frac{m_i m_j}{|y_i-y_j|}.
\end{align*}
For a singleton cluster, $\cX_{\cC}=\{0\}$ and
$U_{\cC}\equiv0$.

The barycentric variables are the cluster centres
$(c_{\cC})_{\cC\in\cP(T)}$. Their configuration space is
\[
\mathcal Z = \left\{ (c_{\cC})_{\cC\in\cP(T)}: \sum_{\cC\in\cP(T)}m_{\cC}c_{\cC}=0 \right\},
\]
equipped with the mass norm
$|c|_{\mathcal Z}^2 = \sum_{\cC\in\cP(T)}m_{\cC}|c_{\cC}|^2.$
If $p=|\cP(T)|,$ then $\dim\mathcal Z=d(p-1).$

Since the total centre of mass has been fixed
at the origin, a variation $\xi=(\xi_1,\ldots,\xi_N)$ takes
values in $\cX$ and therefore satisfies
\[
\sum_{i=1}^N m_i\xi_i(t)=0.
\]
In the definition of the compact-support Morse index, we
additionally require
$\xi\in C_c^\infty(I\setminus q^{-1}(\Delta),\cX)$.
This ensures that the variation vanishes near collision times
and near the endpoints of the time interval. The following
orthogonal decomposition (illustrated in
Figure~\ref{fig:cluster-variations-illustration}) is purely algebraic and
applies pointwise to any variation taking values in $\cX$.
\begin{figure}[tbp]
\centering
\begin{tikzpicture}[font=\small,>=Stealth,x=.9cm,y=.8cm]
 \node at (1,1.5) {barycentric displacement};
 \node at (6,1.5) {internal displacements};
 \foreach \x in {0,1,2}{\fill (\x,0) circle(2pt);\draw[->,thick] (\x,0)--(\x+.5,.7);}
 \node at (1,-.6) {$\zeta_{\cC}$ common to all bodies};
 \foreach \x in {5,6,7}{\fill (\x,0) circle(2pt);}
 \draw[->,thick] (5,0)--(4.5,.7);
 \draw[->,thick] (6,0)--(6,-.9);
 \draw[->,thick] (7,0)--(7.5,.5);
 \node at (6,-1.4) {$\sum_{i\in\cC}m_i\eta_i=0$};
 \node at (3.5,-2.1) {$\xi_i=\zeta_{\cC}+\eta_i$};
\end{tikzpicture}
\caption{Mass-orthogonal decomposition of an admissible variation into a
common barycentric displacement $\zeta_{\cC}$ and mass-centred internal
displacements $\eta_i$, which eliminates the mixed kinetic term.}
\label{fig:cluster-variations-illustration}
\end{figure}
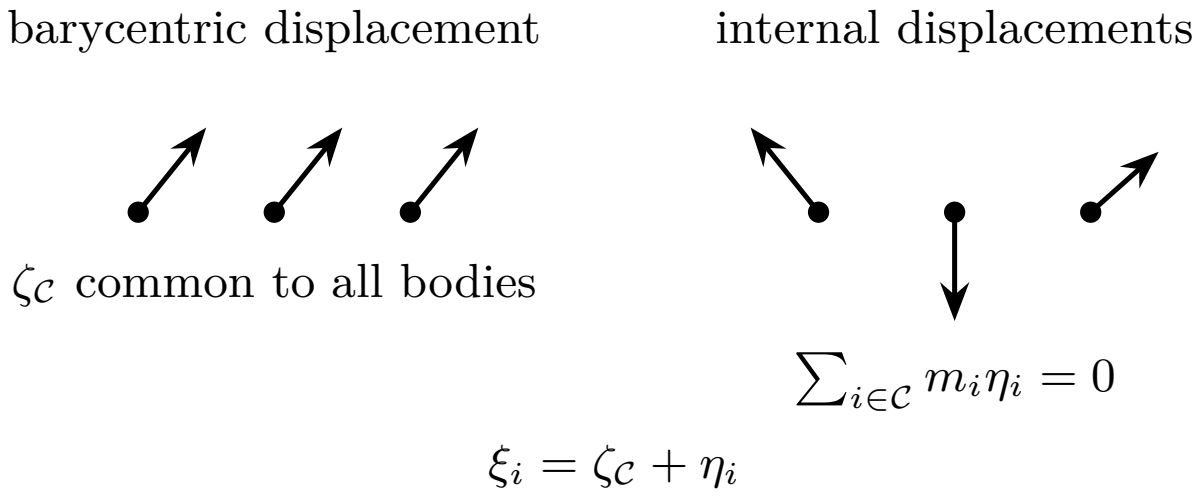
\begin{lemma}[Exact kinetic splitting]\label{lem:kinetic}
Let $\cP(T)$ be the collision partition, and let
$\xi:I\to\cX$ be a smooth time-dependent variation.
For each $\cC\in\cP(T)$, define
\[
\zeta_{\cC}(t)
=\frac{1}{m_{\cC}}\sum_{i\in\cC}m_i\xi_i(t),
\qquad
\eta_i(t)=\xi_i(t)-\zeta_{\cC}(t),\quad i\in\cC.
\]
Then
\[
\xi_i=\zeta_{\cC}+\eta_i,\qquad
\sum_{i\in\cC}m_i\eta_i=0,\qquad
\sum_{\cC\in\cP(T)}m_{\cC}\zeta_{\cC}=0.
\]
The cluster barycentre--internal-coordinate map is a constant
linear isometry
$(\cX,\ip{\cdot}{\cdot}_M)
\simeq
\mathcal Z\oplus
\bigoplus_{\cC\in\cP_{\rm coll}(T)}\cX_{\cC}.$
Moreover, the kinetic quadratic form splits exactly:
\begin{equation}\label{eq:kinetic-splitting}
\sum_{i=1}^N m_i|\xi_i'(t)|^2
=
\sum_{\cC\in\cP(T)}m_{\cC}|\zeta_{\cC}'(t)|^2
+
\sum_{\cC\in\cP(T)}\sum_{i\in\cC}m_i|\eta_i'(t)|^2.
\end{equation}
The decomposition preserves smoothness, compact time support,
and homogeneous Dirichlet endpoint conditions. Here a prime
denotes differentiation with respect to time.
\end{lemma}
\begin{proof}
In each class, expand $|\zeta_{\cC}+\eta_i|^2$ and sum with weights $m_i$. The mixed term is $2\ip{\zeta_{\cC}}{\sum m_i\eta_i}=0$. The same calculation applies to derivatives, since the zero-centre-of-mass relation differentiates to $\sum m_i\eta_i'=0$. The inverse sends $(c,y)$ to $q_i=c_{\cC}+y_i$; its total centre of mass vanishes. The dimension identity
$d(p-1)+\sum_{\cC}d(|\cC|-1)=d(N-1)$
completes the decomposition.
\end{proof}
\begin{remark}
The decomposition $\xi_i(t)=\zeta_{\cC}(t)+\eta_i(t)$ ($i\in\cC$) separates two
geometrically different types of infinitesimal variations. The
\emph{barycentric (translational) variation}
$\zeta_{\cC}(t)=m_{\cC}^{-1}\sum_{i\in\cC}m_i\xi_i(t)$ translates the entire
cluster without changing its internal shape and satisfies
$\sum_{\cC\in\cP(T)}m_{\cC}\zeta_{\cC}(t)=0$. By contrast, the
\emph{internal (relative) variations} $\eta_i(t)=\xi_i(t)-\zeta_{\cC}(t)$
change the size, shape, or orientation of the cluster while keeping its
barycentre fixed ($\sum_{i\in\cC}m_i\eta_i(t)=0$). Because the two components
are mass-orthogonal, the kinetic form splits exactly; singular Hessian terms
act only on internal variations of collapsing clusters, whereas interactions
between distinct classes remain bounded and may couple the components.
\end{remark}

\subsection{The external Hessian and the perturbed internal equation}
\begin{figure}[tb]
\centering
\begin{tikzpicture}[>=Stealth,scale=.9]
\draw[dashed] (0,0) ellipse (1.7 and 1.1);
\fill (-.9,.15) circle(2pt) node[below=4pt] {$q_1$};
\fill (0,.4) circle(2pt) node[above=3pt] {$q_2$};
\fill (.8,-.25) circle(2pt) node[below=4pt] {$q_3$};
\draw (0,0) +(0.1,0)--+(-.1,0) (0,0) +(0,.1)--+(0,-.1);
\node[below=9pt] at (0,0) {$c_{\cC}$};
\draw[->] (-.65,.2)--(-.2,.06);
\draw[->] (.6,-.17)--(.2,-.06);
\node at (0,-1.5) {internal size $r_{\cC}\to0$};
\draw[dashed] (6,0) ellipse (1 and 1.05);
\fill (5.6,.18) circle(2pt) node[above=3pt] {$q_4$};
\fill (6.4,-.15) circle(2pt) node[below=3pt] {$q_5$};
\node at (6,-1.5) {another cluster};
\draw[<->] (1.9,0)--(4.8,0) node[midway,above=4pt] {distance $\ge d_*>0$};
\node at (3,-2.15) {$D^2U_{\rm ext}$ is bounded; internal Hessians are singular};
\end{tikzpicture}
\caption{Separation of scales in \Cref{lem:external}. Distinct clusters may collapse simultaneously ($r_{\cC}\to0$) while their mutual separation stays bounded below by $d_*>0$, keeping the external Hessian $D^2U_{\rm ext}$ uniformly bounded.}
\label{fig:clusters}
\end{figure}
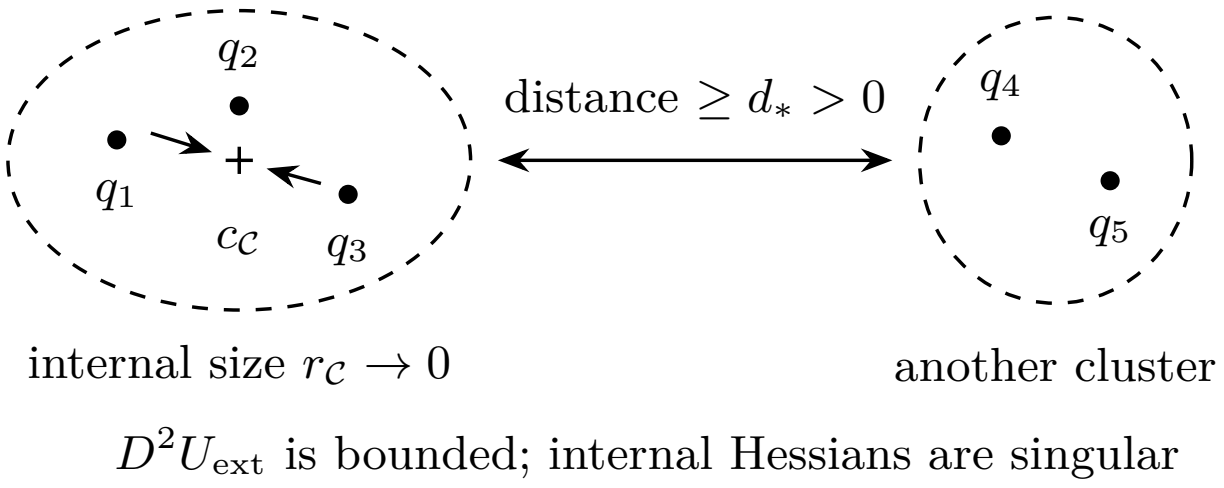

The potential splits exactly as
\begin{equation*}
 U(q)=\sum_{\cC\in\cP_{\rm coll}(T)}U_{\cC}(y_{\cC})+U_{\rm ext}(q),
\end{equation*}
where $U_{\rm ext}$ sums over pairs in distinct classes. Because $U_{\rm ext}$
couples the cluster and barycentric coordinates, this splitting does not
decouple the finite Morse index directly; instead, the uniform separation of
distinct classes keeps the external Hessian bounded (Figure~\ref{fig:clusters}).

\begin{lemma}[Bounded external interaction]\label{lem:external}
There exist $\varepsilon_0>0$, $d_*>0$, and $C_0<\infty$ such that,
for every $t\in(T-\varepsilon_0,T)$,
$|q_i(t)-q_j(t)|\ge d_*$
whenever $i$ and $j$ belong to distinct classes of $\cP(T)$. Consequently,
for every $\xi\in\cX$,
$\left|D^2U_{\rm ext}(q(t))[\xi,\xi]\right|
\le C_0 |\xi|_M^2.$
In constant mass-orthonormal cluster coordinates, the external Hessian is
represented by a symmetric matrix $E(t)$ satisfying $\|E(t)\|\le C_0 \qquad \text{for }t\in(T-\varepsilon_0,T).$ \end{lemma}

\begin{proof}
If the collision partition has only one class, then $U_{\rm ext}=0$
and the conclusion is immediate. Otherwise, by the standing
finite-configuration-limit assumption, $q_i(t)\to q_i(T)$ as
$t\uparrow T$. Let $c_{\mathcal C}^*$ denote the common limiting
position of the particles in $\mathcal C$, and set
\[
d_0:=\min_{\mathcal C\ne\mathcal D}
|c_{\mathcal C}^*-c_{\mathcal D}^*|>0.
\]
For $t$ sufficiently close to $T$, every particle lies within
$d_0/4$ of its limiting position, regardless of whether the normalized
internal configurations $\theta_{\mathcal C}(t)$ converge. The triangle
inequality therefore gives
\[
|q_i(t)-q_j(t)|\ge \frac{d_0}{2}
\qquad
(i\in\mathcal C,\ j\in\mathcal D,\ \mathcal C\ne\mathcal D).
\]

For $F(r)=|r|^{-1}$,
\[
D^2F(r)[h,h]
=\frac{3(r\cdot h)^2}{|r|^5}-\frac{|h|^2}{|r|^3},
\qquad
\|D^2F(r)\|=2|r|^{-3}.
\]
Consequently,
\[
|D^2U_{\rm ext}(q(t))[\xi,\xi]|
\le \frac{16}{d_0^3}
\sum_{\substack{i<j\\i\not\sim_T j}}
m_im_j|\xi_i-\xi_j|^2.
\]
Writing $m_{\rm tot}=\sum_i m_i$, positivity of the masses and
expansion of the squares yield
\[
\begin{aligned}
\sum_{\substack{i<j\\i\not\sim_T j}}
m_im_j|\xi_i-\xi_j|^2
&\le \sum_{i<j}m_im_j|\xi_i-\xi_j|^2\\
&=m_{\rm tot}|\xi|_M^2
  -\left|\sum_i m_i\xi_i\right|^2
\le m_{\rm tot}|\xi|_M^2.
\end{aligned}
\]
Thus
\[
|D^2U_{\rm ext}(q(t))[\xi,\xi]|
\le C_0|\xi|_M^2,
\qquad
C_0=\frac{16m_{\rm tot}}{d_0^3}.
\]
Finally, if $P^TMP=I$, the symmetric matrix
$E(t)=P^TD^2U_{\rm ext}(q(t))P$ satisfies
$|\langle E(t)z,z\rangle|
\le C_0|Pz|_M^2=C_0|z|^2.$
By symmetry, this is equivalent to $\|E(t)\|\le C_0$.
\end{proof}
We now derive the equation for the internal motion of a colliding
cluster. The mass-orthogonal projection from the ambient cluster
configuration space onto its internal centre-of-mass space
$\cX_{\cC}$ is explicitly given by
\[
 (\Pi_{\cC}v)_i
 =v_i-\frac{1}{m_{\cC}}\sum_{k\in\cC}m_kv_k,
 \qquad i\in\cC.
\]
Indeed, $\sum_{i\in\cC}m_i(\Pi_{\cC}v)_i=0$, and
$v-\Pi_{\cC}v$ is a common translation of all bodies in the cluster,
which is mass-orthogonal to $\cX_{\cC}$. In particular, applying
$\Pi_{\cC}$ to the cluster positions gives the internal coordinates
$y_i=q_i-c_{\cC}$.

Fix a colliding cluster $\cC$. The bodies outside $\cC$ generate
the gravitational acceleration field
\[
 g_t(z)
 =\sum_{j\notin\cC}m_j
 \frac{q_j(t)-z}{|q_j(t)-z|^3}.
\]
Thus, for each $i\in\cC$, Newton's equation reads
\[
 \ddot q_i
 =\sum_{\substack{j\in\cC\\j\ne i}}
 m_j\frac{q_j-q_i}{|q_j-q_i|^3}
 +g_t(q_i).
\]
The first term is the acceleration due to the other bodies in
the cluster, while $g_t(q_i)$ is the acceleration due to the
exterior bodies.

Recall that the cluster has total mass
$m_{\cC}=\sum_{i\in\cC}m_i$ and barycentre
$c_{\cC}=m_{\cC}^{-1}\sum_{i\in\cC}m_iq_i$.
Multiplying the equation for $q_i$ by $m_i$ and summing over
$i\in\cC$, the internal forces cancel pairwise. Hence
\[
 \ddot c_{\cC}
 =\frac{1}{m_{\cC}}\sum_{i\in\cC}m_i g_t(q_i).
\]
The barycentre therefore accelerates according to the
mass-weighted average of the external accelerations.

To describe the motion relative to the barycentre, write
$y_i=q_i-c_{\cC}$ and $y_{\cC}=(y_i)_{i\in\cC}$.
Since $\ddot y_i=\ddot q_i-\ddot c_{\cC}$, the external
acceleration entering the equation for $y_i$ is
\[
 f_{\cC,i}(t)
 :=g_t(q_i(t))-\ddot c_{\cC}(t)
 =g_t(q_i(t))
  -\frac{1}{m_{\cC}}\sum_{k\in\cC}m_k g_t(q_k(t)).
\]
Define $f_{\cC}(t)=(f_{\cC,i}(t))_{i\in\cC}$.
Using $q_j-q_i=y_j-y_i$, we obtain the internal cluster equation
\begin{equation}\label{eq:internal-equation}
 \ddot y_{\cC}
 =\nabla_M U_{\cC}(y_{\cC})+f_{\cC}(t),
 \qquad
 \nabla_M U_{\cC}=M_{\cC}^{-1}\nabla U_{\cC}.
\end{equation}
Here $f_{\cC}$ measures the tidal effect of the exterior bodies
on the internal motion. By construction,
$\sum_{i\in\cC}m_i f_{\cC,i}(t)=0$, so
$f_{\cC}(t)\in\cX_{\cC}$. In terms of the mass-orthogonal
projection introduced above,
$f_{\cC}(t)=\Pi_{\cC}\bigl((g_t(q_i(t)))_{i\in\cC}\bigr)$.

We now show that this tidal acceleration vanishes at least
linearly with the cluster radius
$r_{\cC}(t)=|y_{\cC}(t)|_{M_{\cC}}$:
\begin{equation}\label{eq:internal-forcing-estimate}
 |f_{\cC}(t)|_{M_{\cC}}=O(r_{\cC}(t))
 \qquad\text{as }t\uparrow T.
\end{equation}
Because distinct collision classes have distinct limiting positions,
there is a fixed neighbourhood of $c_{\cC}(t)$ which contains the
small cluster but no exterior body, for $t$ sufficiently close to $T$.
The spatial derivative of $g_t$ is uniformly bounded there; let
$\|Dg_t\|\le L$. Writing $q_i=c_{\cC}+y_i$, the mean-value
inequality gives
$|g_t(q_i)-g_t(c_{\cC})|\le L|y_i|.$
Set $e_i=g_t(q_i)-g_t(c_{\cC})$. Since $\Pi_{\cC}$ annihilates
common translations,
$f_{\cC}=\Pi_{\cC}e.$
The mass-orthogonal projection has operator norm one, hence
\[
 |f_{\cC}|_{M_{\cC}}
 \le |e|_{M_{\cC}}
 \le L\left(\sum_{i\in\cC}m_i|y_i|^2\right)^{1/2}
 =Lr_{\cC},
\]
which proves \eqref{eq:internal-forcing-estimate}. Geometrically,
$g_t(c_{\cC})$ is the common external acceleration translating the
cluster barycentre; the projected remainder is the tidal acceleration
across the cluster and vanishes with its size. This explains why the
leading singular internal dynamics is governed by $U_{\cC}$ even in
the presence of the exterior bodies.

\subsection{Limiting shape and the classical radial estimate}
We now combine the cluster decomposition with the collision asymptotics to
derive the inverse-square Bessel normal form. In the standing Newtonian
setting, the fixed normalized cluster limit \hyperref[hyp:LC]{\textbf{(LC)}}
is supplied by \cite[Theorem~1.5]{WY26}, independently of any index bound;
Section~\ref{sec:beyond} develops the averaged matrix argument using only the
weaker critical-level asymptotics without invoking fixed-frame convergence.

For each colliding cluster write
\[
 y_{\cC}=r_{\cC}\theta_{\cC},\qquad
 r_{\cC}=|y_{\cC}|_{M_{\cC}},\qquad |\theta_{\cC}|_{M_{\cC}}=1.
\]
Under \hyperref[hyp:LC]{\textbf{(LC)}}, the normalized central-configuration
limit satisfies
\begin{equation*}
 |a_{\cC}|_{M_{\cC}}=1,\qquad
 \nabla_M U_{\cC}(a_{\cC})=-U_{\cC}(a_{\cC})a_{\cC}.
\end{equation*}
The next proposition records the classical radial input and checks its
normalization.

\begin{proposition}[Classical asymptotic input, {\cite{Sundman,Sperling,WY26}}]\label{prop:sundman}
For an isolated Newtonian collision with \textbf{(LC)}, the cluster Sundman--Sperling estimates imply
\begin{align}
 r_{\cC}(t)&=\left(\frac92U_{\cC}(a_{\cC})\right)^{1/3}
 (T-t)^{2/3}(1+o(1)),\label{eq:sundman}\\
 r_{\cC}^{1/2}\frac{\mathrm dr_{\cC}}{\mathrm dt}
 &\longrightarrow-\sqrt{2U_{\cC}(a_{\cC})}.\label{eq:radial-velocity}
\end{align}
\end{proposition}
\begin{proof}
Fix a nontrivial colliding cluster $\cC$. Suppressing its subscript for
clarity, set
\[
 x=T-t,\qquad y=r\theta,\qquad r=|y|_M,
 \qquad |\theta|_M=1,\qquad I=r^2.
\]
Here $U=U_{\cC}$ is the internal Newtonian potential and
$h=\frac12|\dot y|_M^2-U(y)$ is the barycentrically reduced internal
energy (as distinct from the energy of the full system).

Because bodies outside $\cC$ remain at a positive distance from it, the
external forces are regular and the internal motion satisfies
\eqref{eq:internal-equation}. The classical isolated-cluster estimates of
Sundman~\cite{Sundman} and Sperling~\cite{Sperling} (see also
\cite{BFT08}, \cite[Appendix~B, Theorems~B.1 and~B.3]{GSZ25}, and, for
the all-dimensional formulation,
\cite[Lemma~4.2 and Proposition~4.3]{WY26}) therefore yield a constant
$A>0$ such that
\begin{equation}\label{eq:classical-cluster-input}
 \frac{I(t)}{x^{4/3}}\longrightarrow A,\qquad
 \frac{\dot I(t)}{x^{1/3}}\longrightarrow-\frac43A,\qquad
 \frac{U(y(t))}{x^{-2/3}}\longrightarrow\frac29A,
 \qquad h(t)=O(1).
\end{equation}
Since $r=\sqrt I$, it follows from \eqref{eq:classical-cluster-input}
that
\[
 \frac{r}{x^{2/3}}\longrightarrow\sqrt A,
 \qquad
 r^{1/2}\dot r
 =\frac{\dot I}{2I^{1/4}}
 =\frac{\dot I/x^{1/3}}{2(I/x^{4/3})^{1/4}}
 \longrightarrow-\frac23 A^{3/4}.
\]
By Newtonian homogeneity, $U(y)=r^{-1}U(\theta)$, and hence
\[
 U(\theta)=rU(y)
 =\left(\frac{r}{x^{2/3}}\right)
  \left(\frac{U(y)}{x^{-2/3}}\right)
 \longrightarrow \frac29 A^{3/2}.
\]
Under \textbf{(LC)}, continuity of $U$ at the collision-free central
configuration $a$ identifies this limit with $U(a)$, so
\[
 U(a)=\frac29A^{3/2},\qquad
 \sqrt{2U(a)}=\frac23A^{3/4}.
\]
Substituting $A^{3/2}=\frac92 U(a)$ into $r/x^{2/3}\to\sqrt A$ yields
\eqref{eq:sundman}, while the limit of $r^{1/2}\dot r$ gives
\begin{equation}\label{eq:radial-velocity-derived}
 r^{1/2}\dot r\longrightarrow-\sqrt{2U(a)},
\end{equation}
which is \eqref{eq:radial-velocity}.

To record the accompanying angular kinetic bound, differentiate
$\langle\theta,\theta\rangle_M=1$ to obtain
$\langle\theta,\dot\theta\rangle_M=0$, so that
\[
 |\dot y|_M^2
 =|\dot r\,\theta+r\dot\theta|_M^2
 =\dot r^{\,2}+r^2|\dot\theta|_M^2.
\]
Using $U(y)=r^{-1}U(\theta)$ in the definition of $h$ gives
$2rh=r\dot r^{\,2}+r^3|\dot\theta|_M^2-2U(\theta)$, or equivalently
\begin{equation}\label{eq:radial-dominance-identity}
 r^3|\dot\theta|_M^2
 =2U(\theta)+2rh-r\dot r^{\,2}.
\end{equation}
Since $r\to0$ and $h=O(1)$, we have $rh\to0$, while
$r\dot r^{\,2}=(r^{1/2}\dot r)^2\to 2U(a)$ and $U(\theta)\to U(a)$.
Thus the right-hand side of \eqref{eq:radial-dominance-identity} tends
to zero; restoring the cluster subscript yields
\begin{equation}\label{eq:radial-dominance-estimates}
 r_{\cC}^3|\dot\theta_{\cC}|_{M_{\cC}}^2
 \longrightarrow0,
 \qquad
 r_{\cC}\left(
 \frac12|\dot y_{\cC}|_{M_{\cC}}^2-U_{\cC}(y_{\cC})
 \right)\longrightarrow0,
\end{equation}
showing that the angular kinetic energy is of lower order than the
leading radial scale.
\end{proof}

For a general singular curve, the analytical results below remain valid
whenever \textbf{(LC)} and \eqref{eq:sundman} are imposed explicitly and the
normalized cluster limit avoids internal collisions.

\subsection{Constant coordinates and the Bessel normal form}\label{sec:bessel}

For each cluster choose a constant mass isometry
$P_{\cC}:\R^{k_{\cC}}\to\cX_{\cC}$, where
$k_{\cC}=d(|\cC|-1)$ and $P_{\cC}^TM_{\cC}P_{\cC}=I$.
Together with a barycentric mass isometry, \Cref{lem:kinetic} gives
$P:\R^n\to\cX$ with $P^TMP=I$ and coordinates
$z=((z_{\cC})_{\cC},z_{\mathcal Z})$. Hence
$|Pz|_M=|z|$ and $|(Pz)'|_M=|z'|$.
The maps are time independent: moving frames would introduce
first-order kinetic terms.

The Euclidean cluster matrix is

\begin{equation*}
\widehat B_{\mathcal C}
=
\frac{2}{9U_{\mathcal C}(a_{\mathcal C})}
P_{\mathcal C}^{T}
D^2U_{\mathcal C}(a_{\mathcal C})
P_{\mathcal C}.
\end{equation*}
This is a real symmetric matrix. It is the Euclidean representation of
the mass-selfadjoint operator
$B_{\mathcal C}
=
\frac{2}{9U_{\mathcal C}(a_{\mathcal C})}
M_{\mathcal C}^{-1}
D^2U_{\mathcal C}(a_{\mathcal C})$
on $\mathcal X_{\mathcal C}$. Indeed,
$P_{\mathcal C}^{T}M_{\mathcal C} B_{\mathcal C}P_{\mathcal C} = \widehat B_{\mathcal C}.$
Since $P_{\mathcal C}$ is a unitary map from the Euclidean space onto
$(\mathcal X_{\mathcal C},\langle\cdot,\cdot\rangle_{M_{\mathcal C}})$,
the operators $B_{\mathcal C}$ and $\widehat B_{\mathcal C}$ are
unitarily equivalent and therefore have the same spectrum, including
multiplicities.

This formulation avoids identifying $M_{\mathcal C}^{1/2}$ with an
endomorphism of the internal centre-of-mass hyperplane. In general,
$M_{\mathcal C}^{1/2}\mathcal X_{\mathcal C}$ is a different Euclidean
hyperplane unless the masses in the cluster are all equal.

The reduction separates terms of order $(T-t)^{-2}$ from a bounded
interaction matrix. It retains both the vanishing inverse-square
coefficient error and the bounded coupling needed for finite-index comparisons.

\begin{proposition}[Full cluster Bessel reduction]\label{thm:bessel}
Assume \textbf{(LC)} and the radial asymptotics
\eqref{eq:sundman}. Then there exist $\varepsilon_0>0$ and constant
mass-orthonormal coordinates
\[
z=
\left(
(z_{\mathcal C})_{\mathcal C\in\mathcal P_{\rm coll}(T)},
z_{\mathcal Z}
\right)\in\mathbb R^n
\]
such that, after setting
$x=T-t,$
the second variation restricted to $(T-\varepsilon_0,T)$ is
\begin{equation}\label{eq:full-form}
Q[z]
=
\int_0^{\varepsilon_0}
\left\{
|z'(x)|^2
+
x^{-2}
\left\langle
\bigl(\mathbb B+\mathcal R(x)\bigr)z(x),z(x)
\right\rangle
+
\langle E(x)z(x),z(x)\rangle
\right\}
\,\mathrm dx
\end{equation}
for every
$z\in C_c^\infty((0,\varepsilon_0),\mathbb R^n).$
Here
\begin{equation}\label{eq:Bfull}
\mathbb B
=
\left(
\bigoplus_{\mathcal C\in\mathcal P_{\rm coll}(T)}
\widehat B_{\mathcal C}
\right)
\oplus
0_{d(p-1)},
\end{equation}
and
\begin{equation}\label{eq:remainder-properties}
\mathcal R(x)
=
\left(
\bigoplus_{\mathcal C\in\mathcal P_{\rm coll}(T)}
R_{\mathcal C}(x)
\right)
\oplus
0_{d(p-1)},
\qquad
\|\mathcal R(x)\|\longrightarrow0
\quad\text{as }x\downarrow0.
\end{equation}
Moreover, $E(x)$ is real symmetric and
\begin{equation}\label{eq:E-bound}
\|E(x)\|\le C_0
\qquad
\text{for }0<x<\varepsilon_0.
\end{equation}
The matrices $\mathcal R(x)$ and $E(x)$ are continuous for $x>0$.
In fact, after decreasing $\varepsilon_0$ if necessary, $E(x)$ extends
continuously to $x=0$.
\end{proposition}

\begin{proof}
The constant mass isometry $P$ and \Cref{lem:kinetic} make the kinetic
term exactly $\int|z'|^2\,\mathrm dx$, also after reversing time by
$x=T-t$. Since $U_{\cC}$ depends only on $y_{\cC}$, its Hessian acts
only in the corresponding internal block.

Homogeneity of degree $-1$ gives $D^2U_{\cC}(rs)=r^{-3}D^2U_{\cC}(s)$.
Consequently,
\begin{equation*}
\begin{split}
x^2P_{\cC}^TD^2U_{\cC}(y_{\cC}(T-x))P_{\cC}
&=\frac{x^2}{r_{\cC}(T-x)^3}
 P_{\cC}^TD^2U_{\cC}(\theta_{\cC}(T-x))P_{\cC}\\
&\longrightarrow \widehat B_{\cC}.
\end{split}
\end{equation*}
Here the radial factor tends to $2/(9U_{\cC}(a_{\cC}))$ by
\eqref{eq:sundman}, and the Hessian converges in norm because
$\theta_{\cC}\to a_{\cC}$ in a collision-free neighbourhood. Define
\begin{equation*}
R_{\cC}(x)=x^2P_{\cC}^TD^2U_{\cC}(y_{\cC}(T-x))P_{\cC}
-\widehat B_{\cC}.
\end{equation*}
These symmetric remainders tend to zero. Their finite direct sum,
with a zero barycentric block, gives \eqref{eq:remainder-properties}.

Finally set $E(x)=P^TD^2U_{\rm ext}(q(T-x))P$.
Lemma~\ref{lem:external} gives \eqref{eq:E-bound}. Every external pair
stays separated up to $T$, so its Hessian is continuous at $q(T)$;
therefore $E$ extends continuously to zero. Combining this bounded external term with the internal blocks yields
\eqref{eq:full-form}, extending the mass-normalized Bessel reduction of
\cite[Section~9]{HPW} to simultaneous clusters with explicit control of
inter-cluster interactions.
\end{proof}

\begin{remark}[Small remainders and bounded cluster coupling]
\label{rem:small-remainder-coupling}
The convergence $\mathcal R(x)\to0$ in
\eqref{eq:remainder-properties} concerns the \emph{matrix coefficient}
of the inverse-square potential. It means that
$x^{-2}\mathcal R(x)=o(x^{-2})$
in operator norm, but it does not imply that
$x^{-2}\mathcal R(x)$ remains bounded as $x\downarrow0$. Thus the remainder is small relative
to the leading Bessel term, not necessarily small as an ordinary
potential. This is the form of smallness used in the strict Hardy
estimates: sufficiently close to the collision, $\mathcal R(x)$
perturbs the eigenvalues of $\mathbb B$ by an arbitrarily small
amount. At the critical threshold $-1/4$, however, such a remainder
can still affect the Morse index, so the strict inequalities in the
subcritical and supercritical criteria are essential.

There is a separate issue concerning the coupling of simultaneous
clusters. Although $\mathbb B+\mathcal R(x)$ is block diagonal with
respect to the internal cluster and barycentric coordinates, the
bounded external Hessian $E(x)$ need not be: it may couple different
clusters and also internal and barycentric variations. Consequently,
\eqref{eq:full-form} is not generally an exact direct sum of cluster
quadratic forms. Bounded coupling does not alter the leading
logarithmic index density, but it can shift eigenvalues across zero
and hence change a \emph{finite} Morse index. The finite-index
comparisons below therefore use explicit bounds on $E(x)$ rather
than an unjustified additivity assertion.
\end{remark}

\subsection{Constrained shape Hessian and the literature threshold}

We distinguish the ambient Hessian $D^2U(a)$, its constrained Hessian
on the mass unit sphere, and the Hessian after quotienting rotations.
The next identities translate between the first two.

Let $S = \left\{ q\in\mathcal X_{\mathcal C}: |q|_M=1 \right\}$ be the mass unit sphere in the internal configuration space. If
$a\in S$ is a normalized central configuration, then $\nabla_M U(a)=-U(a)a.$ Thus $a$ is a critical point of $U|_S$.

The radial and rotational modes will be separated explicitly; neither
produces the supercritical obstruction.

\begin{proposition}[Radial, rotational, and shape coefficients]
\label{prop:shape-threshold}
Let $a$ be a mass-normalized central configuration, $U_0=U(a)$,
and $A=M^{-1}D^2U(a)$ on the internal configuration space. Then $A$
is mass selfadjoint and:
\begin{enumerate}[label=(\roman*)]
\item $Aa=2U_0a$, so $b_{\rm rad}=4/9$.
\item $T_aS=a^{\perp_M}$ is $A$-invariant, and the constrained mass
Hessian is $H_S=(A+U_0I)|_{T_aS}$. An eigenvalue $\mu$ of $H_S$
corresponds to
\begin{equation}\label{eq:threshold-conversion}
b=\frac{2}{9U_0}(\mu-U_0),
\end{equation}
and hence
\begin{equation}\label{eq:threshold-conversion-hardy}
b+\frac14=\frac29\left(\frac{\mu}{U_0}+\frac18\right).
\end{equation}
\item For a spatial infinitesimal rotation $\Omega$ with $\Omega a\ne0$,
$A(\Omega a)=-U_0\Omega a$. Thus $H_S(\Omega a)=0$ and $b_{\rm rot}=-2/9$.
\end{enumerate}
In particular, $b<-1/4$ if and only if $\mu<-U_0/8$.
\end{proposition}

\begin{proof}
These are the standard homogeneity and constrained-Hessian identities
used in \cite[Section~9]{HPW} and in \cite{BS08,HOY21}; we record their
normalization. Symmetry of $D^2U(a)$ makes $A$ mass selfadjoint.
Differentiating $\nabla U(ra)=r^{-2}\nabla U(a)$ at $r=1$ yields
$D^2U(a)a=-2\nabla U(a)=2U_0Ma$, hence $Aa=2U_0a$.
Selfadjointness then implies that $a^{\perp_M}=T_aS$ is invariant.

The Lagrange function $U(q)+U_0(|q|_M^2-1)/2$ has zero gradient at
$a$, so its Hessian restricted to $T_aS$ represents
$H_S=(A+U_0I)|_{T_aS}$. Thus a constrained eigenvalue $\mu$ corresponds
to the ambient eigenvalue $\mu-U_0$, giving
\eqref{eq:threshold-conversion}--\eqref{eq:threshold-conversion-hardy}.

For a spatial rotation $R_\tau=e^{\tau\Omega}$, equivariance of the
gradient gives $D^2U(a)\Omega a=\Omega\nabla U(a)=-U_0M\Omega a$.
Also $\langle\Omega a,a\rangle_M=0$, since $\Omega$ is skew and
commutes with $M$. This proves the rotational assertion. Multiplication
by $2/(9U_0)$ gives the radial and rotational coefficients and the
stated Hardy threshold.
\end{proof}

\begin{remark}[Rotations versus genuine shape directions]
The tangent space $T_aS$ still contains the tangent space to the
rotation orbit of $a$. The constrained Hessian therefore has the
expected zero eigenvalues generated by rotations. If one passes to the true
shape space, namely the quotient of the mass sphere by the rotation
group, these directions are removed. Since their Bessel coefficient is
$-2/9>-1/4$, rotational directions are always subcritical and do not affect
the supercritical criterion.
\end{remark}

The condition $\mu<-\frac18U_0$ coincides with the Newtonian spiral condition
of \cite{BS08}, so the Hardy threshold $b=-1/4$ is its inverse-square
formulation; in the present reduction this spectral criterion attaches
separately to each colliding cluster while inter-cluster and barycentric
interactions remain bounded. The critical equality $\mu=-\frac18U_0$
(equivalently $b=-1/4$) falls outside the strict subcritical and supercritical
regimes, so lower-order terms must then be examined separately.

\section{The Hardy threshold and logarithmic index growth}
\label{sec:hardy}

The strict Bessel criteria and singular realizations used here are
developed in \cite[Section~8]{HPW}. We record the quantitative estimates
needed for the cluster coupling and the later counting formulas.
The positive Hardy margin absorbs the vanishing coefficient remainder
and bounded external Hessian; the supercritical construction stays on
the smooth compactly supported variation space. At equality no such margin is available.

Only the external term is a bounded operator perturbation: it preserves
minimal and maximal domains by \cite[Lemma~2.7]{HPW} and compact
resolvent when present by \cite[Lemma~8.3]{HPW}. The term $x^{-2}R(x)$
need not be bounded. It is treated through the Bessel coefficient
$B+R(x)+x^2E(x)$ and Hardy estimates, not by the bounded-perturbation lemma.

\subsection{Hardy's inequality and coercivity near the collision}

We begin with the sharp one-dimensional Hardy inequality. For $z\in C_c^\infty((0,\varepsilon);\mathbb R^n),$ expanding the square and integrating the mixed term by parts gives
\begin{equation*}
\int_0^\varepsilon
\left|
z'(x)-\frac{z(x)}{2x}
\right|^2
\,\mathrm{d}x
=
\int_0^\varepsilon |z'(x)|^2\,\mathrm{d}x
-
\frac14
\int_0^\varepsilon
\frac{|z(x)|^2}{x^2}
\,\mathrm{d}x.
\end{equation*}

The nonnegative left side gives
\begin{equation*}
\int_0^\varepsilon\frac{|z|^2}{x^2}\,\mathrm dx
\le4\int_0^\varepsilon|z'|^2\,\mathrm dx,
\end{equation*}
which extends by density to $H_0^1((0,\varepsilon);\R^n)$.

We shall also use the Dirichlet Poincar\'e inequality
\begin{equation*}
\int_0^\varepsilon
|z(x)|^2\,\mathrm{d}x
\le
\frac{\varepsilon^2}{\pi^2}
\int_0^\varepsilon
|z'(x)|^2\,\mathrm{d}x,
\qquad
z\in H_0^1((0,\varepsilon);\mathbb R^n).
\end{equation*}

The strict Hardy gap leaves a positive fraction of the kinetic energy.
This is the key point that allows us to absorb both a remainder $x^{-2}R(x)$
with $R(x)\to0$ and the bounded external coupling.

\begin{lemma}[Uniform kinetic margin]\label{lem:margin}
Let $B=B^T$ satisfy
$\lambda_{\min}(B)>-\frac14.$
Let $R(x)=R(x)^T$ and $E(x)=E(x)^T$ be matrix-valued functions such that $\|R(x)\|\longrightarrow0 \qquad\text{as }x\downarrow0,$ and $\|E(x)\|\le C_0$ for $x$ sufficiently close to zero. Then there exist
$\varepsilon_1>0$ and $c_*>0$ such that, for every
$0<\varepsilon\le\varepsilon_1$ and every
$z\in H_0^1((0,\varepsilon);\mathbb R^n)$,
\begin{equation*}
\begin{split}
&
\int_0^\varepsilon
\left(
|z'(x)|^2
+
\frac{
\left\langle
(B+R(x))z(x),z(x)
\right\rangle
}{x^2}
+
\langle E(x)z(x),z(x)\rangle
\right)
\,\mathrm{d}x
\\
&\hspace{35mm}
\ge
c_*
\int_0^\varepsilon
|z'(x)|^2
\,\mathrm{d}x.
\end{split}
\end{equation*}
\end{lemma}

\begin{proof}
Let
$\gamma=\lambda_{\min}(B)+\frac14>0.$
Choose $\delta$ such that
\[
 0<\delta\le\frac18,
 \qquad 2\delta<\gamma.
\]
Since $B$ is symmetric, the spectral theorem gives
\[
 \langle Bv,v\rangle
 \ge\left(-\frac14+2\delta\right)|v|^2
 \qquad(v\in\mathbb R^n).
\]
As $\|R(x)\|\to0$ when $x\downarrow0$, there is $\varepsilon_0>0$
such that $\|R(x)\|\le\delta$ for $0<x<\varepsilon_0$.
Consequently,
\[
 \langle(B+R(x))v,v\rangle
 \ge\left(-\frac14+\delta\right)|v|^2
 \qquad(0<x<\varepsilon_0).
\]
Thus the perturbation $R(x)$ consumes at most half of the original
spectral margin $2\delta$ above the Hardy threshold.

Let $0<\varepsilon<\varepsilon_0$ and
$z\in C_c^\infty((0,\varepsilon);\mathbb R^n)$. Using the preceding
matrix estimate and $\|E(x)\|\le C_0$, we obtain
\begin{align*}
 Q[z]
 &\ge\int_0^\varepsilon |z'|^2\,\mathrm dx
   +\left(-\frac14+\delta\right)
     \int_0^\varepsilon\frac{|z|^2}{x^2}\,\mathrm dx
   -C_0\int_0^\varepsilon|z|^2\,\mathrm dx.
\end{align*}
The vector-valued Hardy inequality states that
\[
 \int_0^\varepsilon\frac{|z|^2}{x^2}\,\mathrm dx
 \le4\int_0^\varepsilon|z'|^2\,\mathrm dx.
\]
Since $-1/4+\delta<0$, multiplying the Hardy inequality by this factor yields
\[
 \left(-\frac14+\delta\right)
 \int_0^\varepsilon\frac{|z|^2}{x^2}\,\mathrm dx
 \ge(-1+4\delta)
 \int_0^\varepsilon|z'|^2\,\mathrm dx.
\]
Adding the kinetic contribution gives
\[
 Q[z]\ge4\delta\|z'\|_{L^2(0,\varepsilon)}^2
             -C_0\|z\|_{L^2(0,\varepsilon)}^2.
\]

Next, the Dirichlet Poincar\'e inequality on $(0,\varepsilon)$ gives
\[
 \|z\|_{L^2(0,\varepsilon)}^2
 \le\frac{\varepsilon^2}{\pi^2}
      \|z'\|_{L^2(0,\varepsilon)}^2.
\]
Hence
\[
 Q[z]\ge
 \left(4\delta-\frac{C_0\varepsilon^2}{\pi^2}\right)
 \|z'\|_{L^2(0,\varepsilon)}^2.
\]
Choose $\varepsilon_1\in(0,\varepsilon_0)$ so small that
$\frac{C_0\varepsilon_1^2}{\pi^2}\le2\delta.$
For every $0<\varepsilon\le\varepsilon_1$ we then have
$Q[z]\ge2\delta\|z'\|_{L^2(0,\varepsilon)}^2.$
Thus the required coercivity estimate holds with $c_*=2\delta$.

Finally, $B+R(x)$ is uniformly bounded on $(0,\varepsilon_1)$.
By Hardy's inequality,
\[
 \left|\int_0^\varepsilon
 \frac{\langle(B+R(x))z,z\rangle}{x^2}\,\mathrm dx\right|
 \le4\sup_{0<x<\varepsilon_1}\|B+R(x)\|
      \|z'\|_{L^2(0,\varepsilon)}^2.
\]
The bounded $E$-term is also continuous in the $H_0^1$ norm.
Therefore $Q$ extends continuously from
$C_c^\infty((0,\varepsilon);\mathbb R^n)$ to
$H_0^1((0,\varepsilon);\mathbb R^n)$, and density extends the same
coercivity estimate to this space. This is the quantitative Hardy
margin underlying the strict Bessel criteria in
\cite[Section~8]{HPW}.
\end{proof}

\begin{remark}[Role of the strict Hardy margin]
The strict inequality $\lambda_{\min}(B)>-1/4$ is a sufficient condition for
$H_0^1$-coercivity on a short collision neighbourhood: it leaves a positive
fraction of the kinetic energy available to absorb both a remainder
$x^{-2}R(x)$ with $R(x)\to0$ and the bounded external interaction
$E(x)$. In the Newtonian reduction of \Cref{thm:bessel}, the barycentric block
has zero Bessel coefficient and thus automatically satisfies this condition.
Here $H_0^1$-coercivity should be distinguished from mere nonnegativity: for
the unperturbed critical Dirichlet form
$Q_0[u]=\int_0^\varepsilon(|u'|^2-|u|^2/(4x^2))\,\mathrm dx$, the logarithmic
substitution $u(x)=x^{1/2}v(\log(\varepsilon/x))$ and Cauchy--Schwarz give
$\|u\|_{L^2(0,\varepsilon)}^2\le \frac{\varepsilon^2}{4}Q_0[u]$, so shortening
the interval already suffices to absorb any bounded $L^2$ perturbation while
preserving nonnegativity, even though the $H_0^1$-coercive margin disappears at
$\lambda_{\min}(B)=-1/4$. Naturally, local coercivity near the collision does
not preclude negative directions on regular parts of the trajectory away from
the collision.
\end{remark}

In addition to local coercivity, the strict Hardy margin identifies the closed
form domain and supplies the Friedrichs realization used in the finite-index
regime.

\begin{proposition}[Friedrichs form and compact resolvent, {\cite{HPW}}]
\label{prop:friedrichs}
Let $V:(0,\varepsilon]\to\operatorname{Sym}(n)$ be continuous with
$V(x)=x^{-2}(B+R(x))+E(x)$ near zero, where
$B=B^T$, $\lambda_{\min}(B)>-1/4$, $R(x)=R(x)^T\to0$, and $E$ is bounded.
For $Q[z]=\int_0^\varepsilon(|z'|^2+\langle Vz,z\rangle)\,\mathrm dx$,
initially on $C_c^\infty((0,\varepsilon);\R^n)$, the following hold:
\begin{enumerate}[label=(\roman*)]
\item $Q$ is lower bounded and closable, with closure domain
$H_0^1((0,\varepsilon);\R^n)$ and constants $c,C>0$ such that
\begin{equation}\label{eq:garding}
c\|z'\|_{L^2}^2-C\|z\|_{L^2}^2
\le Q[z]\le C\|z'\|_{L^2}^2+C\|z\|_{L^2}^2.
\end{equation}
\item Its Friedrichs operator $L_F=-\mathrm d^2/\mathrm dx^2+V$ has
compact resolvent and finitely many negative eigenvalues, counted with multiplicity.
\item The test-function, closed-form, and spectral indices agree:
$n^-(Q;C_c^\infty)=n^-(Q;H_0^1)=n^-(L_F)<\infty.$
\end{enumerate}
\end{proposition}

\begin{proof}
The compact-resolvent and finite-index conclusions follow from
\cite[Proposition~8.6 and Theorem~8.9]{HPW}, applied to the continuous
coefficient $\widetilde R(x)=x^2V(x)$ extended by $\widetilde R(0)=B$.
Since the identification of the Friedrichs form domain with $H_0^1$ is
used repeatedly in the cluster analysis below, we spell out the
form-domain bounds directly.

The estimate $\|V(x)\|\le Cx^{-2}+C$ and Hardy's inequality give
$|Q[z]|\le C\|z'\|_{L^2}^2+C\|z\|_{L^2}^2$.
For the lower bound choose a smooth partition
$\chi_0^2+\chi_1^2=1$, with $\chi_0=1$ near zero and supported where
\Cref{lem:margin} applies. The localization identity is
\begin{equation*}
Q[z]=Q[\chi_0z]+Q[\chi_1z]
-\int_0^\varepsilon (|\chi_0'|^2+|\chi_1'|^2)|z|^2\,\mathrm dx.
\end{equation*}
The first localized form controls $\|(\chi_0z)'\|^2$ by the strict
Hardy margin; the second has bounded potential. Since
$\sum_i\|(\chi_i z)'\|^2\ge\|z'\|^2$, this proves \eqref{eq:garding}.
After a sufficiently large scalar shift, the form norm is therefore
equivalent to the $H_0^1$ norm. Density of $C_c^\infty$ identifies the
closure with that space. The representation theorem and the compact
embedding $H_0^1\hookrightarrow L^2$ give the Friedrichs operator and
its compact resolvent; see also \cite[Appendix~C]{HPW}.

Finally, finite negative subspaces of the form domain can be approximated
in the form norm by smooth compactly supported bases. Their negative
Gram matrices remain negative. Thus the compact-support and closed-form indices
agree, and the representation theorem identifies them with the negative
spectral dimension.
\end{proof}

The same form-domain argument applies without a limiting matrix if
$x^2V(x)$ stays bounded and has a uniform strict lower bound above
$-I/4$ near zero. This is the version used on critical limit sets in
\Cref{thm:no-limit}; it relies on the Hardy margin rather than matrix
convergence.

\begin{remark}[Operator domain versus form domain]
The representation theorem gives
\begin{equation*}
D(L_F)=\{z\in H_0^1((0,\varepsilon);\R^n):
-z''+Vz\in L^2\text{ distributionally}\},\qquad L_Fz=-z''+Vz.
\end{equation*}
Indeed, testing the form identity against $C_c^\infty$ gives the
distributional equation, and density gives the converse. This is the
form/operator distinction used in \cite[Appendix~C]{HPW}.
Interior regularity gives $H^2_{\rm loc}$ away from zero, but the
singular terms $z''$ and $Vz$ need not separately lie in $L^2$.
\end{remark}

\subsection{Logarithmic coordinates and infinitely many negative directions}

The origin of the threshold $-1/4$ becomes transparent after a
logarithmic change of variables. Fix $\ell>\varepsilon_0$ and set
\begin{equation}\label{eq:log-change}
s=\log\frac{\ell}{x},
\qquad
z(x)=x^{1/2}v(s),
\qquad
x=\ell e^{-s}.
\end{equation}
For every $0<\rho<\varepsilon\le\varepsilon_0$, this transformation is a
linear isomorphism
\[
H_0^1((\rho,\varepsilon);\mathbb R^n)
\longrightarrow
H_0^1\left(
\left(\log\frac{\ell}{\varepsilon},
      \log\frac{\ell}{\rho}\right);
\mathbb R^n
\right),
\]
and it maps $C_c^\infty((0,\varepsilon);\mathbb R^n)$ bijectively onto
\[
C_c^\infty\left(
\left(\log\frac{\ell}{\varepsilon},\infty\right);
\mathbb R^n
\right).
\]

Since $z'=x^{-1/2}(v/2-v_s)$ and $|\mathrm dx|=x\,\mathrm ds$,
the mixed kinetic term is $-\mathrm d(|v|^2/2)/\mathrm ds$.
It integrates to zero for compactly supported or Dirichlet variations,
giving the standard logarithmic congruence of
\cite[Section~8]{HPW}:

\begin{equation}\label{eq:log-form}
Q[z]
=
\int
\left\{
|v_s|^2
+
\left\langle
\left(
B+\frac14I+R(x(s))+x(s)^2E(x(s))
\right)v,v
\right\rangle
\right\}
\,\mathrm ds.
\end{equation}
The logarithmic substitution defines an invertible linear correspondence between the Dirichlet variation spaces on every fixed truncated interval. The original and transformed quadratic forms therefore have the same negative index: a negative-definite subspace is carried bijectively onto a negative-definite subspace of the same dimension. This is a congruence of quadratic forms, rather than a unitary equivalence of the associated operators in the usual unweighted \(L^2\) spaces. Indeed, the \(L^2\) norm acquires the weight \(x(s)^2\). Consequently, the transformation preserves the Morse index, but not necessarily the individual eigenvalues of the corresponding unweighted operators.
\begin{lemma}[Supercritical concentration]\label{lem:supercritical}
Let
\[
Q[z]
=
\int_0^\varepsilon
\left(
|z'|^2
+
x^{-2}\langle(B+R(x))z,z\rangle
+
\langle E(x)z,z\rangle
\right)\mathrm dx,
\]
where
\[
B=B^T,\qquad
R(x)=R(x)^T\longrightarrow0,
\qquad
E(x)=E(x)^T,
\qquad
\sup_{0<x<\varepsilon}\|E(x)\|<\infty.
\]
If $B$ has an eigenvalue
$b<-\frac14,$
then $\nminus\!\left( Q; C_c^\infty((0,\varepsilon);\mathbb R^n) \right) = +\infty$ for every $\varepsilon>0$ for which the above representation is valid.
\end{lemma}

\begin{proof}
This is the scalar comparison argument of \cite[Theorem~8.9,
Case~2, and Section~9]{HPW}, applied to one supercritical eigendirection.
Let $Be=be$, $|e|=1$, and $\kappa=\sqrt{-b-1/4}>0$.
Restrict the test variations to the form
$v(s)=\phi(s)e.$
Then the quadratic form becomes
\[
\widetilde Q[\phi e]
=
\int
\left(
|\phi_s|^2+a_e(s)|\phi|^2
\right)ds,
\]
where
\[
a_e(s)=
-\kappa^2+
\left\langle
\bigl(R(x(s))+x(s)^2E(x(s))\bigr)e,e
\right\rangle.
\]
Choose $0<\eta<\kappa^2$. Since $R(x(s))+x(s)^2E(x(s))\to0$,
there is $s_1$ such that $a_e(s)\le-\kappa^2+\eta$ for every
$s\ge s_1$. Thus, for $\phi$ supported in $(s_1,\infty)$,
\[
 Q[z]\le\int\bigl(|\phi'|^2-(\kappa^2-\eta)|\phi|^2\bigr)\,\mathrm ds.
\]
On an interval of length $L>\pi/\sqrt{\kappa^2-\eta}$, the first
Dirichlet sine makes the right-hand side negative. Smooth approximation
gives a compactly supported negative test. Its disjoint translates
remain negative and pull back under \eqref{eq:log-change} to disjoint
smooth supports accumulating at zero. Locality makes their mixed terms zero, so any finite collection spans a
negative-definite subspace in $C_c^\infty((0,\varepsilon);\R^n)$, giving
infinite compact-support index.
\end{proof}

We can now read the local index from the cluster spectra. One supercritical cluster suffices, whereas coercivity requires a positive Hardy margin in every cluster.

\begin{corollary}[Strict local dichotomy]\label{thm:dichotomy}
Suppose first that the full cluster reduction of
\Cref{thm:bessel} holds and that every colliding cluster is strictly
subcritical:
\[
\lambda_{\min}(\widehat B_{\mathcal C})>-\frac14
\qquad
\text{for every }
\mathcal C\in\mathcal P_{\rm coll}(T).
\]
Then there exists $\varepsilon_*>0$ such that the full second variation
is coercive on
$H_0^1((0,\varepsilon);\mathbb R^n)$
for every $0<\varepsilon\le\varepsilon_*$; in particular its index on
such a collision neighbourhood is zero.

Conversely, suppose that one colliding cluster $\mathcal C$ has a
Bessel limit $\widehat B_{\mathcal C}$ with $\lambda_{\min}(\widehat B_{\mathcal C})<-\frac14.$ Then every neighbourhood of the collision time has infinite
compact-support index. For this conclusion no limiting-shape assumption
is required for the other clusters, provided the selected cluster
remains separated from the other collision classes so that its
interaction with them has bounded Hessian.
\end{corollary}

\begin{proof}
For the first assertion, the full Bessel matrix is
$\mathbb B = \left( \bigoplus_{\mathcal C\in\mathcal P_{\rm coll}(T)} \widehat B_{\mathcal C} \right) \oplus 0_{d(p-1)}.$
Since there are only finitely many clusters and the barycentric
coefficient is $0>-1/4$,
$\lambda_{\min}(\mathbb B)>-\frac14.$
The conclusion therefore follows directly from
\Cref{lem:margin}.

For the second assertion, choose variations whose only nonzero
component lies in the internal space of the selected cluster
$\mathcal C$. For such variations, the internal Hessians of all other
clusters vanish identically. The interaction with the remaining
clusters contributes only the bounded external Hessian of
\Cref{lem:external}. Hence the restricted form has precisely the
structure of \Cref{lem:supercritical}, with $B=\widehat B_{\mathcal C}.$ The lemma gives infinitely many mutually independent negative
compactly supported variations in every collision neighbourhood.
\end{proof}

\begin{definition}[Fixed-neighbourhood and local collision indices]
\label{def:collision-neighborhood-index}
For a collision occurring at time $T$, define
\[
m_T(\varepsilon)
=
\nminus\!\left(
Q;
C_c^\infty((0,\varepsilon);\mathbb R^n)
\right),
\qquad
0<\varepsilon<\varepsilon_0,
\]
and define the local collision index by
\begin{equation*}
m_T^{\rm loc}
=
\lim_{\varepsilon\downarrow0}m_T(\varepsilon)
=
\inf_{0<\varepsilon<\varepsilon_0}m_T(\varepsilon).
\end{equation*}
The limit exists in
$\{0,1,2,\ldots\}\cup\{+\infty\},$
because
$0<\varepsilon_1<\varepsilon_2
\quad\Longrightarrow\quad
C_c^\infty((0,\varepsilon_1);\mathbb R^n)
\subset
C_c^\infty((0,\varepsilon_2);\mathbb R^n),$
and hence $m_T(\varepsilon_1)\le m_T(\varepsilon_2).$ \end{definition}

Shrinking the collision neighbourhood removes any negative directions that occur only on a regular part of the orbit. For a local integral form, the remaining index has only two possible values.

\begin{proposition}[Zero-or-infinity alternative for the local collision index]
\label{cor:zero-infinity}
Consider on $(0,\varepsilon_0)$ a local quadratic form
\[
Q[z]
=
\int
\left(
|z'|^2+\langle V(x)z,z\rangle
\right)\mathrm dx
\]
on compactly supported smooth vector-valued functions, where
$V(x)=V(x)^T$ is continuous for $x>0$. Then $m_T^{\rm loc}\in\{0,+\infty\}.$ In particular, under strict subcriticality,
$m_T^{\rm loc}=0,$
whereas the existence of a supercritical cluster gives $m_T^{\rm loc}=+\infty.$ \end{proposition}

\begin{proof}
If some collision neighbourhood $(0,\varepsilon_*)$ has no negative test, its index and
the indices on all smaller neighbourhoods vanish. Otherwise choose a negative compactly
supported test $z_1$, then choose $z_2$ in a smaller neighbourhood contained below
$\inf\operatorname{supp}z_1$, and continue. These supports are pairwise
disjoint, so locality gives $Q[z_i,z_j]=0$ for $i\ne j$.
Their finite spans have arbitrarily large negative dimension inside
any prescribed collision neighbourhood. Hence the local index is infinite. The strict
spectral alternatives follow from \Cref{thm:dichotomy}.
\end{proof}

This zero-or-infinity alternative is purely local and does not depend
on Newtonian dynamics. A positive finite Morse index may of course be
associated with a fixed collision neighbourhood, with a larger
trajectory segment, or with a prescribed boundary-value problem.
What cannot occur is a positive finite value of the index remaining
arbitrarily close to the singular endpoint.

\subsection{Critical models and the meaning of a sharp threshold}

At $b=-\frac14,$ the constant zeroth-order term in
\eqref{eq:log-form} vanishes. A perturbation tending to zero may then
change the index. The following scalar forms share the same limiting
matrix $B$ but have opposite index behaviours.

\begin{proposition}[Two outcomes with the same critical coefficient]
\label{prop:critical}
Fix
$\ell>\varepsilon>0$
and, for $c\ge0$, consider
\begin{equation}\label{eq:critical-model}
Q_c[u]
=
\int_0^\varepsilon
\left(
|u'|^2
-
\frac{|u|^2}{4x^2}
-
\frac{c|u|^2}
{x^2\log^2(\ell/x)}
\right)
\mathrm dx
\end{equation}
on $C_c^\infty(0,\varepsilon)$.

Then $\nminus(Q_c)=0 \qquad \text{for }0\le c\le\frac14,$ whereas $\nminus(Q_c)=+\infty \qquad \text{for }c>\frac14.$ For every $c\ge0$, the coefficient multiplying $x^{-2}$ satisfies $-\frac14-\frac{c}{\log^2(\ell/x)} \longrightarrow -\frac14 \qquad \text{as }x\downarrow0.$ Thus all these forms have the same limiting critical Bessel coefficient.
\end{proposition}

\begin{proof}
With $s_0=\log(\ell/\varepsilon)>0$, the first logarithmic change gives
\begin{equation*}
Q_c[u]=\int_{s_0}^\infty
\left(|v'|^2-\frac{c}{s^2}|v|^2\right)\,\mathrm ds.
\end{equation*}
For $c\le1/4$, extend $v$ by zero to $(0,s_0)$ and apply Hardy's
inequality on $(0,\infty)$; the form is nonnegative.
For $c>1/4$, set $s=e^\tau$ and $v(s)=\sqrt{s}\,w(\tau)$.
The mixed derivative integrates to zero, leaving
\begin{equation*}
Q_c[u]=\int_{\log s_0}^\infty
\left(|w'|^2-(c-1/4)|w|^2\right)\,\mathrm d\tau.
\end{equation*}
Smooth approximations of Dirichlet sines on intervals of length
greater than $\pi/\sqrt{c-1/4}$, translated to disjoint intervals,
give arbitrarily many negative tests. Pulling them back twice proves
the assertion.
\end{proof}

\begin{remark}[Sensitivity at the critical threshold]
The operator family \eqref{eq:critical-model} shows that the leading limit
$B=-1/4$ with $R(x)\to0$ does not determine the local index: once the strict
Hardy margin of \Cref{lem:margin,prop:friedrichs} vanishes, lower-order terms
can produce either zero or infinite index. Moreover, even for semibounded
critical models the closed form domain need not coincide with
$H_0^1(0,\varepsilon)$, so the Friedrichs domain and finiteness of the index
at equality require additional information on the remainder.
\end{remark}

\subsection{Exact scalar count and endpoint convention}

Infinite index is a qualitative conclusion. For computations and
finite-index obstructions it is useful to determine how many negative
directions are already present on a truncated interval $\rho<x<\varepsilon$
before the singular endpoint $x=0$ is reached. The logarithmic transformation
converts this problem into a matrix Schr\"odinger form on an interval of
length $\log(\varepsilon/\rho)$ with a constant limiting coefficient. We first
compute the exact scalar model and fix the endpoint convention, and then show
in the next subsection that vanishing and bounded matrix perturbations preserve
the leading logarithmic density.

For $0<\rho<\varepsilon$ let
\[
Q_b^{\rho,\varepsilon}[u]
=
\int_\rho^\varepsilon
\left(
|u'(x)|^2+\frac{b}{x^2}|u(x)|^2
\right)\,\mathrm dx,
\qquad
u\in H_0^1(\rho,\varepsilon).
\]
Set $L=\log\frac{\varepsilon}{\rho}.$ For $a\ge0$, define
\begin{equation*}
F(a)
=
\#\{j\in\mathbb N:j<a\}
=
\max\{0,\lceil a\rceil-1\},
\qquad
\mathbb N=\{1,2,\ldots\}.
\end{equation*}
The strict inequality in this definition is important: a zero
eigenvalue contributes to the nullity but not to the Morse index.

The scalar count below fixes both the endpoint convention and the
normalization of the logarithmic density.

\begin{lemma}[Exact model index]\label{lem:exact-count}
If $b\ge-\frac14,$ then $\nminus(Q_b^{\rho,\varepsilon})=0.$ If $b<-\frac14$ and $\kappa=\sqrt{-b-\frac14},$ then
\begin{equation}\label{eq:exact-count}
\nminus(Q_b^{\rho,\varepsilon})
=
F\left(
\frac{\kappa}{\pi}
\log\frac{\varepsilon}{\rho}
\right).
\end{equation}
In the latter case,
$\dim\ker Q_b^{\rho,\varepsilon}=1$
if and only if $\frac{\kappa}{\pi} \log\frac{\varepsilon}{\rho} \in\mathbb N,$ and otherwise the nullity is zero.
\end{lemma}

\begin{proof}
The congruence $s=\log(\varepsilon/x)$, $u=\sqrt{x}\,v$ turns the
form into $\int_0^L(|v'|^2+(b+1/4)|v|^2)\,\mathrm ds$.
In the Dirichlet sine basis its diagonal coefficients are $\lambda_j=(j\pi/L)^2+b+1/4,\qquad j\in\mathbb N.$ They are all positive if $b\ge-1/4$. Otherwise $\lambda_j<0$ exactly
when $j<\kappa L/\pi$, and equality gives a one-dimensional kernel.
This proves both the count and the endpoint convention. The
transformation preserves inertia, not the unweighted $L^2$ spectrum.
\end{proof}

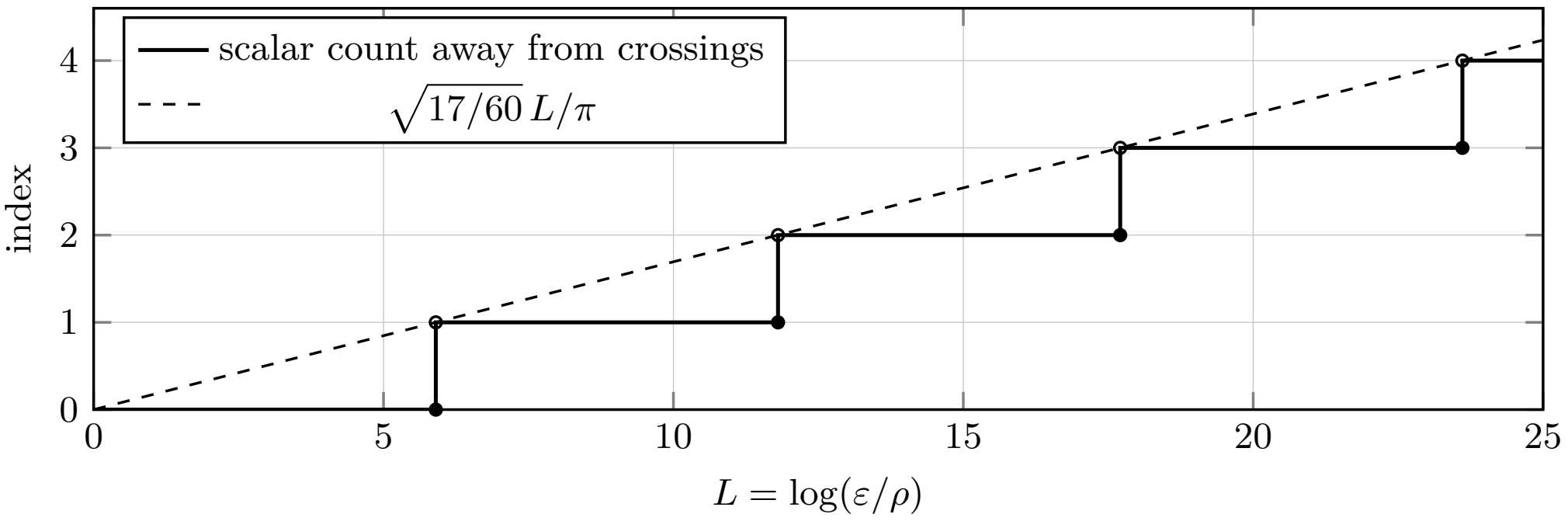
\begin{figure}[tb]
\centering
\begin{tikzpicture}
\begin{axis}[
width=.86\linewidth,
height=5cm,
xlabel={$L=\log(\varepsilon/\rho)$},
ylabel={index},
xmin=0,
xmax=25,
ymin=0,
ymax=4.6,
xtick={0,5,10,15,20,25},
ytick={0,1,2,3,4},
legend style={
at={(.02,.98)},
anchor=north west,
font=\small
},
grid=major,
grid style={gray!45,line width=.25pt}
]
\addplot[black,thick,const plot]
coordinates {
(0,0)
(5.90202490,1)
(11.80404979,2)
(17.70607469,3)
(23.60809959,4)
(25,4)
};
\addlegendentry{scalar count away from crossings}

\addplot[black,dashed,domain=0:25,samples=2]
{sqrt(17/60)*x/pi};
\addlegendentry{$\sqrt{17/60}\,L/\pi$}

\addplot[
only marks,
mark=*,
mark size=1.4pt,
forget plot
]
coordinates {
(5.90202490,0)
(11.80404979,1)
(17.70607469,2)
(23.60809959,3)
};

\addplot[
only marks,
mark=o,
mark size=1.4pt,
mark options={fill=white},
forget plot
]
coordinates {
(5.90202490,1)
(11.80404979,2)
(17.70607469,3)
(23.60809959,4)
};
\end{axis}
\end{tikzpicture}
\caption{For the scalar Euler eigendirection $b=-8/15$ one has
$\kappa=\sqrt{17/60}$. The exact count is
$F(\kappa L/\pi)$. At a crossing value
$\kappa L/\pi\in\mathbb N$, the new direction belongs to the kernel and
is therefore not yet counted in the Morse index. The dashed line gives
the leading logarithmic growth.}
\label{fig:count}
\end{figure}

If $B=B^T$ is a constant $n\times n$ matrix with eigenvalues
$b_1,\ldots,b_n$, counted with multiplicity, an orthogonal
diagonalization gives
\begin{equation}\label{eq:constant-matrix-count}
\nminus(Q_B^{\rho,\varepsilon})
=
\sum_{\substack{1\le j\le n\\ b_j<-1/4}}
F\left(
\frac{\sqrt{-b_j-1/4}}{\pi}
\log\frac{\varepsilon}{\rho}
\right).
\end{equation}
In particular, a scalar supercritical eigendirection contributes asymptotically
$\frac{\sqrt{-b-1/4}}{\pi}$
negative directions per unit of
$\log(\varepsilon/\rho)$ (Figure~\ref{fig:count}). This exact computation
fixes the physical-time normalization used below.

\subsection{Logarithmic index density and simultaneous clusters}
\label{sec:growth}

Consider the quadratic form
\begin{equation*}
Q[z]
=
\int_\rho^\varepsilon
\left(
|z'|^2
+
x^{-2}\langle(B+R(x))z,z\rangle
+
\langle E(x)z,z\rangle
\right)\,\mathrm dx
\end{equation*}
on $H_0^1((\rho,\varepsilon);\mathbb R^n),$ and define
\begin{equation*}
\mathcal N(\rho,\varepsilon)
=
\nminus\!\left(
Q;
H_0^1((\rho,\varepsilon);\mathbb R^n)
\right).
\end{equation*}
Since $\rho>0$, this is a regular finite-interval problem. In
particular $\mathcal N(\rho,\varepsilon)<\infty$, and no choice of
selfadjoint realization at the singular endpoint $x=0$ is involved.

To compare an interval with its subintervals after imposing Dirichlet
conditions at interior cuts, we recall an elementary linear-algebra bound
that will also be used in Sections~\ref{sec:localization} and~\ref{sec:beyond}.

\begin{lemma}[Index under a finite-codimension restriction, {\cite[Lemma~D.8]{HPW}}]
\label{lem:codim}
Let $Q$ be a quadratic form on a real vector space $H$, and let $H_0\subset H$ be a subspace of codimension at most $r$. Then
\begin{equation*}
\nminus(Q|_{H_0})
\le
\nminus(Q)
\le
\nminus(Q|_{H_0})+r.
\end{equation*}
The assertion remains valid when one or both indices are infinite.
\end{lemma}

\begin{proof}
This is \cite[Lemma~D.8]{HPW}. Indeed, every finite-dimensional negative
space $V$ satisfies $\dim(V\cap H_0)\ge\dim V-r$; taking the supremum
of $\dim V$ proves the upper bound. The lower bound is immediate from
inclusion.
\end{proof}

For a partial collision, the coefficients are matrix valued and contain
vanishing and bounded errors. The next theorem shows that these errors
do not change the leading logarithmic count, whose coefficient sums
over the cluster eigendirections.

\begin{theorem}[Logarithmic index density]\label{thm:growth}
Let
\[
B=B^T\in\mathbb R^{n\times n},
\qquad
R(x)=R(x)^T,
\qquad
R(x)\longrightarrow0
\quad\text{as }x\downarrow0,
\]
and let $E(x)=E(x)^T$ be bounded near zero. Assume that the coefficients are continuous on
every compact subinterval of $(0,\varepsilon]$.

If $b_1,\ldots,b_n$ are the eigenvalues of $B$, counted with multiplicity, then
\begin{equation}\label{eq:density}
\lim_{\rho\downarrow0}
\frac{\mathcal N(\rho,\varepsilon)}
{\log(\varepsilon/\rho)}
=
\mathcal D(B),
\end{equation}
where
\begin{equation*}
\mathcal D(B)
:=
\frac1\pi
\sum_{j=1}^n
\sqrt{\left(-b_j-\frac14\right)_+}.
\end{equation*}
Equivalently,
\begin{equation*}
\mathcal N(\rho,\varepsilon)
=
\mathcal D(B)
\log\frac{\varepsilon}{\rho}
+
o\left(
\log\frac{\varepsilon}{\rho}
\right).
\end{equation*}

For the cluster reduction of \Cref{thm:bessel},
\begin{equation}\label{eq:cluster-density-additivity}
\mathcal D(\mathbb B)
=
\sum_{\mathcal C\in\mathcal P_{\rm coll}(T)}
\mathcal D(\widehat B_{\mathcal C}).
\end{equation}
\end{theorem}

\begin{proof}
Set
\[
 s_0=\log(\ell/\varepsilon),\qquad
 S=\log(\ell/\rho),\qquad x(s)=\ell e^{-s}.
\]
By the logarithmic change of variables, the quadratic form on the
truncated collision neighbourhood is congruent to
\begin{equation*}
 \widetilde Q[v]
 =\int_{s_0}^{S}
 \bigl(|v'(s)|^2+\langle(A_\infty+H(s))v(s),v(s)\rangle\bigr)\,\mathrm ds,
\end{equation*}
acting on $H_0^1((s_0,S);\mathbb R^n)$, where
\[
 A_\infty=B+\frac14 I,
 \qquad H(s)=R(x(s))+x(s)^2E(x(s)).
\]
The perturbation tends to zero in operator norm. Indeed, the Bessel
reduction yields $\|R(x)\|\to0$ as $x\downarrow0$ and
$\|E(x)\|\le C_0$; hence
\[
 \|H(s)\|
 \le\|R(\ell e^{-s})\|+C_0\ell^2e^{-2s}
 \longrightarrow0\qquad(s\to+\infty).
\]
Thus the inverse-square part approaches the constant matrix
$A_\infty$, whereas the contribution from bounded inter-cluster
couplings vanishes exponentially in logarithmic time.

Fix $\eta>0$. Choose $s_1\ge s_0$ sufficiently large that
$\|H(s)\|\le\eta$ for every $s\ge s_1$; throughout the argument
$s_1$ is fixed independently of $S$. For $S>s_1$, denote by
$\widetilde Q_{(s_1,S)}$ the restriction of the same integral
expression to $H_0^1((s_1,S);\mathbb R^n)$. On this space introduce
the constant-coefficient comparison forms
\[
 Q_\pm[v]
 :=\int_{s_1}^{S}
 \bigl(|v'|^2+\langle(A_\infty\pm\eta I)v,v\rangle\bigr)
 \,\mathrm ds.
\]
Since $-\eta I\le H(s)\le\eta I$ as quadratic forms,
\[
 Q_-[v]\le\widetilde Q_{(s_1,S)}[v]\le Q_+[v]
 \qquad\text{for all }v\in H_0^1((s_1,S);\mathbb R^n).
\]
The negative index is monotone in the reverse direction; therefore
\begin{equation*}
 \nminus(Q_+)\le\nminus(\widetilde Q_{(s_1,S)})
 \le\nminus(Q_-).
\end{equation*}

We now compare this restricted index with that of the full form.
Let $m_0$ be the negative index of the restriction of
$\widetilde Q$ to $H_0^1((s_0,s_1);\mathbb R^n)$. Since
$(s_0,s_1)$ is a fixed regular interval, $m_0<\infty$ and is
independent of $S$. Requiring $v(s_1)=0$ imposes at most $n$
independent linear conditions on $H_0^1((s_0,S);\mathbb R^n)$.
On that subspace the form is the orthogonal direct sum, in the
quadratic-form sense, of the restrictions to $(s_0,s_1)$ and
$(s_1,S)$. The finite-codimension index inequality
\cite[Lemma~D.8]{HPW}, recalled in \Cref{lem:codim}, consequently gives
\begin{equation*}
 m_0+\nminus(\widetilde Q_{(s_1,S)})
 \le\nminus(\widetilde Q)
 \le m_0+\nminus(\widetilde Q_{(s_1,S)})+n.
\end{equation*}
In particular, the difference between the full negative index and
the index on the long interval $(s_1,S)$ is bounded independently
of $S$.

Let $b_1,\dots,b_n$ denote the eigenvalues of $B$, counted with
multiplicity. By the exact constant-matrix count
\eqref{eq:constant-matrix-count}, applied to $A_\infty\pm\eta I$
on an interval of length $S-s_1$, the preceding comparisons yield
\begin{align*}
 \liminf_{S\to\infty}
 \frac{\nminus(\widetilde Q)}{S-s_0}
 &\ge\frac1\pi\sum_{j=1}^n
 \sqrt{(-b_j-\frac14-\eta)_+},\\
 \limsup_{S\to\infty}
 \frac{\nminus(\widetilde Q)}{S-s_0}
 &\le\frac1\pi\sum_{j=1}^n
 \sqrt{(-b_j-\frac14+\eta)_+}.
\end{align*}
Here we used $(S-s_1)/(S-s_0)\to1$ and the fact that the
fixed-index and codimension errors, $m_0$ and $n$, disappear after
division by $S-s_0$. Letting $\eta\downarrow0$ proves
\eqref{eq:density}. An eigenvalue $b_j=-1/4$ contributes nothing
to the leading logarithmic density; the perturbation may nonetheless
produce unbounded, but sublinear, index growth in that critical case.

Finally, for the cluster matrix \eqref{eq:Bfull}, the spectrum of
$B$ is the multiset union of the spectra of the internal cluster
matrices and the $d(p-1)$ zeros from the barycentric variables.
Since $0>-1/4$, these additional eigenvalues contribute zero to the
density. The resulting sum of the internal contributions is precisely
\eqref{eq:cluster-density-additivity}.
\end{proof}

Thus bounded inter-cluster coupling does not alter the leading
logarithmic index density.

The next estimate certifies negative directions on a finite regular
interval, provided the coefficient bound holds throughout that interval.

\begin{corollary}[A finite-window certificate]
\label{cor:window-certificate}
Let $e\in\mathbb R^n$ be a fixed unit vector. Suppose that, throughout
the complete interval
$\rho<x<\varepsilon,$
one has
\begin{equation}\label{eq:window-assumption}
\left\langle
\bigl(B+R(x)+x^2E(x)\bigr)e,e
\right\rangle
+\frac14
\le
-\kappa_0^2
<0.
\end{equation}
Then
\begin{equation}\label{eq:window-count}
\mathcal N(\rho,\varepsilon)
\ge
F\left(
\frac{\kappa_0}{\pi}
\log\frac{\varepsilon}{\rho}
\right).
\end{equation}
In particular, $\mathcal N(\rho,\varepsilon)\ge k+1$ whenever
\begin{equation}\label{eq:window-certificate}
\log\frac{\varepsilon}{\rho}
>
\frac{(k+1)\pi}{\kappa_0}.
\end{equation}
\end{corollary}

\begin{proof}
Restrict the logarithmic form to $v=fe$. Assumption
\eqref{eq:window-assumption} bounds it above by
$\int(|f'|^2-\kappa_0^2|f|^2)\,\mathrm ds$ on an interval of length
$\log(\varepsilon/\rho)$. The negative sine modes counted in
\Cref{lem:exact-count} remain negative for the actual form. This gives
\eqref{eq:window-count}; under \eqref{eq:window-certificate}, the
first $k+1$ modes are strictly negative.
\end{proof}

The estimate gives a quantitative certificate only when
\eqref{eq:window-assumption} is verified on the whole interval
$(\rho,\varepsilon)$. If a fixed unit vector $e$ satisfies $\langle Be,e\rangle<-1/4$, then
$R(x)\longrightarrow0$ and boundedness of $E$ imply
\eqref{eq:window-assumption}, for some $\kappa_0>0$, throughout a
sufficiently small punctured neighbourhood of zero, though by themselves
they do not provide an explicit value of $\varepsilon$. A numerical implementation must therefore
either obtain a rigorous bound on the remainder or work directly with
the actual matrix coefficient. Pointwise sampling without a certified
error estimate is not sufficient for \Cref{cor:window-certificate}.

For a spatial Euler triple, suppose that \eqref{eq:window-assumption}
holds throughout a window for every unit vector in a fixed admissible
two-dimensional transverse bending space, with the same $\kappa_0$.
If the logarithmic length exceeds $\pi/\kappa_0$, the first Dirichlet sine
mode times these bending vectors spans a two-dimensional negative space.
Two disjoint such windows would give four independent negative directions
by extension by zero, which an index bound of three rules out.

\begin{remark}[Comparison with total-collision growth]
\label{rem:HOY-normalization}
Logarithmic Morse-index growth for total collisions has been studied
previously, in particular in \cite{HOY21}. The new feature of
\Cref{thm:growth} is that the singular coefficient is the direct sum of
the matrices associated with the individual colliding clusters, while
all inter-cluster interactions appear only as a bounded perturbation.
The latter becomes $x^2E(x)=o(1)$ in logarithmic coordinates and hence
does not affect the leading density.

For one cluster, let $\mu$ denote an eigenvalue of the constrained
shape Hessian. By \eqref{eq:threshold-conversion},
\[
b
=
\frac29
\left(
\frac{\mu}{U_0}-1
\right),
\]
and therefore
\[
-b-\frac14
=
\frac29
\left(
-\frac{\mu}{U_0}-\frac18
\right).
\]
Thus the density contributed by one cluster can equivalently be written
as
\begin{equation}\label{eq:shape-density}
\mathcal D
=
\frac{\sqrt2}{3\pi}
\sum_{\mu<-U_0/8}
\sqrt{
-\frac{\mu}{U_0}-\frac18
},
\end{equation}
where eigenvalues are counted with multiplicity.

Any comparison of \eqref{eq:shape-density} with formulas in the
total-collision literature must use the same physical time variable,
the same logarithmic interval, and the same multiplicity convention.
The normalization in the present paper is fixed independently by the
exact Dirichlet computation \eqref{eq:exact-count}; no asymptotic
counting constant is imported from a rescaled Hamiltonian system.
In particular, for a single cluster the coefficient in
\eqref{eq:shape-density} is twice the coefficient in Theorem~1.1(a) of
the preprint version
\href{https://arxiv.org/abs/1910.02268v2}{arXiv:1910.02268v2} of
\cite{HOY21}. Both formulas use physical time on one side of the
collision; with the rescaling $\mathrm d\tau=r^{-3/2}\,\mathrm dt$ used
there, the radial estimate $r^3/x^2\to \frac92 U_0$ yields
$|\tau|/|\log|t-T||\to 2/(3\sqrt{2U_0})$, and the planar equal-mass
Euler homothetic solution (\Cref{cor:Euler}) gives the independent
spectral check $\mathcal D=\sqrt{17/60}/\pi$.
\end{remark}

We can now assemble the proof of \Cref{thm:main}.

\begin{proof}[Proof of \Cref{thm:main}]
In the standing isolated-collision setting, \cite[Theorem~1.5 and Remark~1.6]{WY26}
supplies the fixed-frame limiting property \textbf{(LC)} for every colliding
cluster $\cC\in\cP_{\rm coll}(T)$, and \Cref{prop:sundman} gives the radial
asymptotics \eqref{eq:sundman}. \Cref{thm:bessel} then brings the full second
variation on $(T-\varepsilon_0,T)$ into the constant mass-orthonormal Bessel
form \eqref{eq:full-form}--\eqref{eq:E-bound}, where each Euclidean block
$\widehat B_{\cC}$ is unitarily equivalent to $B_{\cC}$ and hence has the same
spectrum with multiplicities. \Cref{thm:dichotomy} yields the strict coercivity
and infinite-index criteria. Finally, \Cref{thm:growth} gives the truncated
logarithmic growth limit \eqref{eq:growth-intro}, with simultaneous cluster
densities adding by \eqref{eq:cluster-density-additivity}.
\end{proof}

\section{Localization and the finite Morse index}
\label{sec:localization}

The logarithmic counting estimates determine the leading growth of the
index near a collision. For finite indices, however, bounded
perturbations cannot in general be discarded: they may move finitely
many eigenvalues across zero. The appropriate statements are therefore
comparison inequalities rather than exact additivity formulas.

There are two distinct localization mechanisms. Variations supported on
disjoint time intervals are exactly independent, because the second
variation is a local integral form. By contrast, different clusters
colliding at the same time occupy the same time interval and are coupled
through the bounded external Hessian. Their finite indices are therefore
only comparable to the indices of the uncoupled cluster forms. Finally,
cutting one time interval into several pieces introduces a
finite-codimension correction through the trace conditions at the cuts.

\subsection{Localization by disjoint time supports}

Let $J_1,\ldots,J_r$ be pairwise disjoint open intervals contained in the collision-free
time set of a trajectory. They may lie near different collision times,
or at different scales near the same collision time. For each $j$,
define
$m(J_j) = \nminus\!\left( Q; C_c^\infty(J_j;\mathbb R^n) \right).$

Disjoint time supports have zero mixed terms, so their negative
dimensions add.

\begin{proposition}[Local-to-global lower bound]
\label{prop:local-global}
Assume that the global admissible variation space contains the
zero extensions of
\[
C_c^\infty(J_j;\mathbb R^n),
\qquad
j=1,\ldots,r.
\]
Then
\begin{equation*}
\nminus(Q_{\rm global})
\ge
\sum_{j=1}^r m(J_j),
\end{equation*}
with the usual convention that the right-hand side is $+\infty$ if one
of the summands is infinite.

The same conclusion holds for one-sided singular collision
neighbourhoods when their local indices are defined on compact-support
spaces of smooth compactly supported variations.
\end{proposition}

\begin{proof}
Choose finite negative spaces $V_j\subset C_c^\infty(J_j;\R^n)$
and extend them by zero. Disjoint supports and locality give
$Q[V_i,V_j]=0$ for $i\ne j$, so their direct sum is negative and has
dimension $\sum_j\dim V_j$. Taking suprema proves the assertion,
including infinite values. For regular Dirichlet form domains, the
same conclusion follows by approximating a finite negative basis by
smooth compactly supported functions.
\end{proof}

Thus localization in the time variable is exact. Simultaneous
collisions require a different argument: distinct cluster variables are
kinetically orthogonal, but the bounded external interaction may contain
mixed terms between them.

\subsection{Simultaneous clusters: shifted-form comparison}

Let $J=(\rho,\varepsilon), \qquad 0<\rho<\varepsilon,$ or, in the strictly subcritical regime, $J=(0,\varepsilon).$ In the latter case all forms are understood on their Friedrichs form
domains.

In the mass-orthonormal cluster coordinates of
\Cref{thm:bessel}, write $z = \left( z_{\mathcal Z}, (z_{\cC})_{\cC\in\mathcal P_{\rm coll}(T)} \right).$ Define the uncoupled form
\begin{equation*}
Q_{\rm dec}
=
Q_{\mathcal Z}
\oplus
\bigoplus_{\cC\in\mathcal P_{\rm coll}(T)}
Q_{\cC},
\end{equation*}
where
$Q_{\mathcal Z}[z_{\mathcal Z}] = \int_J |z_{\mathcal Z}'|^2\,\mathrm dx,$
and
\[
Q_{\cC}[z_{\cC}]
=
\int_J
\left(
|z_{\cC}'|^2
+
x^{-2}
\left\langle
(\widehat B_{\cC}+R_{\cC}(x))z_{\cC},
z_{\cC}
\right\rangle
\right)\mathrm dx.
\]
Thus $Q_{\cC}$ contains the complete singular internal coefficient,
including the remainder $R_{\cC}$.

The full form is
\begin{equation*}
Q_{\rm full}[z]
=
Q_{\rm dec}[z]
+
\int_J
\langle E(x)z(x),z(x)\rangle\,\mathrm dx.
\end{equation*}

The shifted comparison below accounts for eigenvalues that bounded
interaction can move through zero on a fixed interval.

\begin{proposition}[Controlled cluster comparison]
\label{thm:coupling}
Assume $\|E(x)\|\le C_0 \qquad \text{for a.e. }x\in J.$ Then
\begin{equation}\label{eq:coupling-bound}
\nminus\!\left(
Q_{\rm dec}
+
C_0\|\cdot\|_{L^2(J)}^2
\right)
\le
\nminus(Q_{\rm full})
\le
\nminus\!\left(
Q_{\rm dec}
-
C_0\|\cdot\|_{L^2(J)}^2
\right).
\end{equation}

Moreover, the two outside forms split exactly into the corresponding
shifted cluster and barycentric forms. In particular,
\begin{equation}\label{eq:cluster-lower}
\nminus(Q_{\rm full})
\ge
\sum_{\cC\in\mathcal P_{\rm coll}(T)}
\nminus\!\left(
Q_{\cC}
+
C_0\|\cdot\|_{L^2(J)}^2
\right).
\end{equation}
\end{proposition}

\begin{proof}
The bound on $E$ gives the form inequalities $Q_{\rm dec}-C_0\|\cdot\|_{L^2}^2 \le Q_{\rm full}\le Q_{\rm dec}+C_0\|\cdot\|_{L^2}^2.$ Monotonicity of the negative index proves \eqref{eq:coupling-bound}.
Both the kinetic energy and the $L^2$ norm split in the fixed
mass-orthogonal coordinates, so each shifted form is an exact direct
sum. The positively shifted barycentric form is nonnegative. Summing
the remaining block indices gives \eqref{eq:cluster-lower}.
\end{proof}

When the cluster forms are semibounded and represented by
selfadjoint operators with compact resolvent, the lower bound
\eqref{eq:cluster-lower} has a simple spectral interpretation: $\nminus\!\left( Q_{\cC}+C_0\|\cdot\|_{L^2}^2 \right)$ is exactly the number, counted with multiplicity, of eigenvalues of the
cluster operator lying strictly below $-C_0$. Thus an eigenvalue that is
negative but close to zero is not, by itself, a robust contribution to
the finite index of the coupled problem. A bounded coupling may move it
through zero.

The estimate may of course be sharpened if one has more precise
blockwise information on $E$; the constant $C_0$ is only a uniform
operator-norm bound.

\begin{example}[Why an $O(1)$ perturbation matters]
Consider on $H_0^1(0,1)$ the quadratic form
\[
Q_\delta[u]
=
\int_0^1
\left(
|u'|^2-(\pi^2+\delta)|u|^2
\right)\mathrm dx,
\qquad
0<\delta<3\pi^2.
\]
The corresponding Dirichlet eigenvalues are $\lambda_j = j^2\pi^2-(\pi^2+\delta), \qquad j=1,2,\ldots.$ Hence $\lambda_1=-\delta<0, \qquad \lambda_2=3\pi^2-\delta>0,$ so the form has exactly one negative direction.

If the bounded potential $2\delta$ is added, then $\widetilde\lambda_1 = -\delta+2\delta = \delta>0,$ and $\widetilde\lambda_j>0 \qquad \text{for every }j\ge2.$ Thus the perturbed form has index zero. This elementary regular example
shows why a bounded coupling cannot be ignored when one wants an exact
finite index, even though it has no effect on the leading logarithmic
density near a supercritical collision.
\end{example}

\subsection{Finite-codimension gluing at a regular cut}

We finally quantify the error produced by joining adjacent time
intervals. Imposing a Dirichlet condition at an interior cut removes
exactly the trace variables at that point; by \Cref{lem:codim}, removing
that condition can change the index by at most the dimension of the trace
space.

\begin{proposition}[Dirichlet gluing bound]
\label{prop:gluing}
Let $Q$ be an integral quadratic form with form domain
$H_0^1((a,b);\mathbb R^n),$
where the endpoints are either regular or are equipped with the strict
subcritical Friedrichs condition described above. Let $c\in(a,b)$ be a regular interior point. Denote by
\[
m(a,c)
\qquad\text{and}\qquad
m(c,b)
\]
the indices of the two restricted forms, with a Dirichlet condition
imposed at $c$. Then
\begin{equation}\label{eq:gluing}
m(a,c)+m(c,b)
\le
\nminus(Q)
\le
m(a,c)+m(c,b)+n.
\end{equation}

More generally, if $r$ regular interior cuts are imposed, the total
correction in the upper bound is at most $rn$.
\end{proposition}

\begin{proof}
Evaluation $z\mapsto z(c)$ is continuous and onto $\R^n$; a compactly
supported scalar bump equal to one at $c$ realizes any prescribed value.
Its kernel therefore has codimension $n$ and identifies, by restriction,
with $H_0^1(a,c)\oplus H_0^1(c,b)$. Locality makes the restricted form
the direct sum of the two Dirichlet problems. Apply \Cref{lem:codim}.
For $r$ cuts the combined trace map has codimension at most $rn$.
\end{proof}

Consequently, if the form is coercive on a sufficiently small
neighbourhood of a collision time and has finite index on the remaining
compact regular segment, then the full index is finite. The gluing
estimate does \emph{not} imply that every negative direction is
supported entirely inside one of the two pieces: a variation crossing
the cut may contribute additional negative directions, but their number
is bounded by the trace dimension $n$.

The correction $n$ is therefore a finite-codimension effect associated
with removing the artificial Dirichlet condition at the cut. It is
different from the contribution of simultaneous colliding clusters,
which is governed instead by the coupling comparison
\eqref{eq:coupling-bound}. More general boundary conditions can be
treated by the same principle once the corresponding trace space and
its codimension are specified.

\subsection{Dirichlet exhaustion of the Friedrichs form domain}

In the strictly subcritical regime, the singular Morse index on a fixed
collision neighbourhood can be computed by regular Dirichlet problems
whose left endpoint approaches the collision. Over the next three subsections
we record the exhaustion argument, the regular Morse--Maslov phase-space
convention, and the resulting singular index representation. It is important
to distinguish two limiting procedures: sending $\rho\downarrow0$ exhausts a
\emph{fixed} collision neighbourhood $(0,\varepsilon)$ and recovers its
Friedrichs index, whereas sending $\varepsilon\downarrow0$ shrinks the
neighbourhood itself and leads to the local collision index $m_T^{\rm loc}$.

Assume the strict subcritical hypotheses of
\Cref{prop:friedrichs} on $(0,\varepsilon)$, and let $L_F$ denote the
Friedrichs realization of
$L=-\frac{\mathrm d^2}{\mathrm dx^2}+V(x)$
with Dirichlet condition at the regular endpoint $x=\varepsilon$.

For $0<\rho<\varepsilon,$ let $L_{\rho,\varepsilon}$ be the regular Dirichlet realization of
$L$ on $(\rho,\varepsilon)$. Its quadratic-form domain is $H_0^1((\rho,\varepsilon);\mathbb R^n).$ Extending a function by zero on $(0,\rho)$ identifies this space with a
closed subspace of $H_0^1((0,\varepsilon);\mathbb R^n),$ and the truncated quadratic form agrees with the Friedrichs form on
that subspace.

Regular Dirichlet truncations recover the Friedrichs index on a fixed
singular neighbourhood \cite{HPW}. The test-function version remains
valid without a Friedrichs extension.

\begin{proposition}[Dirichlet exhaustion, {\cite[Theorem~5.2]{HPW}}]
\label{thm:exhaustion}
For the Friedrichs realization $L_F$ on $(0,\varepsilon)$,
\begin{equation*}
\nminus(L_F)
=
\sup_{0<\rho<\varepsilon}
\nminus(L_{\rho,\varepsilon})
=
\lim_{\rho\downarrow0}
\nminus(L_{\rho,\varepsilon}).
\end{equation*}
Under the strict subcritical hypotheses, the common value is finite and
there exists $\rho_*>0$ such that $\nminus(L_{\rho,\varepsilon}) = \nminus(L_F) \qquad \text{for every }0<\rho<\rho_*.$ This remains true even when $L_F$ has a nontrivial kernel.

More generally, without assuming semiboundedness at the singular
endpoint,
\begin{equation}\label{eq:test-exhaustion}
\nminus\!\left(
Q;C_c^\infty((0,\varepsilon);\mathbb R^n)
\right)
=
\sup_{0<\rho<\varepsilon}
\nminus(L_{\rho,\varepsilon}),
\end{equation}
where the common value may be $+\infty$. In
\eqref{eq:test-exhaustion} no singular selfadjoint realization is
invoked.
\end{proposition}

\begin{proof}
The Friedrichs equality follows from \cite[Theorem~5.2]{HPW} with the
regular endpoint at $\varepsilon$; its hypotheses hold by
\Cref{prop:friedrichs}, as the differential expression is regular at
$\varepsilon$ and the form on $C_c^\infty((0,\varepsilon);\R^n)$ is
semibounded (without any Fredholm requirement). Zero extension nests
the truncated form domains, so their negative indices increase to the
finite integer $\nminus(L_F)$ and therefore stabilize, unaffected by
any kernel of $L_F$.

For \eqref{eq:test-exhaustion}, every finite negative space in the
space of smooth compactly supported functions has a basis supported in one $(\rho,\varepsilon)$.
Conversely, a negative basis of a regular Dirichlet form can be
approximated by smooth compactly supported functions on that interval.
These two inclusions of negative spaces prove the equality of suprema
without semiboundedness. Only this compact-support statement is used at a
supercritical endpoint.
\end{proof}

\begin{remark}[Exhaustion versus localization]
The preceding argument is entirely a form-domain argument. It does not
differentiate the singular endpoint. Moreover, $\rho\downarrow0$ and $\varepsilon\downarrow0$ play fundamentally different roles. The first exhausts a fixed
neighbourhood $(0,\varepsilon)$ and computes its Friedrichs index,
whereas the second changes the neighbourhood itself and is used in the
definition of the local collision index.
\end{remark}

\subsection{Regular conjugate points and the Morse--Maslov formula}

Fix $0<\rho<\varepsilon.$ Since $V$ is continuous on the compact interval
$[\rho,\varepsilon]$, consider the matrix Jacobi equation
\begin{equation*}
-Y''(x)+V(x)Y(x)=0,
\qquad
Y(\rho)=0,
\qquad
Y'(\rho)=I_n.
\end{equation*}
The matrix solution $Y$ is of class $C^2$.

A point $c\in(\rho,\varepsilon]$ is said to be conjugate to $\rho$ if $\ker Y(c)\neq\{0\}.$ Its multiplicity is $\dim\ker Y(c).$ Indeed, if $a\in\ker Y(c),$ then $u(x)=Y(x)a$ is a nontrivial Jacobi field satisfying
$u(\rho)=u(c)=0.$

We always order phase-space coordinates as $(p,q)$, with
$q=u$ and $p=\mathrm du/\mathrm dx$. Set
\begin{equation}\label{eq:omega}
 \omega((p,q),(\widetilde p,\widetilde q))
 =\langle p,\widetilde q\rangle-\langle q,\widetilde p\rangle
 =\langle J(p,q),(\widetilde p,\widetilde q)\rangle,
 \qquad J=\begin{pmatrix}0&-I\cr I&0\end{pmatrix}.
\end{equation}
Thus $\Lambda_D=\R^n\oplus\{0\}$ and the Cauchy-data path is
\begin{equation*}
 \Lambda_\rho(x)=\{(Y'(x)a,Y(x)a):a\in\R^n\}.
\end{equation*}
The first-order system is
$\mathrm d(p,q)/\mathrm dx=(Vq,p)$.
Symmetry of $V$ gives $Y^TY'-Y'^TY=0$; uniqueness of the Cauchy
problem gives rank $n$. Hence $\Lambda_\rho(x)$ is Lagrangian and
$\Lambda_\rho(c)\cap\Lambda_D =\{(Y'(c)a,0):a\in\ker Y(c)\}.$
With the crossing form defined as $\Gamma_c(z)=\omega(z,\dot z)$,
\begin{equation}\label{eq:crossing-form}
 \Gamma_c((Y'(c)a,0))
 =\omega((Y'(c)a,0),(Y''(c)a,Y'(c)a))
 =|Y'(c)a|^2>0\quad(a\ne0).
\end{equation}
Here $a\in\ker Y(c)$, and $Y'(c)a\ne0$ by uniqueness. This fixes
both the coordinate order and the Maslov sign: regular Dirichlet
crossings contribute positively, as in the $(p,q)$ convention of
\cite{HPW}. Since $x=T-t$, $p=\mathrm du/\mathrm dx$ is the momentum
for the reversed endpoint coordinate, not $\mathrm du/\mathrm dt$.

\begin{definition}[Open-interval Dirichlet Maslov count]
\label{def:maslov}
With the symplectic convention \eqref{eq:omega}, define
\begin{equation}\label{eq:maslov-count}
\mu_D(\Lambda_\rho;\rho,\varepsilon)
=
\sum_{\rho<c<\varepsilon}
\operatorname{sign}\Gamma_c.
\end{equation}
Since every crossing is positive,
\begin{equation*}
\mu_D(\Lambda_\rho;\rho,\varepsilon)
=
\sum_{\rho<c<\varepsilon}
\dim\ker Y(c).
\end{equation*}

Neither endpoint contributes. In particular, the forced initial
intersection at $x=\rho$ is omitted. If $\ker Y(\varepsilon)\neq\{0\},$ the terminal intersection contributes to the nullity of the Dirichlet
operator, but not to its negative index.

Thus \eqref{eq:maslov-count} is the open-interval normalization of the
Dirichlet Maslov count used throughout this paper.
\end{definition}

With this convention, interior conjugate points contribute to the
negative index and terminal kernel elements contribute to nullity.

\begin{proposition}[Regular Morse--Maslov formula, {\cite[Theorem~5.1]{HPW}}]
\label{thm:regular-maslov}
Let $V\in C([\rho,\varepsilon];\operatorname{Sym}(n,\mathbb R)).$ Then
\begin{equation*}
\nminus(L_{\rho,\varepsilon})
=
\sum_{\rho<c<\varepsilon}
\dim\ker Y(c)
=
\mu_D(\Lambda_\rho;\rho,\varepsilon),
\end{equation*}
and
\begin{equation*}
\dim\ker L_{\rho,\varepsilon}
=
\dim\ker Y(\varepsilon).
\end{equation*}
\end{proposition}

\begin{proof}
The first equality is the classical regular Morse index theorem, in
the Dirichlet case of \cite[Theorem~5.1]{HPW}. All its hypotheses are
automatic here: the interval is regular, the leading coefficient is
the identity, and the Dirichlet operator has compact resolvent and a
semibounded form. Equivalently, start with a short positive interval
and increase its right endpoint. At a conjugate point $c$ the
domain-variation form on the kernel is
\begin{equation*}
\mathcal H_c(u,v)=-\langle u'(c),v'(c)\rangle.
\end{equation*}
It is negative definite by uniqueness of the Jacobi Cauchy problem;
hence exactly $\dim\ker Y(c)$ eigenvalues enter the negative spectrum.
A crossing at the terminal endpoint gives a kernel, not a negative
eigenvalue. The positive crossing form \eqref{eq:crossing-form} gives
the stated Maslov normalization. Finally, $u=Ya$ identifies the
Dirichlet kernel with $\ker Y(\varepsilon)$.
\end{proof}

\subsection{The singular index formula and boundary conditions}
\label{sec:maslov}

Dirichlet exhaustion and the regular Morse--Maslov formula now give
the singular index representation needed for the partial-collision
problem.

\begin{corollary}[Fixed-neighbourhood singular index formula]
\label{cor:singular-maslov}
Assume strict subcriticality at $x=0$ and impose the Dirichlet
condition at $x=\varepsilon$. Then
\begin{equation}\label{eq:singular-maslov}
\nminus(L_F)
=
\lim_{\rho\downarrow0}
\mu_D(\Lambda_\rho;\rho,\varepsilon).
\end{equation}
The limit is finite and eventually constant. More precisely, there
exists $\rho_*>0$ such that
$\mu_D(\Lambda_\rho;\rho,\varepsilon) = \nminus(L_F) \qquad \text{for every }0<\rho<\rho_*.$

If instead the singular coefficient is supercritical, the corresponding
regular Dirichlet indices tend to $+\infty$ as $\rho\downarrow0$ and
satisfy the logarithmic asymptotics of \Cref{thm:growth}. No
Friedrichs realization at the singular endpoint is used in that case.
\end{corollary}

\begin{proof}
Combine \Cref{thm:exhaustion,thm:regular-maslov}. In the semibounded
case the integer-valued indices stabilize, including when $L_F$ has a
kernel. In the supercritical case use the compact-support exhaustion instead;
\Cref{lem:supercritical,thm:growth} give divergence and its logarithmic
rate on regular truncations.
\end{proof}

There is an equivalent singular conjugate-point formula requiring only
one Jacobi solution anchored at the regular endpoint. Let
$-X''+VX=0$, $X(\varepsilon)=0$, and $X'(\varepsilon)=I$.
Under the same subcritical hypotheses, \cite[Theorem~5.2]{HPW} gives
\begin{equation*}
\nminus(L_F)=\sum_{0<c<\varepsilon}\dim\ker X(c).
\end{equation*}
This formula and \eqref{eq:singular-maslov} compute the same fixed
Friedrichs index. Neither requires differentiating the singular endpoint
or assuming convergence of $\Lambda_\rho$ in the elementary phase space.

\begin{remark}[Other singular boundary conditions]
For such conditions the appropriate space is
$\beta(A)=D(A^*)/D(A)$, where $A$ is the minimal operator.
The Green form induces a symplectic form on this quotient, and
selfadjoint domains correspond to Lagrangians; the trace construction
is given in \cite[Sections~2--4]{HPW}.
Here $A$ is Fredholm by \cite[Proposition~8.6]{HPW}; the regular
endpoint gives uniqueness for zero Cauchy data, as required in the
boundary-space construction.
If $C$ is the image of $\ker A^*$, $F$ the Friedrichs boundary
Lagrangian, and $\Lambda$ another selfadjoint boundary condition,
\cite[Theorem~6.1]{HPW} gives, for finite indices,
$\nminus(L_\Lambda)-\nminus(L_F)=\iota(C,\Lambda,F)$ with the triple-index
convention of that reference, so changing the singular boundary condition
requires adding this boundary correction to the Dirichlet count.
\end{remark}

There is also a simple spectral-flow representation on the fixed
Friedrichs realization. Since $L_F$ has compact resolvent and finitely
many negative eigenvalues, choose $\sigma>0$ so small that $L_F+\sigma I$ is invertible and $\nminus(L_F+\sigma I)=\nminus(L_F).$ Choose $K>0$ so large that $L_F+(\sigma+K)I>0.$ Then, with the convention that a crossing from negative to positive is
counted positively,
\begin{equation*}
\nminus(L_F)
=
\sflo\left(
L_F+(\sigma+s)I;
\,0\le s\le K
\right).
\end{equation*}
Indeed, the operator domain is fixed, every eigenvalue is translated by
$s$, and every negative eigenvalue crosses zero exactly once. The path
is norm-resolvent continuous by the resolvent identity. The small
positive shift $\sigma$ moves a possible initial kernel to the positive
side without changing the negative index.

This fixed-domain path is gap continuous by the bounded-perturbation
result \cite[Lemma~2.8]{HPW}. More general bounded perturbation paths
with gap-continuous boundary Lagrangians are covered by the
spectral-flow/Maslov formulas \cite[Theorems~3.3 and~4.10]{HPW}, once
their symmetric Fredholm and fixed-domain hypotheses have been checked.
Only the fixed Friedrichs path is needed here.

\section{Averaged matrix counting and the collision application}
\label{sec:beyond}

We first prove \Cref{thm:main-extensions} for bounded, slowly varying
symmetric matrices that need not converge. We then derive slow shape motion
and centrality of the accumulation set directly from the weaker asymptotic
input \textbf{(AS)} together with Newton's equations, showing how the
averaged collision formula arises without invoking fixed-frame convergence;
in the standing Newtonian setting \cite[Theorem~1.5]{WY26} collapses each
accumulation set to a single point and recovers the constant density of
\Cref{thm:main}.

\subsection{A matrix counting theorem with slow variation}

For a symmetric matrix $K$, define
\begin{equation*}
\Phi(K)
=
\frac1\pi
\operatorname{tr}
\sqrt{(-K)_+}
=
\frac1\pi
\sum_j
\sqrt{(-\lambda_j(K))_+},
\end{equation*}
where eigenvalues are counted with multiplicity.

We say that a bounded continuous function $K:[s_0,\infty)\longrightarrow\operatorname{Sym}(n)$ is \emph{slowly varying on fixed windows} if, for every $L>0$,
\begin{equation}\label{eq:slow-window}
\sup_{0\le u\le L}
\|K(s+u)-K(s)\|
\longrightarrow0
\qquad
(s\to\infty).
\end{equation}
This allows eigenspaces to rotate and eigenvalues to cross. If $K$ is
differentiable, the stronger condition $\|K'(s)\|\to0$ implies
\eqref{eq:slow-window}, but differentiability is not required.

The following theorem is the detailed statement and proof of
\Cref{thm:main-extensions}; it will also be applied to critical collision
limit sets in \Cref{thm:no-limit}. The coefficient is bounded between constant
matrices on fixed logarithmic intervals, so no smoothly chosen eigenbasis is
required.

\begin{theorem}[Averaged Dirichlet index]
\label{thm:averaged}
Let $K:[s_0,\infty)\to\operatorname{Sym}(n)$ be bounded, continuous,
and satisfy \eqref{eq:slow-window}. Let $N_K(S)$ be the negative index
of
\[
\int_{s_0}^{S}
\left(
|v'|^2+\langle K(s)v,v\rangle
\right)\dd s
\]
on $H_0^1((s_0,S);\R^n)$. Then
\begin{equation}\label{eq:averaged-index}
N_K(S)
=
\int_{s_0}^{S}\Phi(K(s))\,\dd s
+
o(S-s_0),
\qquad
S\to\infty.
\end{equation}

If $Z(s)=Z(s)^T\to0$ continuously, then $K+Z$ still satisfies the
hypotheses and
\[
\int_{s_0}^{S}
\bigl|
\Phi(K(s)+Z(s))-\Phi(K(s))
\bigr|
\,\dd s
=
o(S-s_0).
\]
\end{theorem}

\begin{proof}[Proof of \Cref{thm:averaged} and \Cref{thm:main-extensions}]
For symmetric matrices $C,D$, the min--max characterization of ordered
eigenvalues gives $|\lambda_j(C)-\lambda_j(D)| \le \|C-D\|.$ Since $|\sqrt{a_+}-\sqrt{b_+}| \le \sqrt{|a-b|},$ we obtain the uniform modulus
\begin{equation}\label{eq:Phi-modulus}
|\Phi(C)-\Phi(D)|
\le
\frac n\pi
\sqrt{\|C-D\|}.
\end{equation}

Fix $L>0$ and $\eta>0$. By \eqref{eq:slow-window}, there exists
$s_1>s_0$ such that $\sup_{0\le u\le L} \|K(s+u)-K(s)\| \le\eta \qquad (s\ge s_1).$ Decompose the complete intervals of length $L$ contained in
$(s_1,S)$ as $I_j=(\sigma_j,\sigma_j+L), \qquad K_j=K(\sigma_j).$ On $I_j$, $K_j-\eta I \le K(s) \le K_j+\eta I.$ If $N_j$ denotes the Dirichlet index of the variable-coefficient form
on $I_j$, monotonicity of the negative index gives
\begin{equation}\label{eq:averaged-bracketing}
N(K_j+\eta I;L)
\le
N_j
\le
N(K_j-\eta I;L),
\end{equation}
where $N(C;L)$ is the Dirichlet index of
$-\mathrm d^2/\mathrm ds^2+C$ on an interval of length $L$.

If $\lambda$ is a scalar eigenvalue of $C$, its contribution is the
number of positive integers $m$ satisfying $\left(\frac{m\pi}{L}\right)^2+\lambda<0.$ Hence this number differs from
\[
\frac{L}{\pi}\sqrt{(-\lambda)_+}
\]
by at most one, including an exact zero crossing. Summing over all $n$ eigendirections gives
\begin{equation*}
|N(C;L)-L\Phi(C)|
\le n.
\end{equation*}

For $s\in I_j$, $\|(K_j\pm\eta I)-K(s)\| \le2\eta,$ and therefore \eqref{eq:Phi-modulus} gives
\begin{equation}\label{eq:window-density-error}
\left|
L\Phi(K_j\pm\eta I)
-
\int_{I_j}\Phi(K(s))\,\dd s
\right|
\le
\frac{nL}{\pi}\sqrt{2\eta}.
\end{equation}
Combining
\eqref{eq:averaged-bracketing}--\eqref{eq:window-density-error},
\begin{equation}\label{eq:one-window-error}
\left|
N_j
-
\int_{I_j}\Phi(K(s))\,\dd s
\right|
\le
n+\frac{nL}{\pi}\sqrt{2\eta}.
\end{equation}

We now compare the direct sum of the cut problems with the original
uncut interval. Impose Dirichlet conditions at all internal cutting
points. If there are $m$ such cuts, the restricted form domain has
codimension $nm$. By \Cref{lem:codim},
\begin{equation}\label{eq:cut-error}
N_{\rm cut}(S)
\le
N_K(S)
\le
N_{\rm cut}(S)+nm.
\end{equation}
The initial interval $(s_0,s_1)$ is fixed and has finite index. The
final remainder has length at most $L$ and, because $K$ is uniformly
bounded, its index is bounded independently of $S$. For example, if
$\|K\|\le M$, comparison with
$-\mathrm d^2/\mathrm ds^2-M$ gives such a bound.

The number of complete length-$L$ intervals is $\frac{S-s_0}{L}+O(1).$ Summing \eqref{eq:one-window-error}, using
\eqref{eq:cut-error}, and dividing by $S-s_0$ yields
\[
\limsup_{S\to\infty}
\frac{
\left|
N_K(S)
-
\int_{s_0}^{S}\Phi(K(s))\,\dd s
\right|
}{S-s_0}
\le
\frac{3n}{L}
+
\frac{n\sqrt{2\eta}}{\pi}.
\]
For fixed $L$, let $\eta\downarrow0$. The corresponding $s_1$ may
depend on $L$ and $\eta$, but this affects only a fixed initial
interval. Then let $L\to\infty$. This proves
\eqref{eq:averaged-index}.

Finally, suppose $Z(s)\to0$. For every fixed $L$,
$\sup_{0\le u\le L} \|Z(s+u)-Z(s)\| \le \sup_{0\le u\le L}\|Z(s+u)\| + \|Z(s)\| \longrightarrow0.$
Thus $K+Z$ is slowly varying on fixed windows. Moreover
\eqref{eq:Phi-modulus} and a split into a fixed initial interval and a
late interval where $\|Z\|$ is uniformly small give
$\frac1{S-s_0} \int_{s_0}^{S} |\Phi(K+Z)-\Phi(K)|\,\dd s \longrightarrow0.$
\end{proof}

\subsection{Classical asymptotic input and the critical limit set}

Fix one isolated colliding cluster and write
\[
y=r\theta,
\qquad
r=|y|_M,
\qquad
|\theta|_M=1,
\qquad
x=T-t.
\]
Its internal energy is
$h_{\cC}(t) = \frac12\left|\frac{\mathrm dy}{\mathrm dt}\right|_M^2 - U_{\cC}(y).$

To apply \Cref{thm:averaged} without invoking fixed-frame convergence
\textbf{(LC)}, we isolate the weaker dynamical input supplied by the
classical cluster estimates:

\medskip\noindent
\begin{minipage}{\linewidth}
\hrule\smallskip
\textbf{(AS) Asymptotics at a critical level.}\phantomsection\label{hyp:AS}
For every colliding cluster there is $U_{\cC}^*>0$ such that, as $t\uparrow T$,
\begin{align}
 \frac{r_{\cC}^3}{(T-t)^2}&\longrightarrow\frac92U_{\cC}^*,
 & r_{\cC}^{1/2}\frac{\mathrm dr_{\cC}}{\mathrm dt}
     &\longrightarrow-\sqrt{2U_{\cC}^*},\label{eq:AS-radial}\\
 U_{\cC}(\theta_{\cC}(t))&\longrightarrow U_{\cC}^*,
 &h_{\cC}(t)&=O(1).\label{eq:AS-energy}
\end{align}
\smallskip\hrule
\end{minipage}

\medskip
The first line fixes the Newtonian collapse rate and inward radial velocity;
the second fixes the normalized potential level (preventing internal collisions
in the normalized cluster) and bounds the internal energy. Under \textbf{(LC)},
the classical estimates give \textbf{(AS)} with $U_{\cC}^*=U_{\cC}(a_{\cC})$,
but \textbf{(AS)} itself does not require convergence of $\theta_{\cC}(t)$ to
a single point. The four limits in \eqref{eq:AS-radial}--\eqref{eq:AS-energy}
are the precise dynamical inputs to the argument below.

Let $S_{\cC} = \{a\in\cX_{\cC}:|a|_{M_{\cC}}=1\}$ and define the normalized critical level
\begin{equation}\label{eq:critical-level}
\mathcal K_{\cC}(U_{\cC}^*)
=
\left\{
a\in S_{\cC}\setminus\Delta_{\cC}:
U_{\cC}(a)=U_{\cC}^*,
\quad
\nabla_MU_{\cC}(a)=-U_{\cC}^*a
\right\}.
\end{equation}
The set $\{a\in S_{\cC}\setminus\Delta_{\cC}:U_{\cC}(a)=U_{\cC}^*\}$ is only a potential level set. Equation \eqref{eq:critical-level}
adds the critical-point condition.

The next proposition derives slow shape motion and centrality of all
accumulation points from the radial estimates, energy control, and the
internal Newton equation. Convergence of the potential value alone
would not suffice.

\begin{proposition}[Slow shape motion and the critical level]
\label{prop:AS-level}
Assume \textbf{(AS)} and \eqref{eq:internal-equation}. In logarithmic
time $s=\log(\ell/(T-t))$, with fixed $\ell>0$ and initial value
$s_0$, the curve $\theta(s)$ lies eventually in a
compact subset of $S_{\cC}\setminus\Delta_{\cC}$ and satisfies
\begin{equation}\label{eq:slow-shape}
\left|\frac{\mathrm d\theta}{\mathrm ds}\right|_M\longrightarrow0.
\end{equation}
Its accumulation set
$\Omega_{\cC}=\bigcap_{S>s_0}\overline{\{\theta(s):s\ge S\}}$
is nonempty, compact, connected, and contained in
$\mathcal K_{\cC}(U_{\cC}^*)$. Moreover,
$\operatorname{dist}_M(\theta(s),\Omega_{\cC})\to0$.
\end{proposition}

\begin{proof}
Since $U_{\cC}(\theta(t)) \longrightarrow U_{\cC}^*,$ the normalized potential is bounded for $t$ sufficiently close to $T$.
Every term
$\frac{m_im_j}{|\theta_i-\theta_j|}$
is positive. Hence a uniform upper bound for $U_{\cC}(\theta)$ gives a
positive lower bound for every normalized mutual distance
$|\theta_i-\theta_j|$. Since the mass unit sphere is compact, the late
part of the shape curve lies in a compact subset of
$S_{\cC}\setminus\Delta_{\cC}$.

The orthogonal decomposition
\[
y=r\theta,
\qquad
\langle\theta,\theta\rangle_M=1,
\qquad
\langle\theta,\dot\theta\rangle_M=0
\]
gives
\[
\left|\frac{\mathrm dy}{\mathrm dt}\right|_M^2
=
\left(\frac{\mathrm dr}{\mathrm dt}\right)^2
+
r^2
\left|\frac{\mathrm d\theta}{\mathrm dt}\right|_M^2.
\]
Using $U_{\cC}(r\theta)=r^{-1}U_{\cC}(\theta)$ in the definition of $h_{\cC}$ and multiplying by $2r$, we obtain
\begin{equation}\label{eq:angular-energy-identity}
r^3
\left|
\frac{\mathrm d\theta}{\mathrm dt}
\right|_M^2
=
2U_{\cC}(\theta)
+
2rh_{\cC}
-
r\left(\frac{\mathrm dr}{\mathrm dt}\right)^2.
\end{equation}
By \eqref{eq:AS-radial}--\eqref{eq:AS-energy}, $2U_{\cC}(\theta)\longrightarrow2U_{\cC}^*, \qquad 2rh_{\cC}\longrightarrow0,$ while
\[
r\left(\frac{\mathrm dr}{\mathrm dt}\right)^2
=
\left(
r^{1/2}\frac{\mathrm dr}{\mathrm dt}
\right)^2
\longrightarrow
2U_{\cC}^*.
\]
Thus the right-hand side of
\eqref{eq:angular-energy-identity} tends to zero.

Since $\frac{\mathrm dt}{\mathrm ds}=x,$ we have
\[
\left|
\frac{\mathrm d\theta}{\mathrm ds}
\right|_M^2
=
x^2
\left|
\frac{\mathrm d\theta}{\mathrm dt}
\right|_M^2
=
\frac{x^2}{r^3}
\,
r^3
\left|
\frac{\mathrm d\theta}{\mathrm dt}
\right|_M^2.
\]
The first limit in \eqref{eq:AS-radial} gives $\frac{x^2}{r^3} \longrightarrow \frac{2}{9U_{\cC}^*},$ and therefore \eqref{eq:slow-shape} follows.

It remains to prove that every accumulation point is a central
configuration. Set
\[
c
=
\left(\frac{9U_{\cC}^*}{2}\right)^{1/3},
\qquad
a_0(s)=r(t)x^{-2/3},
\qquad
\phi(s)=x^{-2/3}y(t)=a_0(s)\theta(s).
\]
The first limit in \eqref{eq:AS-radial} gives $a_0(s)\longrightarrow c.$ We also claim that $a_0'(s)\longrightarrow0.$ Since $x_s=-x, \qquad t_s=x,$ we obtain $a_0'(s) = x^{1/3}\frac{\mathrm dr}{\mathrm dt} + \frac23a_0(s).$ Furthermore,
\[
x^{1/3}\frac{\mathrm dr}{\mathrm dt}
=
\frac{x^{1/3}}{r^{1/2}}
\left(
r^{1/2}\frac{\mathrm dr}{\mathrm dt}
\right)
\longrightarrow
-\frac{\sqrt{2U_{\cC}^*}}{\sqrt c}.
\]
The identity
$c^3=\frac{9U_{\cC}^*}{2}$
is equivalent to
$\frac{\sqrt{2U_{\cC}^*}}{\sqrt c}
=
\frac23c,$
hence $a_0'(s)\to0$. Combining this with
\eqref{eq:slow-shape} yields
\[
\phi(s)-c\theta(s)\longrightarrow0,
\qquad
\phi_s(s)
=
a_0'(s)\theta(s)+a_0(s)\theta_s(s)
\longrightarrow0.
\]

We now rewrite the cluster equation. Since
\[
y=x^{2/3}\phi(s),
\qquad
\frac{\mathrm d}{\mathrm dt}
=
x^{-1}\frac{\mathrm d}{\mathrm ds},
\]
a direct differentiation gives
\[
\frac{\mathrm d^2y}{\mathrm dt^2}
=
x^{-4/3}
\left(
\phi_{ss}
-\frac13\phi_s
-\frac29\phi
\right).
\]
The gradient of the Newtonian potential is homogeneous of degree $-2$,
so $\nabla_MU_{\cC}(x^{2/3}\phi) = x^{-4/3}\nabla_MU_{\cC}(\phi).$ The internal equation \eqref{eq:internal-equation} therefore becomes
\begin{equation}\label{eq:scaled-cluster-equation}
\phi_{ss}
-\frac13\phi_s
-\frac29\phi
=
\nabla_MU_{\cC}(\phi)
+
O(x^2).
\end{equation}
Indeed, \eqref{eq:internal-equation} gives an external internal
acceleration $O(r)$, and $x^{4/3}O(r)=O(x^2)$ because $r=O(x^{2/3})$.

Let $\theta(s_j)\longrightarrow a$ along a sequence $s_j\to\infty$. For every fixed $L>0$,
$\sup_{0\le u\le L} |\phi(s_j+u)-ca|_M \le |\phi(s_j)-ca|_M + L \sup_{s_j\le s\le s_j+L} |\phi_s(s)|_M \longrightarrow0.$
Integrating \eqref{eq:scaled-cluster-equation} from $s_j$ to
$s_j+L$, the integral of $\phi_{ss}$ is $\phi_s(s_j+L)-\phi_s(s_j)\longrightarrow0,$ and
$\int_{s_j}^{s_j+L}\phi_s(s)\,\dd s = \phi(s_j+L)-\phi(s_j) \longrightarrow0.$
Since the shape remains in a compact collision-free set, the map
$\nabla_MU_{\cC}$ is uniformly continuous there. Passing to the limit
in the integrated equation gives $-\frac29Lc\,a = L\nabla_MU_{\cC}(ca).$ Thus
$\nabla_MU_{\cC}(ca) = -\frac29ca.$
By homogeneity, $\nabla_MU_{\cC}(ca) = c^{-2}\nabla_MU_{\cC}(a),$ so $\nabla_MU_{\cC}(a) = -\frac29c^3a = -U_{\cC}^*a.$ Moreover, continuity and
$U_{\cC}(\theta(s_j))\to U_{\cC}^*$ give $U_{\cC}(a)=U_{\cC}^*.$ Hence
$a\in\mathcal K_{\cC}(U_{\cC}^*).$

Finally, for $S>s_0$ define $K_S = \overline{\{\theta(s):s\ge S\}}.$ For large $S$, these sets lie in the compact collision-free shape
region established above. Each $K_S$ is nonempty, compact, and
connected because it is the closure of the continuous image of the
connected interval $[S,\infty)$. The family is nested, and
$\Omega_{\cC}=\bigcap_{S>s_0}K_S.$
Therefore $\Omega_{\cC}$ is nonempty, compact, and connected.

If
$\operatorname{dist}_M(\theta(s),\Omega_{\cC})$ did not tend to zero,
there would exist a sequence $s_j\to\infty$ remaining a fixed positive
distance from $\Omega_{\cC}$. Compactness would yield a convergent
subsequence, and its limit would belong to $\Omega_{\cC}$, a
contradiction.
\end{proof}

The proposition makes explicit the dynamical input needed by the index
theory. In particular, convergence of the scalar
$U_{\cC}(\theta)$ alone would not imply either
\eqref{eq:slow-shape} or centrality of the accumulation set.

\subsection{The collision formula and consequences for the limit set}

Choose the constant mass isometries $P_{\cC}$ introduced in
\Cref{sec:bessel}. For $a$ in the compact normalized shape region set
\begin{equation*}
\widehat B_{\cC}^*(a)
=
\frac{2}{9U_{\cC}^*}
P_{\cC}^T
D^2U_{\cC}(a)
P_{\cC},
\qquad
D_{\cC}(a)
=
\Phi\left(
\widehat B_{\cC}^*(a)+\frac14I
\right).
\end{equation*}
This definition makes sense throughout the collision-free normalized
shape region. On
$\mathcal K_{\cC}(U_{\cC}^*)$ it is the Bessel coefficient associated
with the corresponding central configuration.

The next proof uses \textbf{(AS)} and the internal equation directly.
It records the averaged formula and its spectral consequences before
using the stronger fixed-frame convergence theorem. This separates the
analytic counting argument from the dynamical convergence input.

\begin{theorem}[Collision formula from the asymptotic inputs]
\label{thm:no-limit}
Assume that every nontrivial cluster in an isolated collision satisfies
\textbf{(AS)}. Fix a reference time $\ell>0$ and put
\[
s_0=\log\frac{\ell}{\varepsilon},
\qquad
S=\log\frac{\ell}{\rho}.
\]
Then the truncated Dirichlet index satisfies
\begin{equation}\label{eq:no-limit-formula}
\mathcal N(\rho,\varepsilon)
=
\int_{s_0}^{S}
\sum_{\cC\in\cP_{\rm coll}(T)}
D_{\cC}(\theta_{\cC}(s))
\,\dd s
+
o\left(
\log\frac{\varepsilon}{\rho}
\right).
\end{equation}

Moreover:

\begin{enumerate}[label=(\roman*)]

\item
If there exist a cluster $\cC$ and
$a\in\Omega_{\cC}$ such that $\lambda_{\min} \bigl( \widehat B_{\cC}^*(a) \bigr) < -\frac14,$ then every collision neighbourhood has infinite compact-support index.

\item
If every point of every $\Omega_{\cC}$ is strictly subcritical, then
the full second variation is coercive on a sufficiently small collision
neighbourhood and its local collision index is zero. 

\item
Consequently, finite compact-support index forces
$\lambda_{\min}
\bigl(
\widehat B_{\cC}^*(a)
\bigr)
\ge
-\frac14$
for every cluster and every
$a\in\Omega_{\cC}$.
\end{enumerate}
\end{theorem}

\begin{proof}
After the logarithmic change of variables, the full coefficient has the
form
\begin{equation}\label{eq:variable-log-coefficient}
K(s)
=
\left(
\bigoplus_{\cC\in\cP_{\rm coll}(T)}
\left[
\widehat B_{\cC}^*(\theta_{\cC}(s))
+\frac14I
\right]
\right)
\oplus
\frac14I_{\mathcal Z}
+
Z(s),
\end{equation}
where $Z(s)\longrightarrow0.$ Indeed, the internal Hessian of cluster $\cC$ is $r_{\cC}^{-3} P_{\cC}^T D^2U_{\cC}(\theta_{\cC}) P_{\cC},$ and the logarithmic change multiplies it by $x^2$. Assumption
\textbf{(AS)} gives $\frac{x^2}{r_{\cC}^3} \longrightarrow \frac{2}{9U_{\cC}^*}.$ The bounded external Hessian contributes $x^2E(x)\longrightarrow0.$ All remaining coefficient errors are absorbed into $Z(s)$.

By \Cref{prop:AS-level}, each late shape curve remains in a compact
collision-free set and satisfies $|\theta_{\cC}'(s)|_M\longrightarrow0.$ Hence, for every fixed $L>0$,
$\sup_{0\le u\le L} |\theta_{\cC}(s+u)-\theta_{\cC}(s)|_M \le L \sup_{s\le\sigma\le s+L} |\theta_{\cC}'(\sigma)|_M \longrightarrow0.$
Uniform continuity of $D^2U_{\cC}$ on the compact shape region implies
that $\widehat B_{\cC}^*(\theta_{\cC}(s))$ satisfies \eqref{eq:slow-window}. Since $Z(s)\to0$, the full matrix
$K(s)$ also satisfies that condition. Applying
\Cref{thm:averaged} to \eqref{eq:variable-log-coefficient} gives
\eqref{eq:no-limit-formula}. The barycentric coefficient
$I_{\mathcal Z}/4$ is positive and contributes zero to $\Phi$.

For (i), choose $a\in\Omega_{\cC}$ and a unit vector $e$ in the fixed
Euclidean coordinates of the internal cluster such that
$\left\langle \left( \widehat B_{\cC}^*(a)+\frac14I \right)e,e \right\rangle = -\kappa^2 <0.$
Embed $e$ in the full direct sum by setting all other components equal
to zero. Choose
$L>\frac{\sqrt2\,\pi}{\kappa}.$
There exists a sequence $s_j\to\infty$ such that $\theta_{\cC}(s_j)\longrightarrow a.$ By continuity, fixed-window slow variation, and $Z(s)\to0$, after
discarding finitely many terms,
\[
\langle K(s)e,e\rangle
\le
-\frac{\kappa^2}{2}
\qquad
(s_j\le s\le s_j+L).
\]
Passing to a subsequence, we may assume $s_{j+1}>s_j+L+1.$ The windows are then pairwise disjoint. On each one, the first
Dirichlet sine mode satisfies
\[
\int_{s_j}^{s_j+L}
\left(
|f_j'|^2
-\frac{\kappa^2}{2}|f_j|^2
\right)\dd s
=
\left(
\frac{\pi^2}{L^2}-\frac{\kappa^2}{2}
\right)
\int_{s_j}^{s_j+L}|f_j|^2\,\dd s
<0.
\]
After smooth compactly supported approximation, the vectors $f_je$
span mutually disjoint negative directions across arbitrarily many
windows, so the compact-support index is infinite regardless of the
frequency of visits to $a$.

For (ii), suppose all matrices on all limit sets are strictly
subcritical. The sets $\Omega_{\cC}$ are compact, there are finitely
many clusters, and the least eigenvalue depends continuously on the
matrix. Therefore there exists $\delta>0$ such that $\lambda_{\min} \bigl( \widehat B_{\cC}^*(a) \bigr) \ge -\frac14+2\delta$ for every $a\in\Omega_{\cC}$ and every cluster. Since $\operatorname{dist} (\theta_{\cC}(s),\Omega_{\cC}) \longrightarrow0,$ the same estimate, with $2\delta$ replaced by $\delta$, holds along all
shape curves for sufficiently large $s$. Returning to physical time,
the exact coefficient therefore has the uniform Hardy margin required
by \Cref{lem:margin}; the vanishing coefficient errors and bounded
external Hessian are absorbed there. Hence the form is coercive on a
sufficiently small collision neighbourhood.

Part (iii) is the contrapositive of (i).
\end{proof}

\begin{remark}[Specialization to isolated Newtonian collisions]
By \cite[Theorem~1.5 and Remark~1.6]{WY26},
$\Omega_{\cC}=\{a_{\cC}\}$ for every cluster in our standing setting.
Continuity then gives
$D_{\cC}(\theta_{\cC}(s))\to D_{\cC}(a_{\cC})$.
Taking averages in \eqref{eq:no-limit-formula} recovers
\eqref{eq:growth-intro}. Thus the following limit-set and empirical-measure
formulas retain the information used by the analytic proof; for these
Newtonian solutions their measures reduce to point masses.
\end{remark}

On the critical level, \eqref{eq:threshold-conversion-hardy} identifies
the necessary condition in part (iii) with $\mu\ge-\frac18U_{\cC}^*$ for every constrained shape-Hessian eigenvalue of every accumulation
configuration. Equality remains critical and requires information
beyond the leading matrix, as in \Cref{prop:critical}.

To describe when a single numerical density exists, let $\Theta(s) = (\theta_{\cC}(s))_{\cC\in\cP_{\rm coll}(T)}$ and let $\Omega$ be its joint limit set. Define
$D(\Theta) = \sum_{\cC} D_{\cC}(\theta_{\cC}).$
Since $\Theta(s)$ approaches $\Omega$ and $D$ is continuous on the
compact shape region,
\begin{equation*}
\min_{\Theta\in\Omega}D(\Theta)
\le
\liminf_{\rho\downarrow0}
\frac{\mathcal N(\rho,\varepsilon)}
{\log(\varepsilon/\rho)}
\le
\limsup_{\rho\downarrow0}
\frac{\mathcal N(\rho,\varepsilon)}
{\log(\varepsilon/\rho)}
\le
\max_{\Theta\in\Omega}D(\Theta).
\end{equation*}

More precisely, define the empirical probability measures
$\nu_S = \frac1{S-s_0} \int_{s_0}^{S} \delta_{\Theta(s)} \,\dd s.$
If $\nu_S$ converges weakly to a probability measure $\nu$, then
$\nu$ is supported on $\Omega$ and
\[
\lim_{\rho\downarrow0}
\frac{\mathcal N(\rho,\varepsilon)}
{\log(\varepsilon/\rho)}
=
\int_{\Omega}D(\Theta)\,\dd\nu(\Theta).
\]
The analogous statement holds along every subsequence for which the
empirical measures converge.

Convergence up to rotation is enough to recover a constant density because rotations preserve the spectrum. No estimate of the accumulated rotation angle is required.

\begin{corollary}[Convergence modulo rotation is enough for the density]
\label{cor:rotation-density}
Assume \textbf{(AS)}. Suppose that for each cluster the limit set
$\Omega_{\cC}$ is contained in the spatial rotation orbit of one
normalized central configuration $a_{\cC}$. Then the logarithmic density
exists and equals the constant fixed-shape density
\[
\sum_{\cC}
\frac1\pi
\sum_{b\in\spec(\widehat B_{\cC}(a_{\cC})),\,b<-1/4}
\sqrt{-b-\frac14},
\]
with multiplicities.

More generally, the same conclusion holds whenever $D$ is constant on
the joint limit set $\Omega$.
\end{corollary}

\begin{proof}
A common spatial rotation acts by a mass isometry and conjugates the
internal Hessian. Therefore the spectrum of
$\widehat B_{\cC}^*$, and hence $D_{\cC}$, is constant along a rotation
orbit. Since the shape curve approaches its limit set,
$D(\Theta(s))$ approaches the common value of $D$ on $\Omega$.
Equation \eqref{eq:no-limit-formula} then gives the conclusion.
\end{proof}

Earlier no-infinite-spin results treated planar collisions under
isolation assumptions \cite{MM25,GSZ25,WY25} and higher-dimensional
total collisions under their stated hypotheses \cite{PZ26,YZ26}.
Wang--Yu's all-dimensional result \cite{WY26} removes that additional
hypothesis for the collision setting used here. The rotation-invariance
argument above remains useful as a spectral observation independent of
that stronger dynamical conclusion.

\begin{figure}[!htbp]
\centering

\begin{tikzpicture}[>=Stealth]
 \begin{scope}
  \draw[->] (0,0)--(5.1,0) node[right]{$s$};
  \draw[->] (0,-2.0)--(0,.35) node[above]{$K(s)$};
  \node[left] at (0,-.45){$-1$};\node[left] at (0,-1.65){$-4$};
  \draw[thick] (0,-.45)--(.5,-.45) to[out=0,in=180] (.8,-1.65)--(1.65,-1.65) to[out=0,in=180] (2.15,-.45)--(3.4,-.45) to[out=0,in=180] (4.1,-1.65)--(5,-1.65);
  \node[align=center,text width=5.4cm] at (2.5,-2.8){longer plateaux\\change the average};
 \end{scope}
 \begin{scope}[shift={(8.7,-.7)}]
  \draw[->] (-1.4,0)--(1.7,0);\draw[->] (0,-1.1)--(0,1.4);
  \draw[->,thick,rotate=32] (0,0)--(1.4,0) node[right]{$-1$};
  \draw[->,thick,rotate=32] (0,0)--(0,1.1) node[above]{$3$};
  \draw[->] (.8,0) arc[start angle=0,end angle=65,radius=.8];
  \node[align=center,text width=5.4cm] at (0,-2.1){fixed eigenvalues\\rotating eigenspaces};
 \end{scope}
\end{tikzpicture}
\caption{Two operator examples from Section~\ref{sec:beyond}: increasingly long plateaux can prevent convergence of the averaged spectral density even when transitions slow down (left), while rapidly rotating eigenspaces introduce kinetic costs that defeat an instantaneous spectral count (right).}
\label{fig:matrix-examples}
\end{figure}
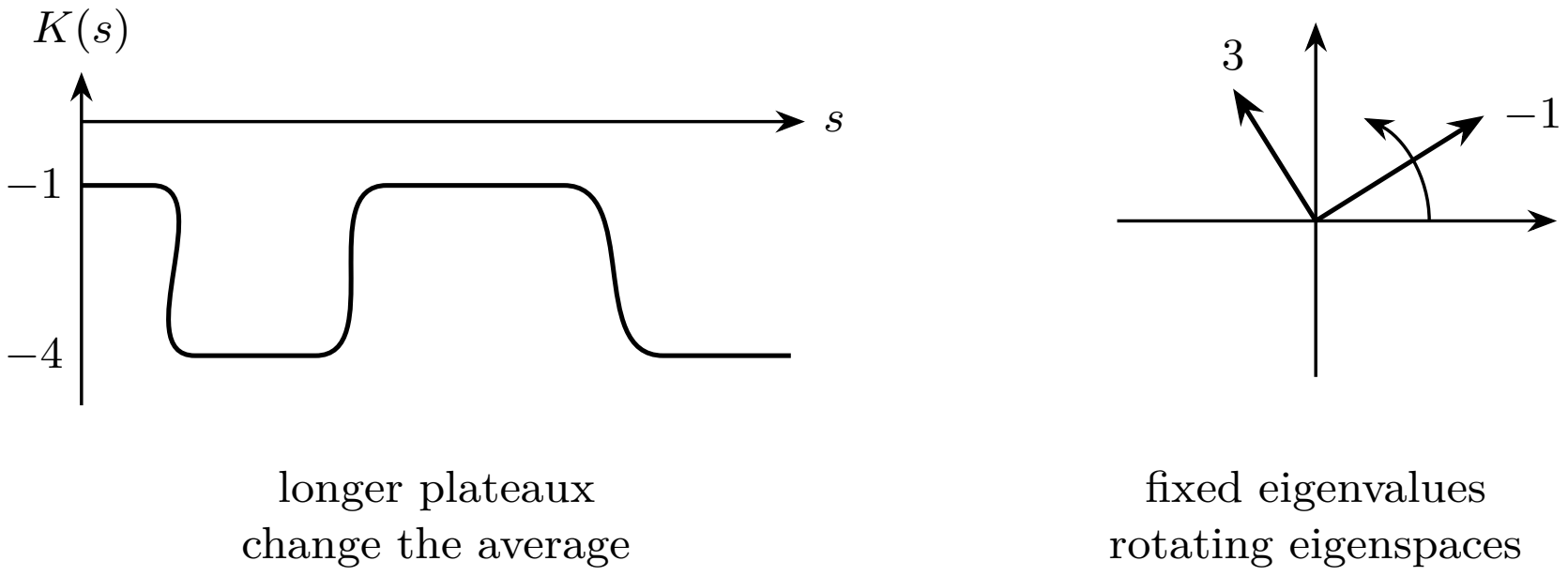

\subsection{Operator examples: the role of slow variation and averaging}

For general matrix coefficients, both the time spent near different limiting
values and the speed of variation affect the count. The two operator examples
below (illustrated in Figure~\ref{fig:matrix-examples}) show that neither the
averaging in \eqref{eq:averaged-index} nor the slow-variation hypothesis
\eqref{eq:slow-window} can be omitted.

\begin{example}[Slow variation without a limiting average]
\label{ex:no-average}
There exists a smooth scalar function $K:[0,\infty)\longrightarrow[-4,-1]$ such that $K'(s)\longrightarrow0$ but
$\frac{N_K(S)}{S}$
does not converge.

For example, alternate plateaux of values $-1$ and $-4$ whose lengths
are $L_j=2^{2^j},$ and join consecutive plateaux by smooth transitions of widths $2^j$,
using a fixed smooth step profile. The derivatives on the transition
regions are $O(2^{-j})$, hence $K'(s)\to0$. The $j$th plateau dominates
the total elapsed length before it. Therefore, at the ends of alternating
plateaux, the average of
$\Phi(K)=\frac{\sqrt{-K}}{\pi}$
tends respectively to
\[
\frac1\pi
\qquad\text{and}\qquad
\frac2\pi.
\]
By \Cref{thm:averaged}, the same two subsequential limits occur for
$N_K(S)/S$.

Because every transition traverses all intermediate values infinitely
often, the limit set of the coefficient is the connected interval
$[-4,-1]$. Thus the limit set alone does not determine the residence
proportions and therefore does not determine one asymptotic density.
\end{example}

\begin{example}[An instantaneous spectrum without slow variation is insufficient]
\label{ex:fast-rotation}
Let $R(\vartheta)$ denote planar rotation and set
\[
K(s)
=
R(2s)
\begin{pmatrix}
-1&0\\
0&3
\end{pmatrix}
R(2s)^T.
\]
Every matrix $K(s)$ has one negative eigenvalue equal to $-1$.
Nevertheless the associated compact-support quadratic form is
nonnegative.

Indeed, write $v(s)=R(2s)w(s).$ Then $v' = R(2s)(w'+2Jw),$ where
\[
J=
\begin{pmatrix}
0&-1\\
1&0
\end{pmatrix}.
\]
After extending a compactly supported $w$ by zero to the real line and
taking the Fourier transform, the form has Hermitian symbol
\[
H(\xi)
=
\begin{pmatrix}
\xi^2+3&4i\xi\\
-4i\xi&\xi^2+7
\end{pmatrix}.
\]
Its determinant is $\det H(\xi) = (\xi^2+3)(\xi^2+7)-16\xi^2 = (\xi^2-3)^2+12>0.$ Since the first diagonal entry is positive, $H(\xi)>0 \qquad \text{for every }\xi\in\R.$ Hence every truncated Dirichlet index is zero.

On the other hand, the instantaneous density would be $\Phi(K(s))=\frac1\pi.$ Thus integrating the instantaneous negative spectrum gives a completely
wrong prediction. The missing hypothesis is precisely the fixed-window
slow variation \eqref{eq:slow-window}. In the Newtonian application,
\Cref{prop:AS-level} supplies this slow variation dynamically.
\end{example}

For general operator coefficients, irrespective of whether an averaged
density converges to one constant,
the exact regular identity $\mathcal N(\rho,\varepsilon) = \mu_D(\Lambda_\rho;\rho,\varepsilon)$ remains valid for each actual truncated coefficient by
\Cref{thm:regular-maslov}. What can fail without further information is
a constant asymptotic density determined by one limiting matrix, or by
the set of potential values alone.

\section{Variational applications}
\label{sec:variational}

When applying the local collision analysis to variational existence problems, it is essential to distinguish the Morse index of the limiting singular trajectory from the limiting Morse indices of its regularized approximations. The former is defined using compactly supported variations on collision-free time intervals. Although such variations may be supported arbitrarily close to a collision, each individual variation remains separated from the collision time. By contrast, the regularized second variations also admit negative directions whose supports shrink to the collision time at the scale of the regularization. Such directions are invisible to every fixed collision-free test space of the limiting trajectory. Consequently, the compact-support Morse index provides a lower bound for the lower limiting regularized Morse index, but equality cannot be expected without additional analysis of these concentrating variations.

We first establish the elementary but fundamental lower
semicontinuity of the compact-support index. We then recall the
Tanaka--Yu binary estimate and prove that negative directions surviving
away from collisions can be added to those concentrating at binary
collisions. This additive statement is the part needed for the
finite-index applications below.

\subsection{Passing an index bound to the limiting trajectory}

Let $I$ be the time interval under consideration, and let $U$ denote
 the Newtonian potential on the collision-free configuration space
$\mathcal X\setminus\Delta$. We consider potentials
$U_j\in C^2(\mathcal X\setminus\Delta)$ approximating $U$ in the sense that
\[
U_j\longrightarrow U
\qquad\text{in }C^2_{\mathrm{loc}}(\mathcal X\setminus\Delta).
\]
Let $q_j$ be collision-free critical points of the corresponding action
functionals. Suppose that $q_j\to q$ uniformly on compact subsets of
$I\setminus q^{-1}(\Delta)$; the limiting trajectory $q$ may have
collisions. Write
\[
Q_j[\xi]=\int_I\bigl(|\xi'|_M^2
+D^2U_j(q_j(t))[\xi,\xi]\bigr)\,\mathrm dt
\]
for the second variations, and use the same notation for their polarizations.
The compact-support Morse index of the limiting trajectory is
\[
\Mor(q)=\nminus\!\left(
Q;C_c^\infty\bigl(I\setminus q^{-1}(\Delta),\mathcal X\bigr)
\right),
\]
where $Q$ is the Newtonian second variation on collision-free test
variations.

The convergence assumptions imply convergence of the Hessians along the
trajectories on each fixed compact collision-free time set: its image
under $q$ has positive distance from $\Delta$, so the images under $q_j$
eventually lie in a common compact subset of $\mathcal X\setminus\Delta$.
This gives the hypothesis of the following proposition. We state it
in terms of the local Hessian convergence alone, since that is all the
index argument requires.

\begin{proposition}[Transfer of compact-support index bounds]
\label{prop:transfer}
Assume that for every compact set $K\Subset I\setminus q^{-1}(\Delta)$,
\begin{equation}\label{eq:local-Hessian-convergence}
\sup_{t\in K}
\left\|D^2U_j(q_j(t))-D^2U(q(t))\right\|
\longrightarrow0.
\end{equation}
Assume moreover that the admissible variation space for $Q_j$ contains
every smooth variation supported in $K$. Then
\begin{equation}\label{eq:transfer}
\Mor(q)\le\liminf_{j\to\infty}\nminus(Q_j).
\end{equation}
In particular, if $\nminus(Q_j)\le k$ for all sufficiently large $j$,
then $\Mor(q)\le k$.
\end{proposition}

\begin{proof}
Let $V$ be an arbitrary finite-dimensional subspace of
$C_c^\infty(I\setminus q^{-1}(\Delta),\mathcal X)$ on which $Q$ is
negative definite, and choose a basis $\xi_1,\ldots,\xi_r$ of $V$.
Their supports have a common compact union
$K\Subset I\setminus q^{-1}(\Delta)$. By
\eqref{eq:local-Hessian-convergence} and the fact that the kinetic
terms are identical,
\[
\bigl(Q_j[\xi_a,\xi_b]\bigr)_{a,b=1}^r
\longrightarrow
\bigl(Q[\xi_a,\xi_b]\bigr)_{a,b=1}^r.
\]
The matrix on the right is negative definite. Hence the matrix on the
left is negative definite for all sufficiently large $j$, showing that
$\nminus(Q_j)\ge r$ eventually. Since $V$ was arbitrary, taking the
supremum over all such finite-dimensional negative subspaces proves
\eqref{eq:transfer}, including when $\Mor(q)=\infty$.
\end{proof}

\begin{remark}[Negative directions concentrating at collisions]
The reverse inequality in \eqref{eq:transfer} need not hold. Variations
used to define $\Mor(q)$ have fixed compact support away from the
collision set, although their supports may approach it along a sequence.
The regularized forms $Q_j$ may additionally possess negative directions
whose supports shrink to a collision time with $j$. Such directions
cannot be detected by testing $Q$ on any fixed collision-free compact
set. Their contribution requires a separate analysis at the
regularization scale.
\end{remark}

For example, suppose $U_j=U+\epsilon_j\mathfrak U, \qquad \epsilon_j\downarrow0,$ where $\mathfrak U$ is smooth on the collision-free configuration
space. If $q_j\longrightarrow q$ uniformly on compact time intervals, then
\eqref{eq:local-Hessian-convergence} follows immediately on every
compact collision-free set: the configurations remain uniformly
separated from $\Delta$, and both $D^2U(q_j)\longrightarrow D^2U(q), \qquad \epsilon_jD^2\mathfrak U(q_j)\longrightarrow0$ uniformly there.

The order of the argument is important. One first fixes a
finite-dimensional negative space supported away from the collision
set and only afterwards sends $j\to\infty$. Nothing here permits one to
interchange the regularization scale with the collision scale.

\begin{corollary}[Collision exclusion from a finite index bound]
\label{cor:exclusion}
Suppose that $\Mor(q)\le k<\infty$. Then no isolated collision
of $q$ can contain a supercritical cluster satisfying the hypotheses
of \Cref{thm:dichotomy}.

More generally, let $J_1,\ldots,J_r$ be pairwise disjoint, admissible,
collision-free open subintervals of $I$, and let
\[
m(J_i):=\nminus\!\left(Q;C_c^\infty(J_i,\mathcal X)\right)
\]
denote the Morse index of variations supported in $J_i$. If
$m(J_i)\ge a_i$ for some nonnegative integers $a_i$, then
\[
\sum_{i=1}^r a_i\le\sum_{i=1}^r m(J_i)\le\Mor(q)\le k.
\]
\end{corollary}

\begin{proof}
By \Cref{thm:dichotomy}, a supercritical cluster produces infinitely
many linearly independent negative directions supported in any
sufficiently small collision-free neighbourhood approaching the
collision. This would force $\Mor(q)=\infty$, contrary to the
assumption.

For the second assertion, choose, for each $i$, a negative subspace
of $C_c^\infty(J_i,\mathcal X)$ of dimension $a_i$ (there is nothing
to choose if $a_i=0$). Since the intervals are pairwise disjoint,
variations supported in different intervals have zero mixed terms
in $Q$. Their direct sum is therefore a negative subspace of
dimension $\sum_i a_i$, which proves the claimed inequality.
Equivalently, one may apply the localization estimate
\Cref{prop:local-global}.
\end{proof}

This is the unrestricted fixed-limit collision-exclusion mechanism used
in the introduction. Its critical-level and equivariant versions are
given in \Cref{thm:no-limit,thm:equivariant,cor:equivariant-level}.

The statement is deliberately conditional. Compactness of the
variational construction, existence of a limiting critical object, and
an upper bound for the relevant index must be established in the
particular problem under consideration. At a collision, the terminology
``critical point'' refers to the limiting object produced by that
construction; we do not assume differentiability of the singular action
on an ambient Sobolev neighbourhood of the collision.

\subsection{Approximation indices and the Tanaka--Yu mechanism}

The preceding index detects negative directions which survive on fixed
collision-free portions of the limiting trajectory. The classical
blow-up arguments of Tanaka and Yu detect a second kind of negative
direction: one whose support shrinks toward a collision at the same
scale as the regularization.

Tanaka's weak-force results \cite{Tanaka93a,Tanaka93b,Tanaka94a,Tanaka94b}
already use Morse-index estimates for regularized critical points to control
the number of collisions.
Yu's $N$-body formulation makes this mechanism particularly suitable
for our purposes, because it defines an index directly through
regularizing sequences and includes the Newtonian potential.

To separate the two notions abstractly, let $\mathfrak A(q)$ be a class of
admissible approximating sequences $(q_j,U_j)$ satisfying
\eqref{eq:local-Hessian-convergence} such that, for every compact
collision-free time set $K\Subset I\setminus q^{-1}(\Delta)$, all smooth
variations supported in $K$ are admissible for $Q_j$ for all sufficiently
large $j$. Define
\begin{equation*}
m_{\rm app}(q)
=
\inf_{(q_j,U_j)\in\mathfrak A(q)}
\liminf_{j\to\infty}
\nminus(Q_j).
\end{equation*}
The approximation class is part of the definition. By
\Cref{prop:transfer},
\begin{equation*}
\Mor(q)\le m_{\rm app}(q).
\end{equation*}

There is no converse inequality in general. A sequence of negative
directions may concentrate on a time interval whose length tends to
zero and therefore have no nonzero limit in $C_c^\infty \bigl(I\setminus q^{-1}(\Delta),\mathcal X\bigr).$ In particular, a binary collision can have zero local collision index
for the limiting Bessel form while still carrying positive cost in an
approximation index.

\subsection{Yu's index, the binary-collision estimate, and collision exclusion}

The strong-force approximation detects both fixed-support negative
directions and directions concentrating near a binary encounter.
We now specify its approximation class and index.

Consider the strong-force perturbation
\begin{equation}\label{eq:Yu-regularization}
U_\epsilon(q)=U(q)+\epsilon U_2(q),
\qquad
U_2(q)=\sum_{i<\ell}\frac{m_i m_\ell}{|q_i-q_\ell|^2},
\qquad \epsilon>0.
\end{equation}
Let $I$ be a bounded time interval, and let $\mathcal A_\epsilon$ denote the
regularized action over $I$. Following \cite[Definition~1.3]{Yu19}, an
\emph{admissible approximation} of a trajectory $q$ is a sequence
$(\epsilon_j,q_j)$ with $\epsilon_j\downarrow0$ such that each $q_j$ is a
collision-free critical point of $\mathcal A_{\epsilon_j}$ with its own
endpoints fixed (so the endpoints of $q_j$ may vary with $j$, while the
fixed-endpoint variation space for $d^2\mathcal A_{\epsilon_j}(q_j)$ is
$H_0^1(I;\cX)$ for every $j$), the actions $\mathcal A_{\epsilon_j}(q_j)$ are
uniformly bounded, and $q_j\rightharpoonup q$ weakly in $H^1(I;\mathcal X)$.
We call $q$ a \emph{weak critical point} when at least one such admissible
approximation exists. All indices in this subsection are the unrestricted
Dirichlet indices; symmetry restrictions are treated in
Section~\ref{sec:equivariant}.

\begin{definition}[Yu's Morse index]\label{def:Yu-index}
For a weak critical point $q$, let $\mathfrak A(q)$ denote the
nonempty family of its admissible approximations. Define
\begin{equation}\label{eq:Yu-index}
m_Y(q)
:=
\inf_{\{(\epsilon_j,q_j)\}\in\mathfrak A(q)}
\liminf_{j\to\infty}
\nminus\!\left(d^2\mathcal A_{\epsilon_j}(q_j)
\big|_{H_0^1(I;\mathcal X)}\right)
\in\mathbb N\cup\{0,+\infty\}.
\end{equation}
Thus one first takes the lower limit of the Dirichlet Morse indices
along a \emph{fixed} admissible approximation and then takes the
infimum over all admissible approximations of $q$.
In particular, $m_Y(q)$ is not the Morse index of a single regularized
orbit, nor is it a priori the compact-support Morse index $\Mor(q)$
of the singular limit.
\end{definition}

\begin{remark}[Meaning of the approximation index]
Along a given admissible regularizing sequence $(\epsilon_j,q_j)$ converging
to $q$, the lower limit
$\liminf_{j\to\infty}\operatorname{ind}_{D}\bigl(d^2\mathcal A_{\epsilon_j}(q_j)\bigr)$
records the asymptotic Dirichlet index cost of that approximation without
requiring the sequence of indices to converge. Taking the infimum over all
admissible sequences approaching $q$ therefore yields an invariant lower bound
independent of the chosen sequence, without assuming attainment of the infimum.
\end{remark}

For every admissible approximation, the regularizing term and its first
two derivatives converge to zero uniformly on compact collision-free
configuration sets. Moreover, weak $H^1$ convergence on a bounded time
interval implies uniform convergence of trajectories (in one time
dimension). Hence the Hessians of $U_{\epsilon_j}$ along $q_j$
converge to the Hessian of $U$ along $q$ on each compact collision-free
time set. Applying \Cref{prop:transfer} to each admissible sequence and
then taking the infimum gives
\begin{equation}\label{eq:Yu-comparison}
\Mor(q)\le m_Y(q).
\end{equation}
The inequality need not be an equality: a negative direction of the
regularized second variation can have support shrinking to a collision
time, and therefore need not correspond to any fixed compactly
supported variation of $q$ away from collisions.

Yu's estimate provides an additional lower bound arising precisely
from such collision-scale variations. We record its Newtonian
specialization in the approximation class just described.

\begin{proposition}[Binary-collision estimate in the Newtonian case, {\cite[Theorem~1.2]{Yu19}}]
\label{thm:Yu}
Let $q$ be a weak critical point for the strong-force approximation
\eqref{eq:Yu-regularization}, and suppose $d\ge3$. Let
$\mathcal B(q)\in\mathbb N\cup\{0,+\infty\}$ be the number of
interior binary collision clusters, counting distinct binary clusters
at the same collision time separately. Then
\begin{equation}\label{eq:Yu-bound}
(d-2)\mathcal B(q)\le m_Y(q).
\end{equation}
\end{proposition}

This is the Newtonian specialization ($\alpha=1$) of
\cite[Theorem~1.2]{Yu19}, where the integer
$i(1)=\max\{j\in\mathbb Z:j<2\}=1$ implies that each interior binary
collision cluster contributes at least $d-2$ to the lower limiting
Dirichlet index. The negative directions in \eqref{eq:Yu-bound} arise
from a rescaled closest-approach analysis of the regularized critical
points, rather than from the limiting binary Bessel form, which is
strictly subcritical in the Newtonian case.

The binary estimate is nontrivial when $d\ge3$, but gives no positive
lower bound when $d=2$. Conversely, the Bessel criteria can exclude
supercritical clusters, including nonbinary clusters, even when a
binary-counting estimate alone does not apply. The two mechanisms are
therefore complementary.

\begin{corollary}[Combined partial-collision obstruction]
\label{cor:combined}
Let $q$ satisfy the hypotheses of \Cref{thm:Yu}, and assume that
$m_Y(q)\le k<\infty$. Then:
\begin{enumerate}[label=(\roman*)]
\item Every isolated supercritical collision cluster satisfying
\textbf{(LC)} and the hypotheses of \Cref{thm:dichotomy} is excluded.
Under \textbf{(AS)} and the hypotheses of \Cref{thm:no-limit}, no
collision cluster can have a supercritical accumulation configuration.

\item The number of interior binary collision clusters satisfies
$\mathcal B(q)\le\left\lfloor\frac{k}{d-2}\right\rfloor.$

\item Suppose, in addition, that every possible interior collision is
isolated and contains either a binary cluster or a supercritical
cluster to which the preceding collision-index results apply. If
$k<d-2$, then $q$ has no interior collisions.
\end{enumerate}
\end{corollary}

\begin{proof}
By \eqref{eq:Yu-comparison}, $\Mor(q)\le m_Y(q)\le k$, so the
compact-support index is finite. The infinite-index conclusions of
\Cref{thm:dichotomy,thm:no-limit} therefore rule out the clusters in
\textup{(i)}. Inequality \eqref{eq:Yu-bound} yields
$(d-2)\mathcal B(q)\le k$, which gives \textup{(ii)} since $d-2>0$.
If $k<d-2$, the same estimate forces $\mathcal B(q)=0$; together
with \textup{(i)}, the exhaustion hypothesis in \textup{(iii)} rules
out every possible interior collision.
\end{proof}
The preceding corollary uses two lower bounds for the same
approximation index: $\Mor(q)\le m_Y(q), \qquad (d-2)\mathcal B(q)\le m_Y(q).$ Taken separately, they only yield the maximum of the two contributions.
The next subsections show that the corresponding negative spaces can be
used simultaneously, producing their sum.

\begin{remark}[What a constrained construction must verify]
If a variational construction controls only the index on a proper
admissible subspace, then every lower-index argument must be performed
in that same space. In particular, transverse directions arising in
the supercritical Bessel analysis or in the binary blow-up may be
removed by symmetry or other constraints.

The same caution applies to fixed-energy problems, to quotienting
continuous symmetries, and to equivariant constructions. The finite
group case is treated explicitly in Section~\ref{sec:equivariant}.
\end{remark}

\subsection{Background: the Tanaka--Yu binary blow-up mechanism}\label{sec:blowup}

This subsection gives a self-contained recap of the binary closest-approach
blow-up scaling from \cite{Yu19} so that the rescaled profiles entering our
two-scale localization lemma and equivariant parity formulas are completely
explicit. Readers already familiar with \cite{Yu19} may proceed directly to
Subsection~\ref{sec:two-scale} for the new two-scale addition mechanism and
the proof of \Cref{thm:main-budget}.

To see where the additional negative directions in \Cref{thm:Yu}
come from, consider the relative motion near an isolated binary collision.
We use Yu's regularization \eqref{eq:Yu-regularization} with Newtonian
exponent $\alpha=1$.

\paragraph{Setup at closest approach.}
Write the $j$-th collision-free approximating trajectory as
\[
q_j(t)=\bigl(q_{1,j}(t),\ldots,q_{N,j}(t)\bigr),
\qquad \epsilon_j\downarrow0,
\]
where $q_{a,j}(t)\in\mathbb R^d$ is the position of body $a$ at time $t$.
Suppose that the limiting trajectory has an isolated binary collision of bodies
$i\neq\ell$ at time $T$, and denote their relative displacement along $q_j$ by
$h_j(t):=q_{i,j}(t)-q_{\ell,j}(t)$. Choose a time $t_j\to T$ at which $|h_j|$
attains its local minimum in a fixed small neighbourhood of $T$, and set
\[
\delta_j:=|h_j(t_j)|\longrightarrow0.
\]
Since each $q_j$ is collision-free, $\delta_j>0$, and at an interior minimum
$\langle h_j(t_j),\dot h_j(t_j)\rangle=0$.

\paragraph{The parameter controlling the regularization scale.}
For the two selected bodies, the Newtonian and added inverse-square
potentials are, respectively,
\[
\frac{m_i m_\ell}{|h_j|},
\qquad
\frac{\epsilon_jm_i m_\ell}{|h_j|^2}.
\]
Their ratio at closest approach is $\epsilon_j/\delta_j$. Hence we
introduce
$\lambda_j:=\frac{\epsilon_j}{\delta_j}.$
Although $\epsilon_j\to0$, the ratio $\lambda_j$ need not tend to
zero, since $\delta_j\to0$ as well. After extracting a subsequence,
we may assume $\lambda_j\to\lambda\in[0,+\infty]$.

\paragraph{Finite-ratio blow-up.}
First suppose $\lambda<+\infty$. The Newtonian length--time scaling
near a binary encounter is $\delta_j$ in space and
$\delta_j^{3/2}$ in time. Set
\[
\tau:=\frac{t-t_j}{\delta_j^{3/2}},
\qquad
w_j(\tau):=\frac{1}{\delta_j}
 h_j\bigl(t_j+\delta_j^{3/2}\tau\bigr).
\]
By construction, $|w_j(0)|=1$ and
$\langle w_j(0),w_j'(0)\rangle=0$. The rescaling magnifies the
shrinking closest-approach region into a region of fixed size in
$\tau$. Under the hypotheses of Yu's binary blow-up analysis
\cite{Yu19}, a subsequence converges to a collision-free profile
$w:\mathbb R\to\mathbb R^d$ satisfying
\begin{align*}
\frac{1}{M_{i\ell}}w''
&=-\frac{w}{|w|^3}-\frac{2\lambda w}{|w|^4},
\qquad M_{i\ell}:=m_i+m_\ell,\\
\frac{|w'|^2}{2M_{i\ell}}-\frac{1}{|w|}
-\frac{\lambda}{|w|^2}&=0,
\qquad |w(0)|=1,\quad
\langle w(0),w'(0)\rangle=0.
\end{align*}
The first equation is the limiting relative equation; the second is
its zero-energy normalization. Bodies outside the selected binary
pair do not appear at leading order: they remain a positive distance
away from this collision, and the corresponding external forces are
lower order under the blow-up.

\paragraph{Why transverse variations give negative directions.}
The limiting equation is central, so its solution $w$ lies in the
linear span of $w(0)$ and $w'(0)$, a space of dimension at most two.
When $d\ge3$, we can therefore choose at least $d-2$ independent
spatial directions perpendicular to the plane of motion. A variation
of the relative coordinate in one of these fixed directions is
represented by a scalar function $\phi(\tau)$. After extracting the
positive factor $m_im_\ell$, its quadratic form is
\[
Q_{\mathrm{prof}}[\phi]
=\int_{\mathbb R}
\left[\frac{|\phi'(\tau)|^2}{M_{i\ell}}
-\left(\frac{1}{|w(\tau)|^3}
+\frac{2\lambda}{|w(\tau)|^4}\right)|\phi(\tau)|^2
\right]\,\mathrm d\tau.
\]
Yu's Sturm comparison argument, which uses the total angular sweep
of the regularized profile, gives at least
$(d-2)i(1,\lambda)$ negative directions; in the notation used here,
\begin{equation}\label{eq:i-newton-lambda}
i(1,\lambda)
=\max\left\{k\in\mathbb Z:
 k<2\sqrt{1+\lambda}\right\}.
\end{equation}
In particular, the inequality in this definition is strict and
$i(1,0)=1$; see \cite[Lemma~3.1]{Yu19}. The index contribution is
therefore at least $d-2$ in the finite-ratio regime.

\paragraph{Returning to the original time variable.}
Let $\phi$ be a compactly supported profile variation with
$Q_{\mathrm{prof}}[\phi]<0$. Define the corresponding relative
variation along $q_j$ by
\[
\eta_j(t)
:=\delta_j\,\phi\!\left(
\frac{t-t_j}{\delta_j^{3/2}}\right),
\]
in one of the chosen transverse directions, and distribute this
relative displacement between bodies $i$ and $\ell$ so that their
mass-weighted barycentre remains fixed. Since
$\mathrm dt=\delta_j^{3/2}\,\mathrm d\tau$, both the kinetic term
and the dominant binary potential term scale by
$\delta_j^{1/2}$. Consequently, in the normalization above,
$Q_j[\eta_j]
=m_im_\ell\,\delta_j^{1/2}
\bigl(Q_{\mathrm{prof}}[\phi]+o(1)\bigr).$
The prefactor is positive; hence the negative sign of the profile
quadratic form persists in the regularized second variation for all
sufficiently large $j$. Uniformly bounded external Hessian terms are
of lower order. The same reasoning applies to a fixed
finite-dimensional negative space, via convergence of its Gram
matrices.

The essential point is that the physical support of $\eta_j$ has
length $O(\delta_j^{3/2})$ and collapses to $T$. Such variations are
available for the regularized trajectories, but do not arise from a
\emph{fixed} smooth test variation supported away from the collision
of the limiting trajectory. This explains why Yu's approximation
index may be strictly larger than the compact-support index
$\Mor(q)$: the two indices can detect negative directions on
different time scales.

\paragraph{The infinite-ratio regime.}
If instead $\lambda_j=\epsilon_j/\delta_j\to+\infty$, the Newtonian time
scaling is no longer appropriate and the closest-approach time scale is
$\delta_j^2/\sqrt{\epsilon_j}$. Writing $M=m_i+m_\ell$, the limiting
inverse-square relative equation and zero-energy identity
\cite[eqs.~(37)--(40)]{Yu19} are
\[
 w''=-\frac{2Mw}{|w|^4},
 \qquad
 |w'|^2=\frac{2M}{|w|^2},
 \qquad
 |w(0)|=1,
 \qquad
 \langle w(0),w'(0)\rangle=0.
\]
Consequently $(|w|^2)''=2|w'|^2+2\langle w,w''\rangle=0$, so
$|w(s)|\equiv1$ and the profile traces the unit circle in the plane
$\operatorname{span}\{w(0),w'(0)\}$. Along any constant unit vector
perpendicular to this plane, with scalar amplitude $f$, the profile
quadratic form (up to the positive factor $m_im_\ell$) is
\[
 \int_{\mathbb R}\left(\frac{|f'(s)|^2}{M}-2|f(s)|^2\right)\mathrm ds.
\]
The first Dirichlet sine mode on any interval of length greater than
$\pi/\sqrt{2M}$ is strictly negative, so disjoint translates produce
negative subspaces of arbitrary finite dimension, which transfer to the
approximants by the compactly supported profile pullback above.

For the unrestricted Dirichlet problem in dimension $d\ge3$, an infinite
closest-approach ratio therefore forces the indices along that subsequence
to tend to infinity; in dimension $d=2$ no normal direction is available,
and planar regularized zero-energy families with $\epsilon_j/\delta_j\to\infty$
(for instance $\epsilon_j=\delta_j^{3/4}$, whose zero-energy
Jacobi--Maupertuis metric on the punctured plane is complete with strictly
negative Gaussian curvature) can have planar Dirichlet index zero. Under
symmetry constraints one must likewise check admissibility: for example, an
admissible normal direction at a centred reflection yields arbitrarily many
negative tests by extending disjoint half-line tests with the required
parity. In the finite-ratio case, the inequality $i(1,\lambda)\ge i(1,0)=1$
gives the uniform binary lower bound used in \Cref{thm:Yu}.

The blow-up method goes back to Tanaka's Morse-index analysis of
collisions. Different regularization procedures can lead to different
closest-approach parameters and profile equations; their formulas
should not be identified without checking the specific scaling.
What is common is the mechanism: a rescaled, regular binary profile
possesses negative transverse variations, and these yield negative
directions for the approximating trajectories concentrated near the
collision.

Finally, Yu proves a separate continuation result in the spatial
Newtonian problem: when $d=3$ and $m_Y(q)=1$, the incoming and
outgoing unit relative directions at a binary collision exist and
agree; see \cite[Theorem~1.3]{Yu19}. This uses additional control of
the angular motion and does not follow from the one-sided Bessel
analysis carried out here.

\subsection{Adding fixed and concentrated negative spaces}\label{sec:two-scale}

We now prove the localization statement needed to add the two index
contributions.

Let
$\Mor(q) = \nminus\!\left( Q; C_c^\infty \bigl(I\setminus q^{-1}(\Delta),\mathcal X\bigr) \right).$
The key observation is that a profile variation can be normalized so
that its profile quadratic form remains of order one while its
$L^2$-norm tends to zero. This makes bounded coupling between
simultaneous but spatially distinct cluster profiles asymptotically
negligible.

To obtain a sum from the two index bounds, the next lemma controls
the mixed terms between negative directions at different scales.

\begin{lemma}[Addition of fixed and concentrated negative spaces]
\label{lem:two-scale-index}
Let $Q_j$ be the second variation at $q_j$ of the action with potential
$U+\epsilon_jU_2$ in \eqref{eq:Yu-regularization}, and assume the local
convergence hypothesis \eqref{eq:local-Hessian-convergence} of
\Cref{prop:transfer}. Select finitely many
collision events. For every selected internal cluster block $a$,
assume that there exist
\[
t_{a,j}\longrightarrow T_a,
\qquad
\tau_{a,j}\downarrow0,
\]
and a constant mass isometry
\[
P_a:\mathbb R^{k_a}\longrightarrow\mathcal X_a
\]
such that the rescaled symmetric matrices
\begin{equation*}
V_{a,j}(s)
=
\tau_{a,j}^2
P_a^T
D^2
\bigl(
U+\epsilon_jU_2
\bigr)
\left(
q_j(t_{a,j}+\tau_{a,j}s)
\right)
P_a
\end{equation*}
converge uniformly on every compact $s$-interval to a continuous
symmetric matrix
$V_a(s).$

Suppose that selected blocks with the same limiting time $T_a$ belong
to distinct collision clusters and that the Hessian coupling between
such blocks is uniformly bounded.

Assume that the profile form
\begin{equation*}
Q_a^{\rm prof}[\psi]
=
\int_{\mathbb R}
\left(
|\psi'(s)|^2
+
\langle V_a(s)\psi(s),\psi(s)\rangle
\right)\mathrm ds
\end{equation*}
has a $\beta_a$-dimensional negative subspace generated by compactly
supported variations. Assume that the fixed collision-free tests and
the rescaled profile variations belong to the admissible spaces of
$Q_j$. Then
\begin{equation}\label{eq:two-scale-index}
\Mor(q)
+
\sum_a\beta_a
\le
\liminf_{j\to\infty}
\nminus(Q_j).
\end{equation}

It is enough that the hypotheses hold after passing to a subsequence
realizing the lower limit on the right-hand side.
\end{lemma}

\begin{proof}
Let $F\subset C_c^\infty \bigl(I\setminus q^{-1}(\Delta),\mathcal X\bigr)$ be an arbitrary finite-dimensional negative space for $Q$. By
\Cref{prop:transfer}, its Gram matrix with respect to $Q_j$ remains
negative definite for all sufficiently large $j$.

For every selected profile $a$, choose a compactly supported smooth
basis $\psi_{a,1},\ldots,\psi_{a,\beta_a}$ of a negative space for $Q_a^{\rm prof}$. If the original negative
space is given only in the profile form domain, smooth approximation
and finite-dimensional stability of negative Gram matrices provide
such a basis.

Define the normalized pullbacks
\begin{equation*}
u_{a,p,j}(t)
=
\sqrt{\tau_{a,j}}\,
P_a
\psi_{a,p}\left(
\frac{t-t_{a,j}}{\tau_{a,j}}
\right).
\end{equation*}
Since $P_a$ is a mass isometry, $P_a^TM_aP_a=I,$ a direct change of variables gives
\begin{align*}
\int
|u_{a,p,j}'|_M^2\,\mathrm dt
&=
\int
|\psi_{a,p}'(s)|^2\,\mathrm ds,
\\
\int
D^2(U+\epsilon_jU_2)(q_j)
[u_{a,p,j},u_{a,r,j}]
\,\mathrm dt
&=
\int
\left\langle
V_{a,j}(s)\psi_{a,p}(s),
\psi_{a,r}(s)
\right\rangle
\mathrm ds.
\end{align*}
Thus the Gram matrix of the pulled-back profile family converges to the
negative-definite Gram matrix of
$Q_a^{\rm prof}$.

At the same time,
\begin{equation}\label{eq:profile-L2-small}
\|u_{a,p,j}\|_{L_M^2}^2
=
\tau_{a,j}^2
\|\psi_{a,p}\|_{L^2}^2
\longrightarrow0.
\end{equation}

Because the support of $F$ is contained in a fixed compact subset of
the collision-free time set, while the supports of
$u_{a,p,j}$ shrink to collision times, for sufficiently large $j$ the
two supports are disjoint. Hence their mixed quadratic-form terms
vanish exactly.

If $T_a\neq T_b,$ the profile supports associated with $a$ and $b$ are also disjoint for
large $j$, and their mixed terms vanish.

Suppose instead that $T_a=T_b$ but that $a$ and $b$ are distinct collision clusters. The constant
mass-orthogonal decomposition eliminates mixed kinetic terms and mixed
internal-potential terms. The only remaining interaction comes from
the bounded external Hessian. Therefore
$\left| Q_j(u_{a,p,j},u_{b,r,j}) \right| \le C \|u_{a,p,j}\|_{L_M^2} \|u_{b,r,j}\|_{L_M^2}.$
By \eqref{eq:profile-L2-small}, $\left| Q_j(u_{a,p,j},u_{b,r,j}) \right| = O(\tau_{a,j}\tau_{b,j}) \longrightarrow0.$ No comparison between the two shrinking scales is required.

Consequently the full Gram matrix on $F \oplus \bigoplus_a \operatorname{span} \{ u_{a,1,j},\ldots,u_{a,\beta_a,j} \}$ converges to a block-diagonal negative-definite matrix. For all
sufficiently large $j$ this entire space is negative definite, and
therefore
$\nminus(Q_j) \ge \dim F+\sum_a\beta_a.$
Taking the lower limit and then the supremum over all finite negative
spaces $F$ gives \eqref{eq:two-scale-index}.

If a profile has infinite Morse index, choose an arbitrary finite
negative-dimensional profile subspace and repeat the argument.

Finally, if the right-hand side of \eqref{eq:two-scale-index} is defined
through a lower limit, begin with a subsequence realizing that lower
limit and make all subsequent finite extractions inside that subsequence.
\end{proof}

The lemma is not restricted to binary profiles: whenever an isolated
higher-order collision admits a regular rescaled profile with a known
finite-dimensional negative space (for instance computed on a finite profile
interval via \Cref{thm:regular-maslov}), its contribution adds in the same
way. Extracting such higher-order profiles requires additional dynamical
input, and nested scales within a single cluster are not automatically
additive because the proof relies on disjoint time supports or distinct
internal cluster blocks.

\subsection{Additive binary index bound}

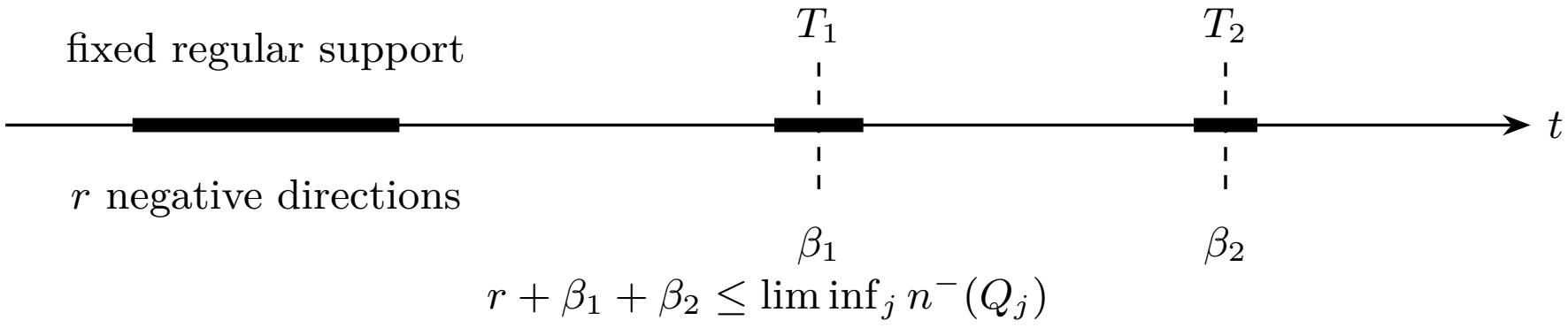
\begin{figure}[tb]
\centering
\begin{tikzpicture}[>=Stealth,x=.95cm,y=.8cm]
\draw[->] (0,0)--(12,0) node[right] {$t$};

\draw[line width=3pt] (1,0)--(3.1,0);
\node[above=8pt] at (2.05,0) {fixed regular support};
\node[below=8pt] at (2.05,0) {$r$ negative directions};

\draw[line width=3pt] (6.05,0)--(6.75,0);
\draw[dashed] (6.4,-.6)--(6.4,.7);
\node[above=14pt] at (6.4,0) {$T_1$};
\node[below=18pt] at (6.4,0) {$\beta_1$};

\draw[line width=3pt] (9.35,0)--(9.85,0);
\draw[dashed] (9.6,-.6)--(9.6,.7);
\node[above=14pt] at (9.6,0) {$T_2$};
\node[below=18pt] at (9.6,0) {$\beta_2$};

\node at (6,-1.6)
{$r+\beta_1+\beta_2
\le
\liminf_j\nminus(Q_j)$};
\end{tikzpicture}

\caption{Fixed and concentrated negative spaces can be used
simultaneously. The short intervals carrying the profile variations
shrink toward collision times, while the fixed negative space stays a
positive distance from the collision set. For simultaneous spatially
distinct clusters, the mixed terms need not vanish, but the bounded
coupling and the small $L^2$ norms in
\eqref{eq:profile-L2-small} force them to zero.}
\label{fig:two-scale}
\end{figure}

The localization lemma adds the surviving negative directions to the
binary costs, establishing \Cref{thm:main-budget} (see also
Figure~\ref{fig:two-scale}).

\begin{theorem}[Additive Newtonian binary index bound]
\label{thm:additive-binary}
Let $d\ge3$ and let $q$ be a weak critical point satisfying Yu's
hypotheses. Then
\begin{equation}\label{eq:additive-binary}
\Mor(q)
+
(d-2)\mathcal B(q)
\le
m_Y(q).
\end{equation}
The compact-support index is taken on the same time interval as the
approximation index. Distinct simultaneous binary collision clusters
are counted separately.

More generally, for every one admissible approximating sequence,
\begin{equation}\label{eq:additive-one-sequence}
\Mor(q)
+
(d-2)\mathcal B(q)
\le
\liminf_{j\to\infty}\nminus(Q_j).
\end{equation}
\end{theorem}

\begin{proof}
Choose an admissible approximating sequence, then a subsequence realizing its lower limiting index $\liminf_j\nminus(Q_j)$.

Select finitely many binary collision events of $q$. Since the selection
is finite, Yu's closest-approach extraction can be performed for all of
them after a common diagonal subsequence.

Consider one selected binary. In the Newtonian case $\alpha=1$, if
\[
\lambda
=
\lim_j
\frac{\epsilon_j}{\delta_j}
<+\infty,
\]
the finite-ratio profile has at least $(d-2)i(1,\lambda)$ negative directions. Since $i(1,\lambda)\ge i(1,0)=1,$ this gives at least $d-2$ negative directions.

If instead $\lambda=+\infty,$ since $d\ge3$ the direct normal-profile
calculation in Section~\ref{sec:blowup} yields arbitrarily many compactly
supported negative directions, so in particular we may select $d-2$ of them.

The associated physical time scales tend to zero. Distinct collision
times therefore give disjoint supports for sufficiently large $j$.

If several selected binary clusters collide at the same time, they are
distinct classes of the collision partition and therefore have disjoint
labels and distinct limiting cluster centres. Their mutual Newtonian
and regularized Hessian interaction is uniformly bounded on a small
common neighbourhood. Thus the hypotheses of
\Cref{lem:two-scale-index} are satisfied.

Applying that lemma gives, for any finite collection of selected binary
events,
\[
\Mor(q) + (d-2)\, \#\{\text{selected binary clusters}\} \le \liminf_{j\to\infty}\nminus(Q_j).
\]
Taking the supremum over all finite selections yields
\eqref{eq:additive-one-sequence}. If $\mathcal B(q)=+\infty$, the same
argument forces the lower limiting index to be $+\infty$.

Since \eqref{eq:additive-one-sequence} holds for every admissible
regularizing sequence, taking the infimum in the definition of
$m_Y(q)$ proves \eqref{eq:additive-binary}.
\end{proof}

The new ingredient in \Cref{thm:additive-binary} is not the binary
profile count itself, which is inherited from Tanaka and Yu. The new
point is the simultaneous localization of two distinct kinds of
negative spaces: fixed collision-free directions and directions
concentrating at binary collisions. The separate bounds
$\Mor(q)\le m_Y(q)$ and $(d-2)\mathcal B(q)\le m_Y(q)$ give only their
maximum; the two-scale lemma proves that their dimensions add.

The remaining index bounds the number of binary events, including
simultaneous ones.

\begin{corollary}[The index remaining for binary collisions]
\label{cor:remaining-index}
Suppose $m_Y(q)\le k$ and suppose that a verified lower bound
$\Mor(q)\ge r$
is available, where
$0\le r\le k.$
Then
\begin{equation}\label{eq:remaining-index}
\mathcal B(q)
\le
\left\lfloor
\frac{k-r}{d-2}
\right\rfloor.
\end{equation}

In particular, in dimension $d=3$,
\[
m_Y(q)\le1,
\qquad
\Mor(q)\ge1
\]
exclude every interior binary collision. If every other possible
interior collision possesses a supercritical accumulation configuration
covered by \textbf{(AS)}, then the trajectory is collision-free in the
interior.
\end{corollary}

\begin{proof}
The additive inequality gives $r+(d-2)\mathcal B(q) \le \Mor(q)+(d-2)\mathcal B(q) \le m_Y(q) \le k.$ Therefore $(d-2)\mathcal B(q)\le k-r,$ which gives \eqref{eq:remaining-index}.

For the final assertion, the binary collisions are excluded by
\eqref{eq:remaining-index}, while every supercritical higher-order
collision is excluded by \Cref{thm:no-limit} together with $\Mor(q)\le m_Y(q)<\infty.$ Together with \Cref{thm:additive-binary}, this completes the proof of \Cref{thm:main-budget}. \end{proof}

The integer $r$ may be obtained entirely on regular collision-free
intervals, for instance from a Dirichlet Morse--Maslov count or from a
verified negative Gram matrix. By \Cref{prop:local-global}, negative
directions supported on disjoint regular intervals add.

An upper bound $k=1$ from a mountain-pass approximation does not by itself
imply $r=1$, since the single negative direction of the approximating critical
points may concentrate at a collision and vanish from every fixed
collision-free support; persistence of a regular negative direction must
therefore be verified separately for the variational construction at hand.

\section{Equivariant collisions}
\label{sec:equivariant}

Simultaneous collisions need not be related by symmetry. When symmetry
does relate them, however, the admissible negative directions are no
longer independent. The unrestricted index counts all independent
cluster variations, whereas an equivariant index counts only the
directions compatible with the group action. We now identify the
correct local fixed space and show how the cluster formulas compress to
that space.

A second distinction is essential. For one-sided variations supported
near a collision, a time reflection exchanging the two sides of the
collision does not constrain the freely chosen variation on one
oriented side. By contrast, a closest-approach profile centred at a
reflection-fixed collision time passes through the reflection centre
and must satisfy a parity condition. These two situations are treated
separately.

\subsection{The symmetry group and the stabilizer of an oriented collision germ}

Let $G$ be a finite group. Assume that $G$ acts isometrically on the
time circle $\mathbb T=\R/P\mathbb Z$ through maps $\tau_g$, on physical space through $O_g\in O(d),$ and on the labels through mass-preserving permutations $\sigma_g$: $m_{\sigma_g(i)}=m_i.$ The induced mass isometry on the zero-centre-of-mass configuration
space is
\begin{equation*}
(\mathscr R_g z)_i
=
O_g z_{\sigma_g^{-1}(i)}.
\end{equation*}
We assume that the time and spatial-label actions are representations.

A trajectory and a variation are $G$-equivariant when
\begin{equation}\label{eq:equivariance}
q(\tau_g t)=\mathscr R_g q(t),
\qquad
\xi(\tau_g t)=\mathscr R_g\xi(t)
\qquad
(g\in G).
\end{equation}
The Newtonian action and its second variation are invariant under this
action. We denote by $\Mor^G(q)$ the compact-support Morse index restricted to smooth equivariant
variations whose supports avoid the collision times.

Fix an oriented collision germ at a collision time $T$, for instance
the approach to $T$ from the left. Define
\begin{equation}\label{eq:germ-stabilizer}
H
=
\{g\in G:
\tau_g(T)=T,\ \tau_g'(T)=+1\}.
\end{equation}
Because an orientation-preserving isometry of the circle is a rotation,
one which fixes a point is the identity. Hence $H=\ker\tau,$ where $\ker\tau$ denotes the subgroup acting trivially on time. A time
reflection fixing $T$ exchanges the left and right germs and therefore
does not belong to $H$.

Set
$W=\cX^H = \{z\in\cX:\mathscr R_hz=z\text{ for every }h\in H\}.$

\begin{lemma}[Extension from an oriented germ]
\label{lem:germ-extension}
Let $J$ be a sufficiently short one-sided interval adjacent to $T$ such
that the distinct intervals
\[
\tau_gJ,
\qquad
gH\in G/H,
\]
are pairwise disjoint and contain no collision time in their interiors.
Then restriction to $J$ gives a linear bijection between

\[
\left\{
\begin{array}{c}
G\text{-equivariant smooth variations supported}\\
\text{in }\bigcup_{gH\in G/H}\tau_gJ
\end{array}
\right\}
\]
and
$C_c^\infty(J,W).$

If $\mathcal E\xi$ denotes the equivariant extension of
$\xi\in C_c^\infty(J,W)$, then
\begin{equation}\label{eq:extension-form}
Q[\mathcal E\xi]
=
[G:H]\,Q_J[\xi].
\end{equation}
Consequently the two spaces have the same negative index, and the
global equivariant index is at least the local index of the $H$-fixed
problem on $J$.
\end{lemma}

\begin{proof}
For $t\in J$ and $g\in G$, define $(\mathcal E\xi)(\tau_gt) = \mathscr R_g\xi(t)$ on $\tau_gJ$, and set the extension equal to zero outside the union of
these intervals.

We first check that the definition is independent of the representative
of a coset. If $g_1H=g_2H$, then $g_2^{-1}g_1=h\in H.$ Since $h$ acts trivially on time, $\tau_{g_1}t=\tau_{g_2}t,$ and because $\xi(t)\in W$, $\mathscr R_{g_1}\xi(t) = \mathscr R_{g_2}\mathscr R_h\xi(t) = \mathscr R_{g_2}\xi(t).$ Thus the extension is well defined. Since $\xi$ is compactly supported
in the interior of $J$, its transported copies vanish near the
endpoints of the image intervals, so the zero extension is smooth.

Conversely, an equivariant variation supported in the union is
completely determined by its restriction to $J$. For $h\in H$, $\xi(t) = \xi(\tau_ht) = \mathscr R_h\xi(t),$ so the restriction takes values in $W$.

Finally, each time isometry preserves the measure $\dd t$ in absolute
value and preserves the squared time derivative. The spatial-label
action is a mass isometry, and the potential Hessian is equivariant.
Therefore the contribution of every image interval equals $Q_J[\xi]$.
There are $[G:H]$ such intervals, which gives
\eqref{eq:extension-form}. Multiplication of a quadratic form by a
positive scalar does not change the dimension of its negative
subspaces.
\end{proof}

At a reflection-symmetric collision, a one-sided variation supported
away from the collision time determines its reflected counterpart on
the other side. It does not satisfy an additional even or odd condition
on the freely chosen one-sided germ. This is precisely why the local
stabilizer in \eqref{eq:germ-stabilizer}, rather than the full isotropy
group of the collision time, enters the one-sided collision analysis.

\subsection{Compression to cluster stabilizers}

The subgroup $H$ preserves the collision partition and permutes its
classes. Let $\mathcal O\subset\cP_{\rm coll}(T)$ be one $H$-orbit of colliding clusters, and let $\cC\in\mathcal O$ be a
representative. Define the cluster stabilizer $H_{\cC} = \{h\in H:\sigma_h\cC=\cC\}$ and the fixed internal space $W_{\cC} = \cX_{\cC}^{H_{\cC}}.$ Here the fixed-point condition uses the full induced spatial-label
action, not only the permutation of scalar labels. If
$W_{\cC}=\{0\}$, the orbit contributes no admissible internal
variation.

\begin{lemma}[One independent internal block per cluster orbit]
\label{lem:orbit-block}
There is a constant mass isometry
\begin{equation*}
\left(
\bigoplus_{\cD\in\mathcal O}
\cX_{\cD}
\right)^H
\simeq
W_{\cC}.
\end{equation*}
Under this isometry, the sum of the internal quadratic forms over the
orbit $\mathcal O$ restricts to the representative internal form on
$W_{\cC}$. The external Hessian remains a bounded symmetric
perturbation after restriction to the full $H$-fixed space.
\end{lemma}

\begin{proof}
Let $m=|\mathcal O|.$ Given $u\in W_{\cC}$ and $\cD=h\cC$, define the component in
$\cD$ by $u_{\cD} = m^{-1/2}\mathscr R_hu.$ If $h_1\cC=h_2\cC$, then
$h_2^{-1}h_1\in H_{\cC}$, and therefore $\mathscr R_{h_1}u = \mathscr R_{h_2}u.$ Thus the definition is independent of the chosen transporter.

The resulting vector is $H$-fixed. Conversely, every $H$-fixed vector
on the orbit is determined by its component in $\cC$, and this
component must lie in $W_{\cC}$. Moreover,
$\sum_{\cD\in\mathcal O} |u_{\cD}|_M^2 = m\cdot m^{-1}|u|_M^2 = |u|_M^2,$
so the map is an isometry.

Equivariance of the trajectory and invariance of the internal
potentials identify the transported cluster Hessians. Since every
component is multiplied by $m^{-1/2}$, the $m$ equal contributions
sum exactly to the representative quadratic form. Finally, compression
of a bounded symmetric operator by an isometry cannot increase its
operator norm.
\end{proof}

Assume first \textbf{(LC)}. Since every $h\in H_{\cC}$ acts trivially
on time and preserves the cluster, the actual normalized shape
$\theta_{\cC}(t)$ is fixed by the induced $H_{\cC}$-action. Hence its
limit $a_{\cC}$ is fixed as well. The mass-selfadjoint operator
$B_{\cC}$ commutes with $H_{\cC}$; its Euclidean matrix
$\widehat B_{\cC}$ commutes with the induced action in the chosen
mass-orthonormal coordinates.

To keep the physical and Euclidean spaces distinct, write
$B_{\cC}^{H_{\cC}}=B_{\cC}|_{W_{\cC}}$ for the mass-selfadjoint
restriction. In a mass-orthonormal basis of $W_{\cC}$ its symmetric
matrix is the corresponding compression of $\widehat B_{\cC}$. Let $B_H$ be the direct sum of these compressed blocks, one for each
cluster orbit, together with the zero block on the fixed barycentric
variables.

The equivariant count uses multiplicities in the stabilizer-fixed
spaces, once per cluster orbit. Symmetry-related copies do not provide
independent variations.

\begin{theorem}[Equivariant threshold and logarithmic density]
\label{thm:equivariant}
Let $q$ be an equivariant trajectory with an isolated collision
satisfying \textbf{(LC)}. Consider the local problem on one oriented
collision germ, with variations in $W=\cX^H$.

\begin{enumerate}[label=(\roman*)]

\item
If, for some cluster orbit representative $\cC$,
$B_{\cC}^{H_{\cC}}$ has an eigenvalue below $-1/4$, then the local
and global equivariant compact-support indices are infinite.

\item
If every $B_{\cC}^{H_{\cC}}$ is strictly above $-1/4$, then the
equivariant form is coercive on a sufficiently small collision
neighbourhood and its local collision index is zero.

\item
For the truncated local equivariant Dirichlet index
$\mathcal N_H(\rho,\varepsilon)$,
\begin{equation}\label{eq:equivariant-density}
\lim_{\rho\downarrow0}
\frac{
\mathcal N_H(\rho,\varepsilon)
}{
\log(\varepsilon/\rho)
}
=
\sum_{\mathcal O\in\cP_{\rm coll}(T)/H}
\frac1\pi
\sum_{b<-1/4}
\dim
\left(
E_{\cC,b}^{H_{\cC}}
\right)
\sqrt{-b-\frac14}.
\end{equation}
Here $\cC$ is any representative of $\mathcal O$,
$E_{\cC,b}\subset\cX_{\cC}$ is the full eigenspace of $B_{\cC}$ associated
with $b$, and $E_{\cC,b}^{H_{\cC}} = E_{\cC,b}\cap W_{\cC}.$ There is no factor $|\mathcal O|$ and no factor $[G:H]$.
\end{enumerate}

\end{theorem}

\begin{proof}
By \Cref{lem:orbit-block}, the constant mass decomposition restricts to
one internal block $W_{\cC}$ for every cluster orbit, together with the
fixed barycentric block. The external Hessian remains bounded.
Therefore the proofs of
\Cref{thm:dichotomy,thm:growth}
apply verbatim to the compressed form.

Since $B_{\cC}$ commutes with the $H_{\cC}$-action, every
eigenspace $E_{\cC,b}$ is $H_{\cC}$-invariant, and the multiplicity of
$b$ in the compressed matrix is exactly $\dim E_{\cC,b}^{H_{\cC}}.$ This proves the local assertions and the density
\eqref{eq:equivariant-density}.

Finally, \Cref{lem:germ-extension} transports any local fixed-space
negative subspace to the global equivariant variation class while
scaling the quadratic form by the positive constant $[G:H]$, which
leaves the negative index unchanged rather than multiplying it by the
time-orbit size.
\end{proof}

By the same constant compression (\Cref{lem:orbit-block}), the
finite-neighbourhood coupling estimates, Friedrichs exhaustion, and
regular Morse--Maslov formulas of
\Cref{thm:coupling,thm:exhaustion,thm:regular-maslov} also hold after
restriction to the fixed space; at a regular time cut, the correction
is the dimension of the fixed trace space.

The invariant multiplicity can be computed without constructing an
explicit invariant basis. Since
$\frac1{|H_{\cC}|} \sum_{h\in H_{\cC}} \mathscr R_h$
is the orthogonal projection onto the fixed subspace,
\begin{equation*}
\dim
\left(
E_{\cC,b}^{H_{\cC}}
\right)
=
\frac1{|H_{\cC}|}
\sum_{h\in H_{\cC}}
\operatorname{tr}
\left(
\mathscr R_h|_{E_{\cC,b}}
\right).
\end{equation*}
Thus an unrestricted supercritical eigenvalue produces an equivariant
obstruction precisely when its eigenspace contains a nonzero invariant
vector.

\subsection{Critical limit sets with symmetry}

The symmetry reduction itself uses constant fixed spaces and does not
need the convergence theorem.
Assume \textbf{(AS)}. Since each actual shape
$\theta_{\cC}(s)$ is fixed by $H_{\cC}$, the matrix
$\widehat B_{\cC}^*(\theta_{\cC}(s))$ commutes with the stabilizer
represented in the same Euclidean coordinates.
For an $H_{\cC}$-fixed normalized configuration $a$, put
$B_{\cC}^{*}(a)=\frac{2}{9U_{\cC}^{*}}M_{\cC}^{-1}D^2U_{\cC}(a)$
on $\cX_{\cC}$ and define
$D_{\cC}^{H_{\cC}}(a)=
\Phi(B_{\cC}^{*}(a)|_{W_{\cC}}+\frac14 I_{W_{\cC}})$,
where $\Phi$ is evaluated in any mass-orthonormal basis of $W_{\cC}$.

The constant compression and averaged counting theorem give the
averaged formula directly from \textbf{(AS)}. In the standing Newtonian
setting it specializes to \eqref{eq:equivariant-density}.

\begin{theorem}[Equivariant formula on a critical level]
\label{cor:equivariant-level}
Under \textbf{(AS)} and \eqref{eq:equivariance},
\begin{equation*}
\mathcal N_H(\rho,\varepsilon)
=
\int_{s_0}^{S}
\sum_{\mathcal O\in\cP_{\rm coll}(T)/H}
D_{\cC}^{H_{\cC}}
\bigl(
\theta_{\cC}(s)
\bigr)
\,\dd s
+
o(S-s_0).
\end{equation*}
A finite equivariant compact-support index excludes every accumulation
configuration carrying a stabilizer-invariant supercritical eigendirection.
Uniform strict subcriticality of all compressed matrices on all
cluster limit sets gives coercivity on a sufficiently small
equivariant collision neighbourhood.
\end{theorem}

\begin{proof}
Apply \Cref{lem:orbit-block} to obtain a constant fixed-space
compression. The compressed variable coefficient satisfies the same
fixed-window slow-variation property as the unrestricted coefficient,
because the compression is constant. Hence
\Cref{thm:averaged,thm:no-limit} apply. The separated-window negative
tests used in the proof of \Cref{thm:no-limit} lie in
$W_{\cC}$ and therefore extend equivariantly by
\Cref{lem:germ-extension}.
\end{proof}

If a regularized variational construction produces $G$-equivariant
approximants with equivariant indices bounded by $k$, the proof of
\Cref{prop:transfer} applies word for word with an equivariant basis and
gives $\Mor^G(q)\le k.$ Thus \Cref{thm:equivariant,cor:equivariant-level} apply directly to
equivariant finite-index constructions.

By contrast, Yu's unrestricted binary estimate cannot simply be added
to an equivariant index bound. The binary profile test spaces must first
be restricted to the same symmetry class. We now perform that
restriction.

\subsection{Concentrated binary index without a time reflection at the collision}

The one-sided fixed-space argument extends to closest-approach binary
profiles provided the collision time has no reflecting element in its
time isotropy. Let $q_j$ be $G$-equivariant critical points of the
regularized action $\mathcal A_{\epsilon_j}$, satisfying the
convergence and bounded-action hypotheses of Yu's construction. Set
$K_G = \liminf_{j\to\infty} \ind^G \bigl( d^2\mathcal A_{\epsilon_j}(q_j) \bigr).$

Let a selected binary collision be $\cC=\{i,\ell\}$ at time $T$, and assume $G_T = \{g\in G:\tau_g(T)=T\} = H = \ker\tau.$ Thus no time reflection fixes $T$.

For $h\in H_{\cC}$ define the induced action on the binary relative
vector by
\begin{equation*}
S_h
=
\begin{cases}
O_h,
&
\sigma_hi=i,\ \sigma_h\ell=\ell,
\\[3pt]
-O_h,
&
\sigma_hi=\ell,\ \sigma_h\ell=i.
\end{cases}
\end{equation*}
A label exchange can occur only when the two masses agree. Define
\[
F_{\cC}
=
\{v\in\R^d:S_hv=v\text{ for every }h\in H_{\cC}\},
\qquad
d_{\cC}^{\rm fix}
=
\dim F_{\cC}.
\]
The maps $S_h$ form an orthogonal representation. Equivariance implies
that every actual relative vector
$q_{i,j}(t)-q_{\ell,j}(t)$ belongs to $F_{\cC}$.

For a binary profile, the admissible normal directions are those in
the invariant relative-vector space perpendicular to the profile plane.

\begin{theorem}[Equivariant binary index budget]
\label{thm:equiv-binary-budget}
Choose finitely many $G$-orbits $\mathcal O$ of binary collision events
$(T,\cC)$ satisfying $G_T=\ker\tau$. For every representative arising
from the regularized sequence,
$d_{\cC}^{\rm fix}\ge2.$
Moreover,
\begin{equation}\label{eq:equiv-binary-budget}
\Mor^G(q)
+
\sum_{\mathcal O}
\left(
d_{\cC}^{\rm fix}-2
\right)
\le
K_G.
\end{equation}

The number $d_{\cC}^{\rm fix}$ is constant on each event orbit.
Along a subsequence realizing $K_G$ on which all closest-approach ratios
have finite limits
\[
\lambda_{\cC}
=
\lim_j
\frac{\epsilon_j}{\delta_{\cC,j}},
\]
one has the sharper estimate
\begin{equation}\label{eq:equiv-binary-ratio}
\Mor^G(q)
+
\sum_{\mathcal O}
\left(
d_{\cC}^{\rm fix}-2
\right)
i(1,\lambda_{\cC})
\le
K_G,
\end{equation}
where
$i(1,\lambda)
=
\max
\{n\in\mathbb Z:n<2\sqrt{1+\lambda}\}.$
If, along a subsequence realizing $K_G$, some selected ratio
$\epsilon_j/\delta_{\cC,j}$ tends to $+\infty$ and $d_{\cC}^{\rm fix}>2$, then
$K_G=+\infty$. No formula contains an additional factor equal to the size of
the collision-event orbit.
\end{theorem}

\begin{proof}
Perform Yu's binary closest-approach extraction along a subsequence
realizing $K_G$. At the rescaled closest approach, the finite-ratio
profile satisfies $|w(0)|=1, \qquad \langle w(0),w'(0)\rangle=0,$ and the zero-energy identity gives $w'(0)\neq0$. Since the original
relative vectors and their derivatives are fixed by the induced
representation, both $w(0),\quad w'(0)$ belong to $F_{\cC}$. They are linearly independent, so the profile plane $\Pi = \operatorname{span}\{w(0),w'(0)\}$ is two dimensional and lies in $F_{\cC}$. Hence
$d_{\cC}^{\rm fix}\ge2.$
The same conclusion holds in the infinite-ratio scaling: its
zero-energy inverse-square profile has $|w(0)|=1$,
$\langle w(0),w'(0)\rangle=0$, and $|w'(0)|^2=2(m_i+m_\ell)>0$.
Thus it too spans a two-dimensional plane in $F_{\cC}$.

The transverse profile form is the same scalar Sturm form in every
direction normal to $\Pi$. The admissible constant transverse
directions are $F_{\cC}\cap\Pi^\perp,$ whose dimension is $d_{\cC}^{\rm fix}-2.$ Tensoring an orthonormal basis of this space with the
$i(1,\lambda_{\cC})$ independent negative scalar profile tests gives $(d_{\cC}^{\rm fix}-2)i(1,\lambda_{\cC})$ independent invariant negative directions.

In the infinite-ratio regime, the scalar transverse profile has
infinite index. Hence, if
$d_{\cC}^{\rm fix}-2>0$, arbitrarily many admissible negative
directions exist.

Transport the profile variation to all clusters in the same $H$-orbit
using the normalized replication of \Cref{lem:orbit-block}, and then
to the remaining time intervals by the $G$-action. Since
$G_T=\ker\tau$, sufficiently small two-sided neighbourhoods of the
distinct times in the orbit $GT$ are disjoint and no time parity
condition is imposed. The replication multiplies the sum of the internal cluster quadratic
forms (and kinetic terms) by a positive constant, which is removed by
normalization, whereas any mixed external Hessian between simultaneous
symmetry-related clusters is bounded by $O(\tau_{a,j}\tau_{b,j})\to0$
on normalized profile tests via \eqref{eq:profile-L2-small}.

Different event orbits either have disjoint time supports or lie in
distinct internal cluster blocks. Therefore the two-scale argument of
\Cref{lem:two-scale-index} applies inside the equivariant variation
space. It also allows us to add any finite negative subspace of the
limiting equivariant form. Taking the supremum of its dimension gives
\eqref{eq:equiv-binary-ratio}. Since
$i(1,\lambda)\ge1$, the uniform estimate
\eqref{eq:equiv-binary-budget} follows.

Finally, stabilizers of representatives in the same event orbit are
conjugate, and the transported relative-vector representations are
unitarily equivalent. Hence $d_{\cC}^{\rm fix}$ is constant on the
orbit.
\end{proof}

In dimension three, a binary with
$d_{\cC}^{\rm fix}=3$ costs at least one equivariant negative
direction per collision-event orbit. If symmetry confines the relative
motion to a fixed plane, then $d_{\cC}^{\rm fix}=2$ and this particular
normal-profile lower bound is zero. Several symmetry-related binaries
in the same event orbit still determine only one independent invariant
family; binaries in distinct event orbits contribute separately.

\subsection{The binary profile cost at a centred time reflection}

Suppose now that the collision time is fixed by a time reflection and
that the closest approach of the approximating binary is centred at that
fixed time. The profile variation then decomposes into even and odd parity
sectors with distinct endpoint conditions and separate Sturm counts on the
half-line $s>0$.

\begin{proposition}[The binary profile cost at a centred reflection]
\label{prop:binary-parity}
Let a binary collision event $(T,\cC)$ have stabilizer $G_{T,\cC}\subset G$
containing a time reflection, and assume that the closest approach of the
approximants occurs at the fixed time $T$. Let
$H_{\cC}=\{g\in G_{T,\cC}:\tau_g=\mathrm{id}\}$ be the subgroup acting
trivially on time. Let $F$ be the relative-vector space fixed by $H_{\cC}$,
and let $S$ denote the induced action on $F$ of one reflecting element of
$G_{T,\cC}$.

Then $S^2=I \quad\text{on }F.$ Let $F=F^+\oplus F^-$ be the orthogonal decomposition into its $+1$ and $-1$ eigenspaces.

For a finite closest-approach ratio $\lambda$, the admissible
\emph{normal} profile index is
\begin{equation}\label{eq:binary-parity-cost}
\beta^{\rm normal}
=
(\dim F^+-1)n_{\rm even}(\lambda)
+
(\dim F^--1)n_{\rm odd}(\lambda),
\end{equation}
where
\begin{align}
n_{\rm even}(\lambda)
&=
\#\left\{
j\in\mathbb Z_{\ge0}:
j+\frac12<\sqrt{1+\lambda}
\right\},
\label{eq:even-count}
\\
n_{\rm odd}(\lambda)
&=
\#\left\{
j\in\mathbb Z_{\ge1}:
j<\sqrt{1+\lambda}
\right\}.
\label{eq:odd-count}
\end{align}
Moreover,
\[
\dim F^+\ge1,
\qquad
\dim F^-\ge1.
\]

At the Newtonian unperturbed ratio $\lambda=0$,
\[
n_{\rm even}(0)=1,
\qquad
n_{\rm odd}(0)=0,
\]
and therefore
$\beta^{\rm normal}
=
\dim F^+-1.$
This is a lower bound for the full local equivariant profile index and
may be added to fixed-support negative directions and to the costs of
other independent event orbits by the two-scale localization argument.
\end{proposition}

\begin{proof}
The square of a reflecting element acts trivially on time and therefore
belongs to $H_{\cC}$. Since $H_{\cC}$ acts trivially on $F$, the induced map
satisfies $S^2=I$ on $F$. It is orthogonal, hence
$F=F^+\oplus F^-.$

Centring the profile at the reflection-fixed time gives $w(-s)=Sw(s).$ Consequently, $w(0)\in F^+, \qquad w'(0)\in F^-.$ Both vectors are nonzero and orthogonal, so both $F^+$ and $F^-$ are
nontrivial. The profile plane $\Pi = \operatorname{span}\{w(0),w'(0)\}$ therefore removes one dimension from each parity sector. The admissible
normal space decomposes as $(F^+\cap\Pi^\perp) \oplus (F^-\cap\Pi^\perp),$ with dimensions
\[
\dim F^+-1
\qquad\text{and}\qquad
\dim F^--1.
\]

In every constant normal direction, the scalar Jacobi equation is
\begin{equation*}
\frac1{m_i+m_\ell}\phi''
+
\left(
|w|^{-3}
+
2\lambda|w|^{-4}
\right)\phi
=
0.
\end{equation*}
The coordinate functions of the planar profile itself solve the same
equation. Choose orthonormal coordinates in $\Pi$ such that $w(0)=e_1, \qquad w'(0)=v_0 e_2, \quad v_0>0.$ Writing $w(s) = |w(s)| (\cos\vartheta(s),\sin\vartheta(s)),$ the first coordinate $x(s)=|w(s)|\cos\vartheta(s)$ is even and satisfies $x'(0)=0$, whereas $y(s)=|w(s)|\sin\vartheta(s)$ is odd and satisfies $y(0)=0$, $y'(0)>0$.

For the Newtonian finite-ratio profile, conservation of angular
momentum and the zero-energy normalization give $L^2 = 2(m_i+m_\ell)(1+\lambda).$ With $u=\frac1{|w|},$ the Binet equation is $\frac{\mathrm d^2u}{\mathrm d\vartheta^2} + \frac{u}{1+\lambda} = \frac{1}{2(1+\lambda)},$ and the closest-approach initial conditions give $u(\vartheta) = \frac{ 1+\cos(\vartheta/\sqrt{1+\lambda}) }{2}.$ The first zero of $u$ occurs at $\vartheta_\infty = \pi\sqrt{1+\lambda}.$ The angle increases from $0$ to this limiting value.

On the half-line $s>0$, Sturm oscillation identifies the
Neumann--Dirichlet index with the number of zeros of the even Jacobi
field $x$, and the Dirichlet--Dirichlet index with the number of zeros
of the odd Jacobi field $y$. The zeros of $x$ correspond to
\[
\vartheta
=
\left(j+\frac12\right)\pi,
\qquad
j\in\mathbb Z_{\ge0},
\]
while the positive zeros of $y$ correspond to $\vartheta=j\pi, \qquad j\in\mathbb Z_{\ge1}.$ Only zeros strictly before $\vartheta_\infty$ are finite conjugate
points. This gives exactly
\eqref{eq:even-count}--\eqref{eq:odd-count}. Even and odd reflection
identify the two half-line problems with the corresponding parity
subspaces of the full profile.

Tensoring the scalar negative spaces with
$F^\pm\cap\Pi^\perp$ gives
\eqref{eq:binary-parity-cost}. The corresponding physical variations
have exactly the required reflection parity, and the two-scale
argument adds them to the other admissible negative spaces.
\end{proof}

In dimension three, time parity can change the collision cost even when
there is one unrestricted normal direction. At $\lambda=0$, if that
normal direction belongs to $F^+$ it contributes one negative
direction; if it belongs to $F^-$, the odd count vanishes and this
particular profile cost is zero.

The centring hypothesis in \Cref{prop:binary-parity} holds automatically
whenever the time reflection fixes the isolated binary cluster $\cC=\{i,\ell\}$
itself. Indeed, writing $h_j=q_{i,j}-q_{\ell,j}$ and $M=m_i+m_\ell$, the
uniform relative-energy bound along the regularized approximants
\cite[eqs.~(47)--(49) and~(54)--(55)]{Yu19} makes the inverse-square regularization terms
cancel identically upon differentiating $\tfrac12|h_j|^2$, giving
\[
 \frac12(|h_j|^2)''=\frac{M}{|h_j|}+O(1)>0
\]
on a small neighbourhood of $T$ for all sufficiently large $j$. Because
$|h_j|^2$ is symmetric about $T$ and locally strictly convex, $T$ is the
unique closest-approach time. By contrast, if a reflection fixes the collision time $T$ and exchanges
two distinct binary clusters, these events lie in one group orbit; when
neither individual event has a reflecting stabilizer, neither
\Cref{thm:equiv-binary-budget} nor \Cref{prop:binary-parity} covers this
case as stated (handling it requires transporting representative profile
tests over the cosets of the event stabilizer $G_{T,\cC}$, verifying
admissibility, and counting one independent family per event orbit). In
the infinite-ratio regime, the direct normal-profile calculation of
Section~\ref{sec:blowup} yields infinitely many normal negative tests of
each parity by extending disjoint half-line tests, so any nonzero
admissible normal parity space forces infinite equivariant profile index.

Combining \Cref{thm:equiv-binary-budget}, \Cref{prop:binary-parity}, and
\Cref{cor:equivariant-level} yields a general equivariant collision-free
criterion, provided one has both a classification of the allowed collision
events and a negative direction surviving in the limit.

\begin{corollary}[A collision-free finite-index criterion]
\label{cor:equiv-minmax}
Suppose $K_G\le k$ and that $\Mor^G(q)\ge r$ has been verified using negative directions away from collisions in the
same equivariant class. For any selected binary event orbits covered by
\Cref{thm:equiv-binary-budget},
\[
\sum_{\mathcal O}
(d_{\cC}^{\rm fix}-2)
\le
k-r.
\]

In particular, suppose $d=3$, $K_G\le1$, and
$\Mor^G(q)\ge1$. Assume that every possible collision is one of the
following:

\begin{enumerate}[label=(\alph*)]
\item a binary event covered by
\Cref{thm:equiv-binary-budget} with
$d_{\cC}^{\rm fix}=3$;

\item a centred-reflection binary covered by
\Cref{prop:binary-parity} that, along a subsequence realizing $K_G$
(after further closest-approach extraction), admits at least one
negative normal profile direction;

\item an isolated collision satisfying \textbf{(AS)}, with a multiple
cluster carrying a stabilizer-invariant supercritical accumulation eigendirection.
\end{enumerate}

Then $q$ is collision-free.
\end{corollary}

\begin{proof}
The first class is excluded by
\eqref{eq:equiv-binary-budget} because the already surviving
equivariant negative direction uses the entire index budget. The second
class is excluded by applying \Cref{prop:binary-parity} and the two-scale
localization argument along the specified subsequence realizing $K_G$
(when the costs of several event orbits are added, all extractions are
made along one common subsequence realizing $K_G$). The third is excluded
by \Cref{cor:equivariant-level}. The collision-pattern hypothesis
exhausts the alternatives.
\end{proof}

For a single centred-reflection binary in \textup{(b)}, the condition
$\dim F^+\ge2$ is a ratio-independent sufficient criterion: it leaves an
even normal direction contributing at least one negative direction
already at $\lambda=0$, remaining positive for every finite $\lambda>0$,
and yielding arbitrarily many even negative tests at $\lambda=+\infty$.

As in the unrestricted case, an index-one equivariant min--max construction
does not automatically guarantee that a negative direction survives on the
collision-free part of the limit; verifying $\Mor^G(q)\ge1$ remains an
additional step for each specific construction.

\subsection{Three explicit symmetry tests for Euler collisions}

\begin{figure}[!htbp]
\centering

\begin{tikzpicture}[>=Stealth]
 \begin{scope}[shift={(0,0)}]
  \node at (0,1.7){isosceles variations};
  \draw[dashed] (0,-1.3)--(0,1.2);
  \draw (-1.6,0)--(1.6,0);
  \foreach \x in {-1.6,0,1.6}{\fill (\x,0) circle (2pt);}
  \draw[->,thick] (-1.6,0)--(-1.6,.8);\draw[->,thick] (1.6,0)--(1.6,.8);
  \draw[->,thick] (0,0)--(0,-1.05);
  \node[align=center,text width=5cm] at (0,-1.65){bending mode retained};
 \end{scope}
 \begin{scope}[shift={(6.2,0)}]
  \node at (0,1.7){collinear variations};
  \draw (-1.9,0)--(1.9,0);
  \foreach \x in {-1.4,0,1.4}{\fill (\x,0) circle (2pt);}
  \draw[->,thick] (-1.4,.25)--(-.8,.25);\draw[->,thick] (1.4,.25)--(.8,.25);
  \node[align=center,text width=5cm] at (0,-1.65){bending mode removed};
 \end{scope}
\end{tikzpicture}
\caption{Two symmetry restrictions at an Euler configuration: reflection across the perpendicular bisector combined with exchange of the outer labels retains the transverse bending direction (left), whereas restriction to the Euler line removes it (right).}
\label{fig:euler-symmetries}
\end{figure}
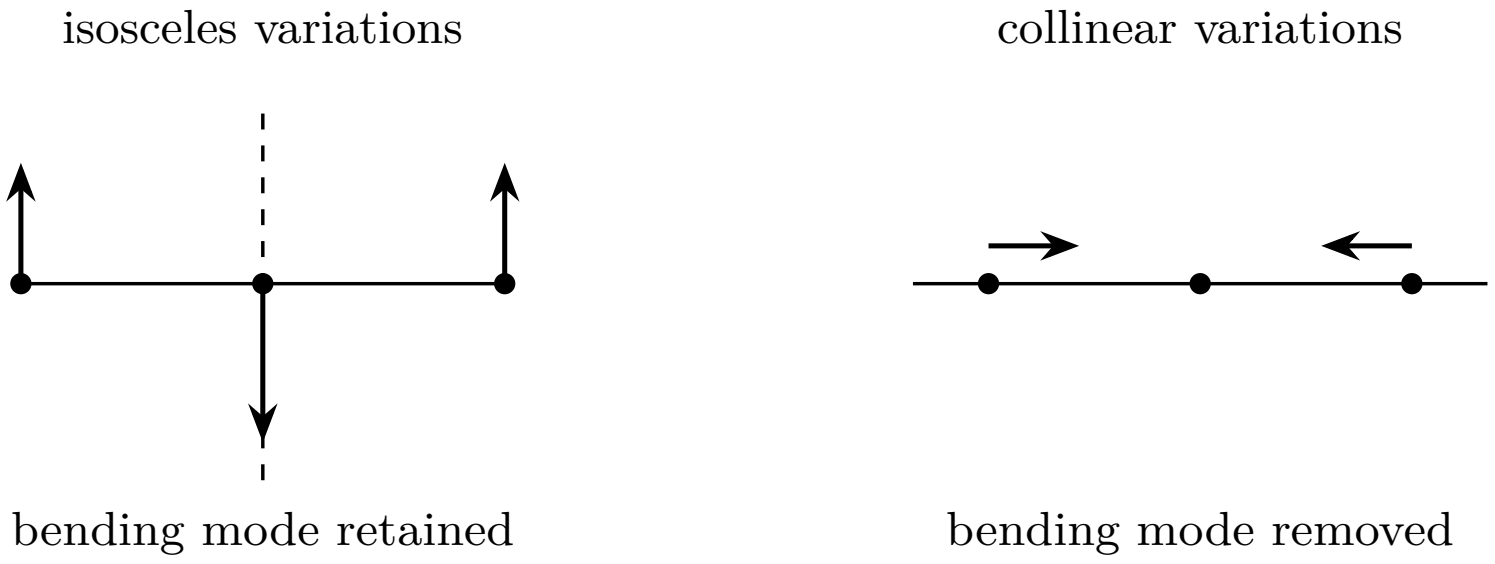

\begin{figure}[tb]
\centering
\begin{tikzpicture}[>=Stealth,x=.9cm,y=.75cm]
\draw[dashed] (1.8,0) ellipse (1.55 and .75);
\draw[dashed] (8.2,0) ellipse (1.55 and .75);
\foreach \x in {.8,1.8,2.8,7.2,8.2,9.2}{
\fill(\x,0)circle(2pt);
}
\draw[<->,thick] (3.6,.2)--(6.4,.2)
node[midway,above] {cluster exchange};
\node at (1.8,-1.2) {$u$};
\node at (8.2,-1.2) {$\mathscr R u$};
\node at (5,-2) {one invariant amplitude on the cluster orbit};
\end{tikzpicture}
\caption{Simultaneous clusters related by symmetry. Normalized
replication identifies the invariant internal cluster form with the
representative cluster form (while inter-cluster interaction enters only
through the bounded external Hessian). Without the symmetry restriction
the two cluster amplitudes are independent.}
\label{fig:equivariant-clusters}
\end{figure}
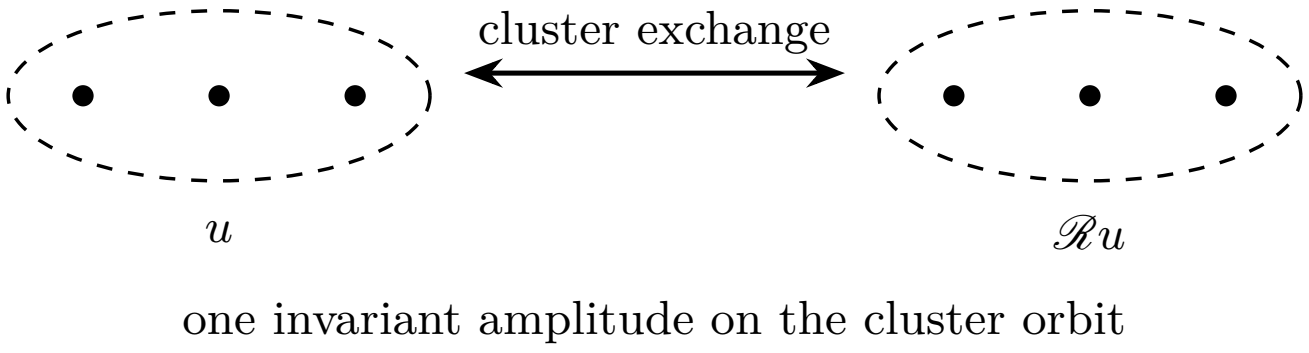

The following Euler examples (Figures~\ref{fig:euler-symmetries}
and~\ref{fig:equivariant-clusters}) show how symmetry can retain a
supercritical eigendirection, remove it, or identify several copies. The
isosceles symmetry retains the bending direction.

\begin{corollary}[Isosceles equivariant Euler exclusion]
\label{cor:isosceles-equivariant}
Consider a planar Euler cluster with masses $(m,\nu m,m)$ whose Euler
line is the horizontal axis. Suppose the spatial-label stabilizer is
generated by reflection in the vertical axis combined with interchange
of the two outer labels, with no further restriction on the internal
variations.

If the cluster approaches this Euler configuration and $0<\nu<\frac{55}{4},$ then the equivariant compact-support index is infinite. The same
conclusion holds if this Euler configuration is merely an accumulation
point under \textbf{(AS)}.
\end{corollary}

\begin{proof}
Let $v_-=(1,0,-1), \qquad v_+=\left(1,-\frac2\nu,1\right)$ as in \Cref{prop:mass-family}. Let $e_1$ be horizontal and $e_2$
vertical. Under the combined reflection and label exchange, the fixed
internal space is $W_{\cC} = \operatorname{span} \{v_-e_1,\ v_+e_2\}.$ Indeed, the vertical reflection changes the sign of $e_1$ and fixes
$e_2$, while the outer-label exchange changes the sign of $v_-$ and
fixes $v_+$.

The retained Bessel coefficients are therefore
\[
\frac49
\qquad\text{and}\qquad
-\frac{2(\nu+2)}{9(\nu+1/4)}.
\]
The second lies below $-1/4$ exactly when
$0<\nu<55/4$. Apply \Cref{thm:equivariant} in the fixed-limit case and
\Cref{cor:equivariant-level} in the critical-level case.
\end{proof}

\begin{example}[A symmetry that removes the obstruction]
\label{ex:collinear-symmetry}
For the same Euler triple, reflection in the horizontal line with no
label permutation forces admissible internal variations to be
longitudinal. The retained Bessel coefficients are $\frac49, \qquad \frac{4(\nu+2)}{9(\nu+1/4)},$ both positive. Hence the equivariant second variation is coercive
sufficiently close to the collision, even though the unrestricted index
is infinite for $\nu<55/4$. The exact collinear homothetic collision
realizes this distinction. Thus unrestricted infinite index does not
imply equivariant infinite index.
\end{example}

\begin{example}[Two simultaneous symmetry-related triples]
\label{ex:paired-triples}
Suppose an order-two spatial-label symmetry exchanges two separated
congruent equal-mass Euler clusters and imposes no stabilizer restriction
inside one representative cluster. Assume the remaining variables are
strictly subcritical.

Without the symmetry restriction the logarithmic density is
$\frac{2(d-1)}{\pi}\sqrt{\frac{17}{60}}$, whereas in the invariant class it
drops to $\frac{d-1}{\pi}\sqrt{\frac{17}{60}}$ because the invariant pair is
represented by $\frac1{\sqrt2}(u,\mathscr Ru)$ and therefore carries only one
independent amplitude. Both indices remain infinite conditionally on the
specified collision pattern.
\end{example}

\subsection{What the rotating-circle property does and does not supply}

Ferrario--Terracini's rotating-circle hypothesis provides admissible
\emph{nonlinear} deformations that open a collision and lower the action
of a putative equivariant minimizer
\cite[Theorems~10.3, 10.7 and 10.10]{FT04}. The index arguments above
address a different question: every certified negative dimension,
whether it survives away from collisions or concentrates at closest
approach, consumes part of the finite Morse-index budget supplied by a
variational construction.

A rotating circle does not automatically produce a negative eigenspace
of the punctured second variation. The binary Bessel spectrum
\eqref{eq:binary-spectrum} is strictly subcritical. Moreover, for the
unperturbed planar Kepler closest-approach profile, the compact-support
profile index is zero; see the discussion cited in
\cite[Remark~4.1]{Yu19}. Thus an action-lowering nonlinear deformation
at a singular path need not be visible as a negative quadratic
direction.

This distinction can also be seen directly. In mass-normalized binary
coordinates with potential $\gamma/|z|$, consider on $(-1,1)$ the
collision arc
\[
z_0(t)
=
c|t|^{2/3}e_1,
\qquad
c^3=\frac{9\gamma}{2}.
\]
For variations supported away from $t=0$, the transverse coefficient of
the second variation is $-\frac{2}{9t^2},$ while the radial coefficient is $4/(9t^2)$. Applying Hardy's inequality
on each side of the collision gives
$Q[\xi] \ge \frac19 \int_{-1}^{1} |\xi'(t)|^2\,\dd t.$
Hence the punctured compact-support index is zero.

On the other hand, let $\chi\in C_c^\infty(-1,1)$ satisfy $\chi=1$ near $0$, and define $z_\eta = z_0+\eta\chi e_2.$ The kinetic cross term vanishes because $z_0'$ is parallel to $e_1$
and the perturbation is parallel to $e_2$. Thus the kinetic increase is
$O(\eta^2)$. The potential difference is nonpositive everywhere. On
the region
\[
|t|\le
\left(\frac{\eta}{c}\right)^{3/2},
\]
one has $|z_0(t)|\le\eta$ and therefore
$\frac{\gamma}
{\sqrt{|z_0|^2+\eta^2}}
-
\frac{\gamma}{|z_0|}
\le
-\frac{
\gamma(1-1/\sqrt2)
}{
c|t|^{2/3}
}.$
Integrating over this region gives
\begin{equation*}
\mathcal A(z_\eta)-\mathcal A(z_0)
\le
-c_0\eta^{1/2}
+
C\eta^2
<0
\end{equation*}
for $\eta>0$ sufficiently small, with for instance
$c_0 = 6\gamma \left(1-\frac1{\sqrt2}\right) c^{-3/2}>0.$
Moreover $\|z_\eta-z_0\|_{H^1}=O(\eta).$ Thus an arbitrarily small $H^1$ perturbation opens the collision and
lowers the action even though the punctured Hessian has no negative
direction.

This is compatible with the nonlinear deformation mechanism of
Ferrario--Terracini and shows why their rotating-circle criterion and
the present Morse-index obstruction are complementary. Extending
rotating-circle collision avoidance to general higher-index critical
points would require additional information: for example, positive
admissible indices of the inner profiles, negative directions known to
survive away from collisions, or a different invariant capable of
detecting genuinely nonlinear action-lowering deformations at a
singular path. No positive planar binary index cost is inferred here
from the rotating-circle property alone.
\section{A uniform bound on contraction near an Euler triple}
\label{sec:euler-radius}

This section is self-contained and proves \Cref{thm:main-euler} in
quantitative form (\Cref{thm:euler-radius}), realizing the finite-window
transverse-bending mechanism of \Cref{cor:window-certificate} uniformly across
both the Newtonian and inverse-square regularization scales.

Consider four unit masses in $\R^3$ with centre of mass zero and fixed period
$T$. Write $r_{ik}=|q_i-q_k|$. For $0\leq\epsilon\leq\epsilon_0$ let
\[
 \mathcal A_\epsilon(q)=\int_0^T\left\{\frac12\sum_{i=1}^4|\dot q_i|^2+
              \sum_{i<k}(r_{ik}^{-1}+\epsilon r_{ik}^{-2})\right\}\dd t .
\]
We consider collision-free critical points with $\mathcal A_\epsilon(q)\leq E$
and Morse index at most three on the full periodic centre-of-mass space.
Moulahi's construction \cite[Theorem~1.1 and Section~2.2]{Moulahi01}, based
on the degree class of Majer and Terracini \cite{MajerTerracini93},
supplies such a family for small positive $\epsilon$, with a uniform
action bound.

The index bound comes from the dimension of the minimax parameter space: for
$N$ bodies in $\R^k$, Moulahi \cite[Section~2.1]{Moulahi01} uses families
parametrized by $(S^{k-2})^{N-1}$, yielding critical points of periodic Morse
index at most $(N-1)(k-2)$. For $N=4$ and $k=3$, the parameter space is
$(S^1)^3$ and the bound is $3$. We use this bound directly on each regular
orbit to control how far a triple can contract while visiting an Euler
neighbourhood.

For the labelled triple $\mathcal C=\{1,2,3\}$ put
$c=(q_1+q_2+q_3)/3$, $y_i=q_i-c$, $r=|y|$, and $\theta=y/r$, where
$|y|^2=\sum_{i=1}^3|y_i|^2$, and fix an orthonormal frame $e_1,e_2,e_3$ with
unit Euler configuration $a=(-e_1,0,e_1)/\sqrt2$ held fixed throughout each
interval. Here $r$ measures the size of the triple about its barycentre,
while $\theta$ records its normalized configuration including orientation.
\Cref{thm:euler-radius} shows that while the triple remains small, stays near
$a$, and stays at distance at least $d_*$ from the fourth body, it can cross
only a uniformly bounded range of radial scales; in particular, if its entry
radius is bounded away from zero, its radius stays bounded away from zero
throughout the visit, uniformly in $\epsilon\in[0,\epsilon_0]$.

The duration of a visit $J=[t_1,t_2]$ is measured in the adapted two-scale clock
\[
 \dd\tau=\frac{\sqrt{r+\epsilon}}{r^2}\dd t,
 \qquad L_J=\tau(t_2)-\tau(t_1),
\]
which reduces to $\int_J r^{-3/2}\dd t$ when $\epsilon=0$ and runs faster as
$r$ decreases. On the two-dimensional transverse bending plane of an Euler
triple in $\R^3$, this clock makes the transformed matrix potential uniformly
bounded above by $-\kappa^2 I_2$ across both force scales, so a visit with
$L_J>2\pi/\kappa$ produces four negative periodic variations and contradicts
the index bound of three. Combining this clock bound with an energy bound $V$
on $|\mathrm d(\log r)/\mathrm d\tau|$ controls the logarithmic radial range
by $V L_J$, permitting radial turning points.

\begin{theorem}[Radius ratio during a near-Euler visit]
\label{thm:euler-radius}
Given $T,E,d_*,\epsilon_0>0$, there are constants $R,\kappa,V>0$
depending only on these data with the following property.
Let $q$ be a collision-free $T$-periodic critical point of
$\mathcal A_\epsilon$, with $0\leq\epsilon\leq\epsilon_0$,
$\mathcal A_\epsilon(q)\leq E$, and Morse index at most three on
the full periodic centre-of-mass space.
Let $J=[t_1,t_2]$ be embedded in one period, with $t_2-t_1<T$.
Suppose that throughout $J$
\[
 |\theta-a|\leq10^{-3},\qquad r\leq R,\qquad
 \min_{i\in\mathcal C}|q_i-q_4|\geq d_* .
\]
Then
\begin{equation}\label{eq:euler-radius-result}
 L_J:=\int_J\frac{\sqrt{r+\epsilon}}{r^2}\dd t\leq\frac{2\pi}{\kappa},
 \qquad
 \frac{\max_J r}{\min_J r}\leq \exp(2\pi V/\kappa).
\end{equation}
Two disjoint intervals on the same time circle satisfying the hypotheses
cannot both have $L_J>\pi/\kappa$. Their fixed Euler frames may differ.
\end{theorem}

\begin{proof}[Proof of \Cref{thm:euler-radius} and \Cref{thm:main-euler}]
\emph{Cluster energy and the exterior force.}
Write $U(\theta)=\sum_{i<k\leq3}|\theta_i-\theta_k|^{-1}$ and
$U_2(\theta)=\sum_{i<k\leq3}|\theta_i-\theta_k|^{-2}$.
The internal energy of the triple admits the uniform upper bound
\[
 h=\tfrac12|\dot y|^2-\frac{U(\theta)}r-\frac{\epsilon U_2(\theta)}{r^2}
 \leq H,\qquad H=\frac ET+\frac3{d_*}+\frac{3\epsilon_0}{d_*^2}.
\]
Indeed, the absolute value of the conserved total energy is bounded by
the mean action density $E/T$; subtracting the nonnegative kinetic energy
of the triple barycentre and the fourth body, and adding back their
interaction potential, gives $h\le H$.

Let $F_{\rm ext}$ denote the vector of forces exerted on the triple by
body $4$, projected onto the internal centre-of-mass space, so that
$\ddot y=\nabla U(y)+\epsilon\nabla U_2(y)+F_{\rm ext}$.
Put $F_r=\ip{\theta}{F_{\rm ext}}$ and
$C_*=16/d_*^3+96\epsilon_0/d_*^4$. When $r\leq d_*/4$, every segment
from $c$ to $q_i$ stays at distance at least $d_*/2$ from $q_4$.
Subtracting the common force at $c$ before projecting, and using the
pair Hessian bounds $2/|z|^3$ and $6/|z|^4$ for the Newtonian and
inverse-square potentials respectively, the mean-value theorem gives
$|F_r|\leq|F_{\rm ext}|\leq C_* r$. By the same bounds, the exterior
Hessian $H_{\rm ext}$ restricted to internal unit variations with zero
fourth component has form norm at most $C_*$.

\smallskip\noindent\emph{A clock valid at both force scales.}
Introduce the rescaled time $\tau$ by
\[
 \dd t=b\,\dd\tau,\qquad b=\frac{r^2}{\sqrt{r+\epsilon}},\qquad
 X=\frac r{r+\epsilon},\qquad v=(\log r)',\qquad
 \alpha=1-X/4 ,
\]
where primes denote $\tau$-derivatives.
Because $b^2=r^3X$, the Newtonian and inverse-square Hessian weights
become $X$ and $1-X$, respectively. Writing $y=r\theta$ with
$|\theta|=1$ gives the radial equation
$\ddot r=r|\dot\theta|^2-U/r^2-2\epsilon U_2/r^3+F_r$.
Multiplying this identity by $b^2/r$ and using $b'/b=2\alpha v$ yields
the first relation below, while multiplying the energy identity by
$2rX$ yields the second:
\begin{align}
 v'&=(1-X/2)v^2+|\theta'|^2-XU-2(1-X)U_2+r^2X F_r ,
 \label{eq:euler-radius-radial}\\
 v^2+|\theta'|^2&=2\big[XU+(1-X)U_2+hrX\big],
 \label{eq:euler-radius-energy}
\end{align}
where $U$ and $U_2$ are evaluated at $\theta$ and $X'=X(1-X)v$.

\smallskip\noindent\emph{Uniform negativity on the bending plane.}
Let $P:\R^2\to\cX$ have columns $(e_j,-2e_j,e_j,0)/\sqrt6$ for $j=2,3$,
and pull back the physical second variation via $w(t)=\sqrt b\,Pu(\tau)$
for $u\in H^1_0((\tau_1,\tau_2);\R^2)$, keeping the clock fixed along
the chosen orbit. The kinetic term becomes
$\int |u'+\alpha v u|^2\dd\tau$, and integration by parts yields
\[
 Q_\epsilon[w]=\int (|u'|^2+\ip{u}{K u})\dd\tau,\qquad
 K=b^2 P^T D^2(U_{\rm tot}+\epsilon U_{2,\rm tot})(q)P
       +\big[(\alpha v)^2-(\alpha v)'\big]I_2 ,
\]
where the total potentials sum over all six pairs. Setting
$C_X=X(8-5X)/16$, $A_1=1+3X/4-5X^2/8$, and $A_2=2+X/2-5X^2/8$, we
evaluate the scalar bracket using \eqref{eq:euler-radius-radial} and
$\alpha'=-X(1-X)v/4$; the resulting coefficient of $v^2$ is $C_X$, and
eliminating $v^2$ via \eqref{eq:euler-radius-energy} gives
\begin{align*}
 K={}&X\big[P^TD^2U(\theta)P+A_1 U I_2\big]
 +(1-X)\big[P^TD^2U_2(\theta)P+A_2 U_2 I_2\big]+b^2P^TH_{\rm ext}P\\
 &+\big[2C_X hrX-(C_X+\alpha)|\theta'|^2-\alpha r^2X F_r\big]I_2 ,
\end{align*}
with $P$ restricted to the first three bodies in the internal Hessians.
For $0\leq X\leq1$ one has $A_1\leq49/40$, $A_2\leq21/10$,
$0\leq C_X\leq1/5$, and $3/4\leq\alpha\leq1$. In particular, since
$|\theta'|^2$ enters with a nonpositive coefficient, an upper bound on
$K$ requires no control of the shape speed.

To make the negative margin uniform in $X$ explicit, evaluate the two
blocks at the Euler configuration $a$, where the adjacent distances are
$1/\sqrt2$, the outer distance is $\sqrt2$, $U=5\sqrt2/2$, and
$U_2=9/2$. The outer pair experiences zero bending displacement, while
for each adjacent pair the displacement of $Pu$ has squared norm
$3|u|^2/2$ and is transverse to the separation vector. Since the
transverse pair coefficients are $-|z|^{-3}$ and $-2|z|^{-4}$, we obtain
$P^TD^2U(a)P=-6\sqrt2 I_2$ and $P^TD^2U_2(a)P=-24 I_2$. Adding
$(49/40)U I_2$ and $(21/10)U_2 I_2$, respectively, shows that the two
blocks at $a$ equal $-g I_2$ and $-(291/20)I_2$, where
$g=47\sqrt2/16$.

Now set $\zeta=10^{-3}$. Along the segment from $a$ to $\theta$ each
pair distance changes by at most $\sqrt2\zeta$ and thus stays above
$1/2$. Using the third-derivative bounds $24/|z|^4$ and $72/|z|^5$ for
the two pair potentials together with
$\sum_{i<k\leq3}|(Pu)_i-(Pu)_k|^2=3|u|^2$, we bound the variations of
the two compressed Hessians by $1152\sqrt2\zeta$ and $6912\sqrt2\zeta$,
while the first-derivative bounds limit the variations of $U$ and $U_2$
to $12\sqrt2\zeta$ and $48\sqrt2\zeta$. Hence $U<4$, $U_2<5$, and
because
\[
 (1152+147/10)\sqrt2\,\zeta<g/2,\qquad
 (6912+504/5)\sqrt2\,\zeta<291/20-g/2 ,
\]
each of the two bracketed blocks in $K$ is bounded above by $-g I_2/2$,
and so is their convex combination with weights $X$ and $1-X$. Choose
\[
 R=\min\left\{\frac{d_*}{4},\frac{5g}{16H},
                  \left(\frac{g}{16C_*}\right)^{1/3}\right\},
 \qquad \kappa=\frac{\sqrt g}{2},\qquad V=\sqrt{10+2HR}.
\]
The two exterior terms together contribute at most $2C_* R^3\leq g/8$,
and the positive energy term contributes at most $2HR/5\leq g/8$,
yielding $K\leq-\kappa^2 I_2$ throughout $J$, while
\eqref{eq:euler-radius-energy} simultaneously gives $|v|\leq V$.

\smallskip\noindent\emph{From the index bound to a bound on contraction.}
For every positive integer $n$ with $n\pi/L_J<\kappa$, the $n$th
Dirichlet sine mode supplies two linearly independent negative
directions, since $K\leq-\kappa^2 I_2$ bounds the quadratic form on
their span from above by the constant-coefficient Dirichlet form, and
zero extension around the time circle produces admissible periodic
variations. If $L_J>2\pi/\kappa$, the first two modes would produce four
negative directions, contradicting the periodic index bound of three.
Integrating $|v|\le V$ over any $t,t'\in J$ therefore gives
\[
 |\log r(t)-\log r(t')|\leq V L_J\leq 2\pi V/\kappa .
\]
Evaluating at the points of maximum and minimum radius proves
\eqref{eq:euler-radius-result} without any monotonicity assumption, and
setting $C=\exp(2\pi V/\kappa)$ yields \Cref{thm:main-euler}.
Finally, if two disjoint visits on the time circle both satisfied
$L_J>\pi/\kappa$, the first mode on each interval would provide two
negative directions supported on disjoint arcs, again yielding Morse
index at least four.
\end{proof}

In particular, if $r(t_1)=R$, then $r(t)\geq R\exp(-2\pi V/\kappa)$
for as long as the stated conditions persist on $J$. The estimate allows
radial turning points and all values of $\epsilon/r$.

\appendix

\section{Examples and explicit configurations}

\label{sec:examples}

We now compute the cluster matrices for several classical central
configurations. All computations are performed in internal
centre-of-mass coordinates and keep the mass normalization explicit.
They serve three purposes: they check the constants in the abstract
reduction, provide concrete partial-collision obstructions, and
illustrate the distinction between the compact-support index of a
limiting collision arc and the approximation index of a regularizing
sequence.

\subsection{Binary clusters and a finite-action zero-index collision arc}

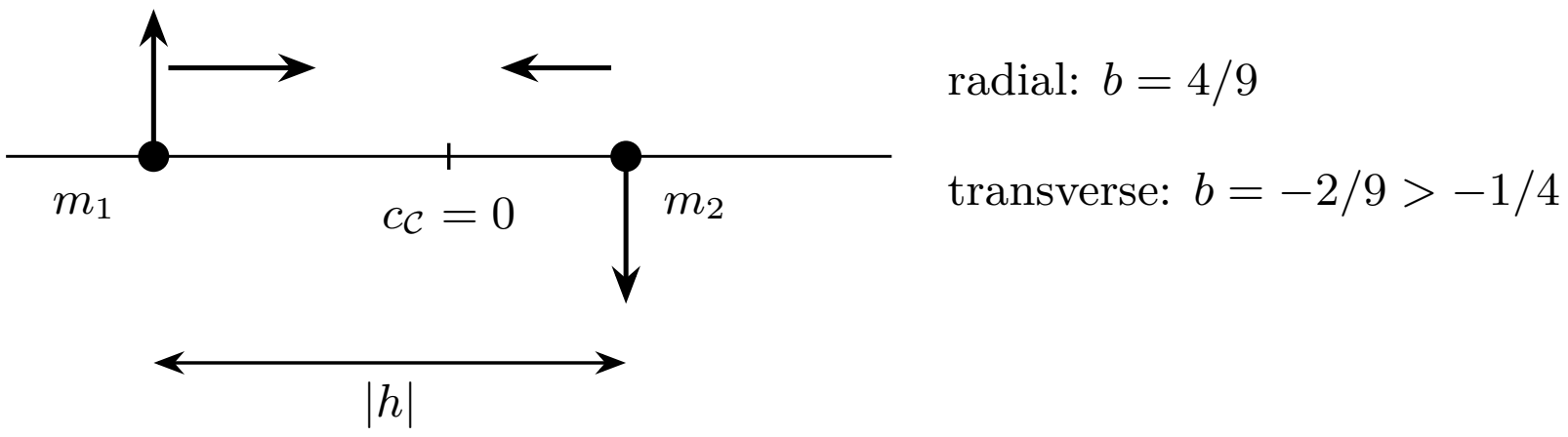
\begin{figure}[!htbp]
\centering

\begin{tikzpicture}[>=Stealth]
 \draw[thin] (-3,0)--(3,0);
 \fill (-2,0) circle (3pt) node[below left=5pt]{$m_1$};
 \fill (1.2,0) circle (3pt) node[below right=5pt]{$m_2$};
 \draw (0,-.09)--(0,.09) node[below=7pt]{$c_{\cC}=0$};
 \draw[->,thick] (-1.9,.60)--(-.9,.60);
 \draw[->,thick] (1.1,.60)--(.35,.60);
 \draw[->,thick] (-2,0)--(-2,1.0);
 \draw[->,thick] (1.2,0)--(1.2,-1.0);
 \node[anchor=west] at (3.25,.5){radial: $b=4/9$};
 \node[anchor=west] at (3.25,-.25){transverse: $b=-2/9>-1/4$};
 \draw[<->] (-2,-1.4)--(1.2,-1.4) node[midway,below]{$|h|$};
\end{tikzpicture}
\caption{Binary internal coordinates, where radial and transverse variations satisfy $m_1\xi_1+m_2\xi_2=0$ and all Bessel coefficients ($4/9$ and $-2/9$) lie strictly above the Hardy threshold.}
\label{fig:binary}
\end{figure}

Let a binary cluster consist of masses $m_1,m_2>0$, and let $h=q_1-q_2\in\R^d$ be the relative displacement (Figure~\ref{fig:binary}). The centre-of-mass condition gives $q_1=\frac{m_2}{m_1+m_2}h, \qquad q_2=-\frac{m_1}{m_1+m_2}h.$ Introduce the reduced mass
$\mu=\frac{m_1m_2}{m_1+m_2}.$
Then $\frac12\left(m_1|q_1'|^2+m_2|q_2'|^2\right) = \frac{\mu}{2}|h'|^2,$ whereas the internal potential is
$U_{\rm bin}(h)=\frac{m_1m_2}{|h|}.$

It is convenient to pass to the mass-orthonormal relative coordinate $z=\sqrt{\mu}\,h.$ In this coordinate the kinetic energy is $\frac12|z'|^2$ and $U_{\rm bin}(z) = \frac{m_1m_2\sqrt{\mu}}{|z|}.$ If $a$ is mass normalized, then $\mu|h_a|^2=1, \qquad |z_a|=1,$ and hence
$U_0:=U_{\rm bin}(a)=m_1m_2\sqrt{\mu}.$

For $F(z)=|z|^{-1}$ one has
$D^2F(z)
=
\frac{3zz^T}{|z|^5}
-
\frac{I}{|z|^3}.$
At $|z|=1$ its radial eigenvalue is $2$ and every transverse
eigenvalue is $-1$. Therefore the mass-normalized Hessian of the
binary potential has eigenvalues
\[
2U_0
\quad\text{in the radial direction},
\qquad
-U_0
\quad\text{with multiplicity }d-1.
\]
Multiplying by the Newtonian Bessel factor $2/(9U_0)$ gives
\begin{equation}\label{eq:binary-spectrum}
\spec(B_{\rm bin})
=
\left\{
\frac49,
\underbrace{-\frac29,\ldots,-\frac29}_{d-1}
\right\}.
\end{equation}
In particular, $-\frac29+\frac14=\frac1{36}>0,$ so every binary cluster is strictly subcritical.

\begin{example}[An exact zero-index collision arc]
\label{ex:binary-zero}
Let $a$ be a normalized binary central configuration and put
\[
q(t)=r(t)a,
\qquad
r(t)=\left(\frac92U_0\right)^{1/3}(T-t)^{2/3},
\qquad
0\le t<T.
\]
Differentiation gives $r''=-U_0/r^2$ and
$\tfrac12(r')^2=U_0/r$. Thus the central-configuration equation makes
$q=ra$ an exact zero-energy Newtonian solution. Both action densities
are $O((T-t)^{-2/3})$, so the action is finite.

Since $r^3=\frac92U_0(T-t)^2,$ the second variation in mass-orthonormal coordinates is exactly
\[
Q[\xi]
=
\int_0^T
\left(
|\xi'|^2
+
\frac{\langle B_{\rm bin}\xi,\xi\rangle}{(T-t)^2}
\right)\dd t.
\]
For a transverse scalar component Hardy's inequality gives
\[
\int_0^T
\left(
|u'|^2-\frac{2}{9(T-t)^2}|u|^2
\right)\dd t
\ge
\frac19\int_0^T|u'|^2\,\dd t,
\]
while the radial coefficient $4/9$ is positive. Hence $Q[\xi]>0$ for
every nonzero compactly supported variation. In particular, $\Mor(q)=0$ although $q(T)$ is a collision.
\end{example}

This example concerns a one-sided endpoint collision and the
compact-support index of the limiting collision arc. It does not
contradict collision-exclusion results for interior minimizers, and it
does not determine the approximation index $m_Y$ of an interior
regularized continuation. Its role is precisely to show that a bare
finite, or even zero, compact-support Morse index does not exclude all
collisions.

\subsection{Homothetic motions and the exact one-sided dichotomy}

For a homothetic collision the normalized shape is constant, and the
strict alternatives of \Cref{thm:dichotomy} are part of a sharper
global result of Ou--Portaluri \cite{OP25}, which also settles the critical
equality case on exact homothetic collapsing branches.

Let $\mathcal E=\{a\in\cX:|a|_M=1\}$ be the mass unit sphere. For a normalized central configuration
$a\in\mathcal E$, set $U_0=U(a)$ and define the constrained mass Hessian
\begin{equation}\label{eq:Ha-homothetic}
H_a
=
\left(
M^{-1}D^2U(a)+U_0I
\right)\big|_{T_a\mathcal E}.
\end{equation}
Let
$\lambda_1(a)=\min\spec(H_a).$

The quoted one-sided theorem uses the additional structure of exact
homothetic motion, including at the critical threshold.

\begin{proposition}[Ou--Portaluri homothetic dichotomy, {\cite[Theorem~1]{OP25}}]
\label{thm:OP-homothetic}
Let $q(t)=r(t)a, \qquad t_0\le t<T,$ be a Newtonian homothetic solution on its collapsing branch:
$r(t)>0$ for $t<T$, $r(t)\to0$ as $t\uparrow T$, and
$\dot r(t_0)\le0$. Then
\[
\begin{cases}
\lambda_1(a)<-\frac18U(a)
&
\Longrightarrow
\Mor(q)=+\infty,
\\[6pt]
\lambda_1(a)\ge-\frac18U(a)
&
\Longrightarrow
\Mor(q)=0.
\end{cases}
\]
Here the Morse index is equivalently the monotone limit of the
Dirichlet Morse indices on compact subintervals
$[t_0,T_j]$, $T_j\uparrow T$.
\end{proposition}

\begin{proof}
We apply the collapsing-branch conclusion of \cite[Theorem~1]{OP25},
noting that since $\ddot r=-U_0/r^2<0$, the condition $\dot r(t_0)\le0$
forces $\dot r(t)<0$ for $t_0<t<T$, which supplies the monotonicity
used in the negative-energy case of that proof. In \cite{OP25} the
eigenvalues $\lambda_j(a)$ are those of the mass Hessian of the
restriction $U|_{\mathcal E}$, namely \eqref{eq:Ha-homothetic}, with
spiral condition $\lambda_1(a)<-\frac18U(a)$ and complementary
non-spiral condition $\lambda_1(a)\ge-\frac18U(a)$.

The one-sided Morse index in \cite{OP25}, defined as the monotone limit
of regular Dirichlet indices as the right endpoint approaches the
collision, coincides with the compact-support index used here because
smooth compactly supported functions are dense in each regular
Dirichlet form domain and every finite compactly supported negative
subspace lies in some compact subinterval $[t_0,T_j]$.

Converting to our Bessel normalization via
\eqref{eq:threshold-conversion-hardy} gives
\[
b+\frac14
=
\frac29
\left(
\frac{\lambda}{U(a)}+\frac18
\right),
\]
so that $\lambda<-\frac18U(a)$ is equivalent to $b<-\frac14$.
Unlike the general critical-coefficient regime of \Cref{prop:critical},
the equality case $\lambda=-\frac18U(a)$ (equivalently $b=-\frac14$)
therefore belongs to the non-spiral alternative and yields Morse index
zero on an exact homothetic collapsing branch.
\end{proof}

\begin{remark}[Comparison with the doubly asymptotic homothetic formula]
\label{rem:HOY-homothetic}
The preceding one-sided result should be distinguished from the
doubly asymptotic homothetic formula of Hu--Ou--Yu
\cite[Theorem~1.2]{HOY21}. For a doubly asymptotic homothetic orbit
generated by a non-spiral central configuration, their formula gives
Morse index zero at nonnegative energy, whereas at negative energy the
index equals the Morse index of the constrained Hessian $H_a$. In the
spiral regime the index is infinite.

For the collapsing branch, the index is zero throughout the
non-spiral regime, independently of the energy. The branch restriction
is essential: an arbitrary segment ending in collision may also include
part of an earlier expansion.

Indeed, on a negative-energy collision--ejection--recollision arc,
let $e$ be a unit tangent eigenvector with $H_ae=\mu e$ and $\mu<0$.
The variation $\xi(t)=r(t)e$ satisfies, on the full arc,
\[
 Q[\xi]=\int\left(\dot r^{\,2}+\frac{\mu-U_0}{r}\right)\dd t
       =\mu\int\frac{\dd t}{r}<0.
\]
Here integration by parts uses $\ddot r=-U_0/r^2$ and
$r\dot r\to0$ at both collision endpoints. Cutting off $\xi$ near
those endpoints preserves negativity: the cutoff errors are
$O(\delta^{1/3})$ by the $2/3$ collision law. Such a test is already
supported in a sufficiently long regular segment ending before the
final collision. Thus the zero-index conclusion cannot be extended
to all expansion--recollapse segments merely because their right
endpoint is a collision.
\end{remark}

Thus \Cref{thm:OP-homothetic} concerns the index of the complete
collapsing branch from a regular initial point, not only a sufficiently small collision
neighbourhood. For a general non-homothetic colliding trajectory,
strict subcriticality controls the second variation sufficiently close
to the collision, but negative directions may still occur on the
regular part of the trajectory.

\subsection{The equal-mass Lagrange equilateral triple}

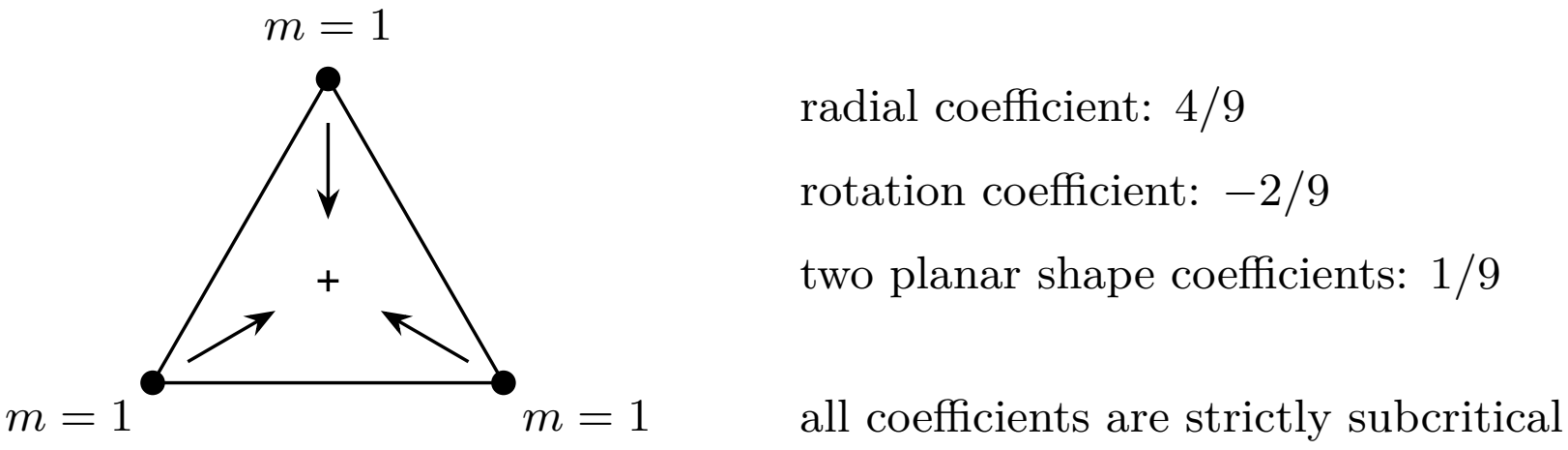
\begin{figure}[!htbp]
\centering

\begin{tikzpicture}[>=Stealth]
 \begin{scope}[scale=1.2]
  \coordinate (A) at (0,1.15);\coordinate (B) at (-1,-.58);\coordinate (C) at (1,-.58);
  \draw (A)--(B)--(C)--cycle;
  \fill (A) circle (2pt) node[above=4pt]{$m=1$};
  \fill (B) circle (2pt) node[below left]{$m=1$};
  \fill (C) circle (2pt) node[below right]{$m=1$};
  \draw[->] (0,.9)--(0,.35);\draw[->] (-.8,-.46)--(-.3,-.17);\draw[->] (.8,-.46)--(.3,-.17);
  \draw (0,-.06)--(0,.06);\draw (-.06,0)--(.06,0);
 \end{scope}
 \node[anchor=west,align=left] at (3.1,.6) {radial coefficient: $4/9$\\[5pt]rotation coefficient: $-2/9$\\[5pt]two planar shape coefficients: $1/9$};
 \node[anchor=west] at (3.1,-.95) {all coefficients are strictly subcritical};
\end{tikzpicture}
\caption{The equal-mass Lagrange equilateral configuration on the mass unit sphere, whose Bessel spectrum $\{4/9,1/9,1/9,-2/9\}$ is strictly subcritical.}
\label{fig:lagrange}
\end{figure}

Take three unit masses in the plane (Figure~\ref{fig:lagrange}) and set
\[
a_1=\left(\frac1{\sqrt3},0\right),
\qquad
a_2=\left(-\frac1{2\sqrt3},\frac12\right),
\qquad
a_3=\left(-\frac1{2\sqrt3},-\frac12\right).
\]
Then
\[
a_1+a_2+a_3=0,
\qquad
\sum_{i=1}^3|a_i|^2=1,
\]
and every mutual distance equals one, so $U(a)=3$.

The Lagrange triangle is strictly subcritical: its rotational modes
have the binary coefficient, and its planar shape coefficients are positive.

\begin{proposition}[Equilateral Bessel spectrum]
\label{prop:equilateral-spectrum}
On the four-dimensional centre-of-mass space of the planar equal-mass
Lagrange configuration,
\[
\spec\left(\frac{D^2U(a)}{U(a)}\right)
=
\left\{-1,\frac12,\frac12,2\right\}.
\]
Consequently,
\begin{equation}\label{eq:equilateral-B-spectrum}
\spec(B_{\rm Lag})
=
\left\{-\frac29,\frac19,\frac19,\frac49\right\}.
\end{equation}
All these coefficients are strictly above $-1/4$. Hence the second
variation is coercive on a sufficiently small collision neighbourhood,
and the corresponding homothetic collapsing branch has Morse index
zero.

If the same equilateral configuration is embedded in $\R^d$, $d\ge2$,
then
\begin{equation}\label{eq:equilateral-spectrum-d}
\spec(B_{\rm Lag}^{(d)})
=
\left\{
\frac49,\frac19,\frac19,
\underbrace{-\frac29,\ldots,-\frac29}_{2d-3}
\right\}.
\end{equation}
Thus it remains strictly subcritical in every spatial dimension.
\end{proposition}

\begin{proof}
For one pair at unit separation, with unit relative direction
$\widehat r$, set $P_{\widehat r}=3\widehat r\,\widehat r^T-I_2.$ The contribution of this pair to the full Hessian is
\[
\begin{pmatrix}
P_{\widehat r}&-P_{\widehat r}\\
-P_{\widehat r}&P_{\widehat r}
\end{pmatrix}.
\]
Summing the three pair Hessians and restricting to the centre-of-mass
subspace leaves four planar internal modes.

By homogeneity and the central-configuration equation, $D^2U(a)a=-2\nabla U(a)=2U(a)a=6a.$ Thus the radial eigenvalue is $6$. If
$J(x,y)=(-y,x)$ denotes the planar complex structure, rotation
invariance gives $D^2U(a)(Ja)=J\nabla U(a)=-3Ja.$ Thus the rotational eigenvalue is $-3$.

The orthogonal complement of $\operatorname{span}\{a,Ja\}$ inside the
planar centre-of-mass space is two dimensional. One may take
\[
p=
\left(
-\frac12,-\frac{\sqrt3}{2};
-\frac12,\frac{\sqrt3}{2};
1,0
\right)
\]
and $q= \left( \frac{\sqrt3}{2},-\frac12; -\frac{\sqrt3}{2},-\frac12; 0,1 \right),$ where semicolons separate the particle components. Direct substitution
in the pair-Hessian formula gives $D^2U(a)p=\frac32p, \qquad D^2U(a)q=\frac32q.$ Hence $\spec(D^2U(a)) = \left\{6,-3,\frac32,\frac32\right\}.$ Dividing by $U(a)=3$ and multiplying by the Bessel factor $2/9$ gives
\eqref{eq:equilateral-B-spectrum}.

For the higher-dimensional statement, regard the triangle as lying in
a fixed two-dimensional plane. In every spatial direction normal to
that plane, the pair-Hessian quadratic form is
$-\sum_{1\le i<j\le3}(\eta_i-\eta_j)^2.$
On the label centre-of-mass space
$\eta_1+\eta_2+\eta_3=0$, the complete-graph Laplacian has eigenvalue
$3$ with multiplicity two. Hence the Hessian eigenvalue in each normal
spatial direction is $-3=-U(a)$, giving Bessel coefficient $-2/9$.
There are $2(d-2)$ such extra modes. Together with the planar
rotational mode, this gives multiplicity $2d-3$ for $-2/9$ and proves
\eqref{eq:equilateral-spectrum-d}.

The local conclusion follows from \Cref{thm:dichotomy}; the complete
collapsing-branch conclusion follows from
\Cref{thm:OP-homothetic}.
\end{proof}

\subsection{The equal-mass Euler triple}

Consider three unit masses on a fixed line with unit direction $e_1$:
\[
a_1=-\rho e_1,
\qquad
a_2=0,
\qquad
a_3=\rho e_1,
\qquad
\rho=\frac1{\sqrt2}.
\]
Then $\sum_i|a_i|^2=1$ and
$U_0 = \frac1\rho+\frac1\rho+\frac1{2\rho} = \frac{5\sqrt2}{2}.$

For any transverse spatial direction $e\perp e_1$, write
$\eta_i=v_i e$. The pair-Hessian formula gives
$D^2U(a)[\eta,\eta] = -\sum_{i<j}w_{ij}(v_i-v_j)^2,$
where
\[
w_{12}=w_{23}=2\sqrt2,
\qquad
w_{13}=\frac{\sqrt2}{4}.
\]
Let
\[
L_w=
\begin{pmatrix}
w_{12}+w_{13}&-w_{12}&-w_{13}\\
-w_{12}&w_{12}+w_{23}&-w_{23}\\
-w_{13}&-w_{23}&w_{13}+w_{23}
\end{pmatrix}.
\]
The translation vector $(1,1,1)$ is removed by the centre-of-mass
constraint. For $v_1=(1,0,-1)$ and $v_2=(1,-2,1)$, one finds $L_wv_1=U_0v_1, \qquad L_wv_2=6\sqrt2\,v_2.$ Thus the transverse Hessian $-L_w$ has eigenvalues
$-U_0$ and $-6\sqrt2$.

In the longitudinal direction the pair-Hessian radial eigenvalue is
twice the transverse magnitude and has the opposite sign, so the
longitudinal block is $2L_w$. Multiplication by $2/(9U_0)$ gives
\begin{equation*}
\spec(B_E)
=
\left\{\frac49,\frac{16}{15}\right\}
\cup
\bigcup_{j=1}^{d-1}
\left\{-\frac29,-\frac{8}{15}\right\},
\end{equation*}
where the union is a multiset union.

\begin{figure}[tb]
\centering
\begin{tikzpicture}[>=Stealth,x=1.25cm,y=.8cm]
\draw[black!70] (-2.6,0)--(2.6,0);
\foreach \x/\lab in {-2/1,0/2,2/3}{
\fill (\x,0) circle(2.5pt);
\node[below left=5pt] at (\x,0){$m_{\lab}=1$};
}
\draw[->,thick] (-2,.08)--(-2,1);
\draw[->,thick] (0,-.08)--(0,-1.7);
\draw[->,thick] (2,.08)--(2,1);
\node[left] at (-2,.65){$+1$};
\node[right] at (0,-1.1){$-2$};
\node[right] at (2,.65){$+1$};
\node at (0,1.65){transverse shape mode $(1,-2,1)$};
\node at (0,-2.3)
{$b=-8/15,\qquad -b-1/4=17/60$};
\end{tikzpicture}
\caption{The supercritical transverse Euler bending variation $(1,-2,1)$, preserving the mass barycentre with Bessel coefficient $b=-8/15<-1/4$.}
\label{fig:Euler}
\end{figure}
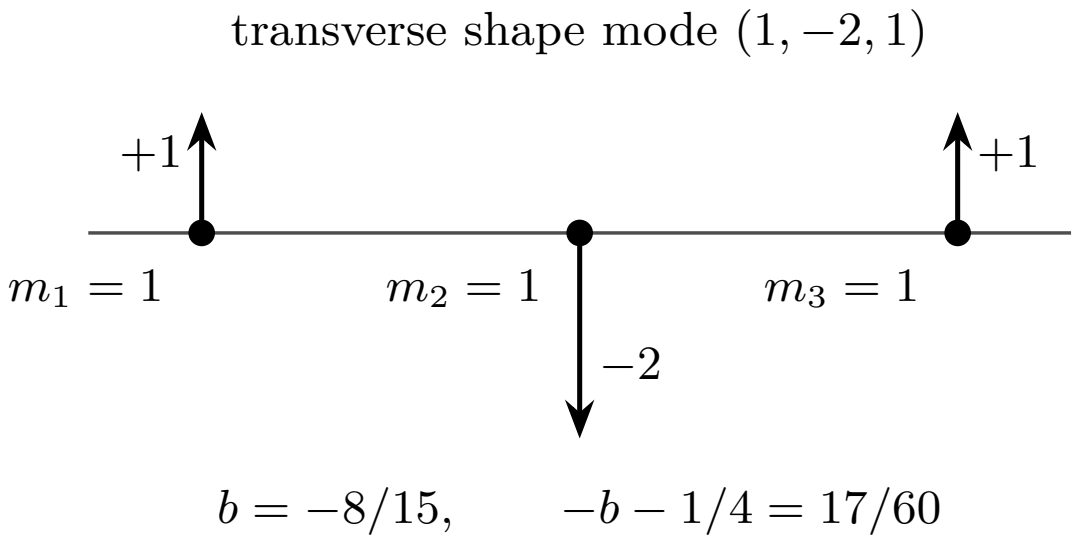

For each transverse spatial direction, the $v_1$ mode is generated by
an infinitesimal rotation and has coefficient $-2/9$. The $v_2$ mode
changes the collinear shape and has coefficient
$-\frac{8}{15}<-\frac14$ (Figure~\ref{fig:Euler}).
Thus this shape mode is supercritical with multiplicity $d-1$.

For a partial Euler triple, the bounded exterior Hessian preserves
the supercritical transverse mode and its logarithmic index density.

\begin{corollary}[Partial Euler exclusion and density]
\label{cor:Euler}
Suppose an isolated collision contains an equal-mass Euler triple whose
normalized internal shape converges to the Euler configuration. Then
the compact-support index is infinite. Consequently such a collision
cannot occur in a limiting trajectory arising under a finite
unrestricted approximation-index bound.

If this is the only supercritical cluster and all cluster Bessel limits
exist, then
\begin{equation}\label{eq:Euler-density}
\mathcal D
=
\frac{d-1}{\pi}\sqrt{\frac{17}{60}}.
\end{equation}
\end{corollary}

\begin{proof}
The eigenvalue $-8/15$ has multiplicity $d-1$, and
$-\left(-\frac{8}{15}\right)-\frac14=\frac{17}{60}$. All remaining
coefficients of the specified Euler cluster lie strictly above $-1/4$.
Therefore \Cref{thm:dichotomy} gives infinite compact-support index. If
it is the only supercritical cluster, every coefficient of every other
cluster is at least $-1/4$ and hence contributes zero to the sum in
\eqref{eq:density}--\eqref{eq:cluster-density-additivity}, so
\Cref{thm:growth} yields \eqref{eq:Euler-density}. The approximation-index
conclusion follows from \Cref{prop:transfer}, or from
\eqref{eq:Yu-comparison} in Yu's regularization framework.
\end{proof}

For $N=3$ this is a total-collision example already covered by the
classical theory. For $N\ge4$ the same computation applies to an Euler
triple collapsing at one collision point while other bodies, or other
clusters, remain separated. In particular it gives an explicit
obstruction for a $3+1$ collision in the four-body problem. The bounded
external interaction changes neither the strict supercritical
character nor the leading logarithmic density.

\subsection{An explicit unequal-mass Euler family}

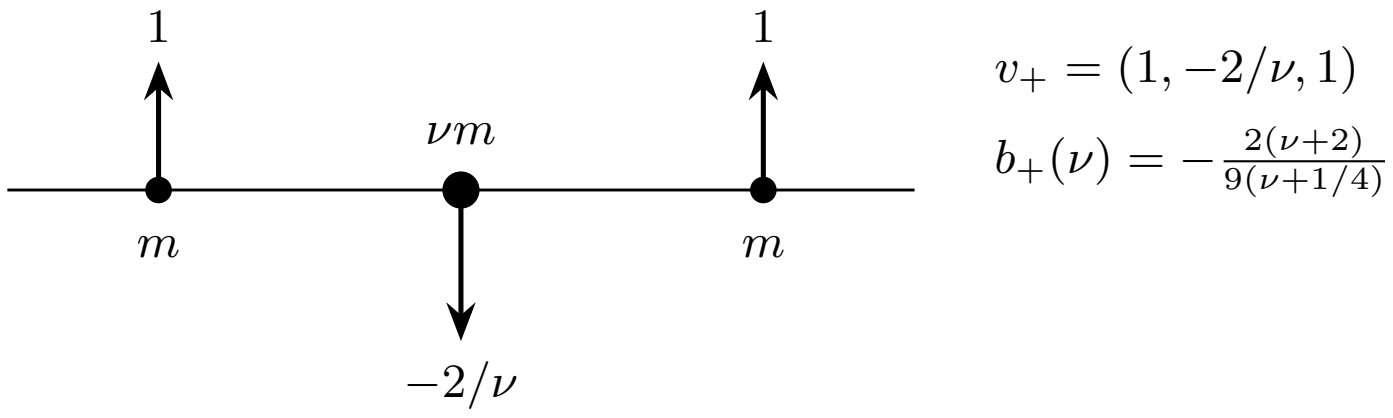
\begin{figure}[!htbp]
\centering

\begin{tikzpicture}[>=Stealth]
 \draw[thin] (-3,0)--(3,0);
 \fill (-2,0) circle (2.5pt) node[below=5pt]{$m$};
 \fill (0,0) circle (3.5pt) node[above=5pt]{$\nu m$};
 \fill (2,0) circle (2.5pt) node[below=5pt]{$m$};
 \draw[->,thick] (-2,0)--(-2,.85);\draw[->,thick] (2,0)--(2,.85);
 \draw[->,thick] (0,0)--(0,-1.0);
 \node[above] at (-2,.85){$1$};\node[above] at (2,.85){$1$};
 \node[below] at (0,-1){$-2/\nu$};
 \node[anchor=west,align=left] at (3.4,.45){$v_+=(1,-2/\nu,1)$\\[5pt]$b_+(\nu)=-\frac{2(\nu+2)}{9(\nu+1/4)}$};
\end{tikzpicture}
\caption{Transverse bending variation $v_+=(1,-2/\nu,1)$ of the symmetric Euler family $(m,\nu m,m)$, which is supercritical precisely for $0<\nu<55/4$.}
\label{fig:unequal-euler}
\end{figure}

Take $m_1=m_3=m>0, \qquad m_2=\nu m, \qquad \nu>0,$ at the collinear positions $a_1=-\rho e_1, \qquad a_2=0, \qquad a_3=\rho e_1.$ The mass normalization gives $2m\rho^2=1$. The potential is
\begin{align*}
U_0
&=
\frac{\nu m^2}{\rho}
+
\frac{\nu m^2}{\rho}
+
\frac{m^2}{2\rho}
\\
&=
\frac{m^2(2\nu+1/2)}{\rho}
=
\frac{m(\nu+1/4)}{\rho^3}.
\end{align*}
{The last identity follows from $\rho^{-2}=2m$.}

The middle body has zero acceleration by symmetry. For the right outer
body,
\[
\nabla_{M,3}U(a)
=
-\frac{\nu m}{\rho^2}e_1
-
\frac{m}{4\rho^2}e_1
=
-\frac{m(\nu+1/4)}{\rho^2}e_1
=
-U_0a_3,
\]
and similarly for the left body. Hence the normalized
central-configuration equation is satisfied.

For a scalar variation in one spatial direction, introduce the pair
weights
\[
w_{12}=w_{23}=\frac{\nu m^2}{\rho^3},
\qquad
w_{13}=\frac{m^2}{8\rho^3}.
\]
Let $L_w$ be the corresponding weighted graph Laplacian and put $M_s=\diag(m,\nu m,m).$ Then $M_s^{-1}L_w$ is selfadjoint for the $M_s$-inner product. The two
internal eigenvectors
\[
v_-=(1,0,-1),
\qquad
v_+=\left(1,-\frac2\nu,1\right)
\]
satisfy the centre-of-mass constraint and are $M_s$-orthogonal. A direct
calculation gives
\begin{equation*}
M_s^{-1}L_wv_-=\ell_-v_-,
\qquad
M_s^{-1}L_wv_+=\ell_+v_+,
\end{equation*}
with
$\ell_-=\frac{m(\nu+1/4)}{\rho^3}=U_0, \qquad \ell_+=\frac{m(\nu+2)}{\rho^3}.$

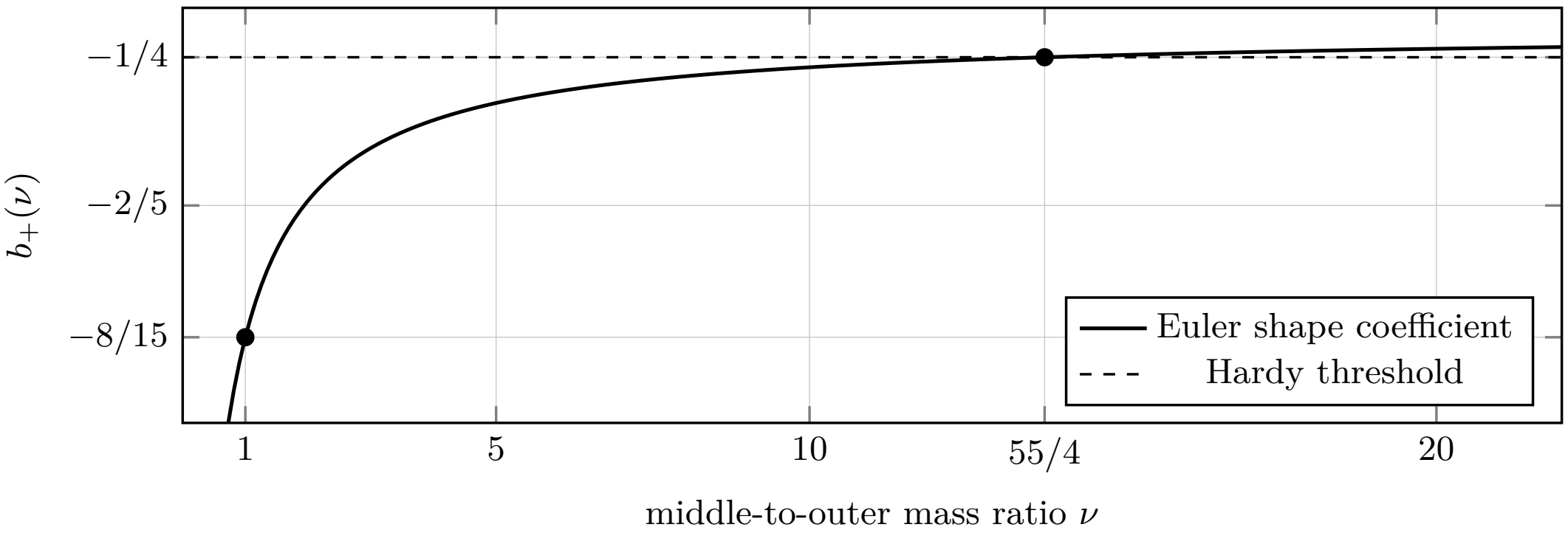
\begin{figure}[tb]
\centering
\begin{tikzpicture}
\begin{axis}[
width=.86\linewidth,
height=5.3cm,
xlabel={middle-to-outer mass ratio $\nu$},
ylabel={$b_+(\nu)$},
xmin=0,
xmax=22,
ymin=-.62,
ymax=-.2,
xtick={1,5,10,13.75,20},
xticklabels={$1$,$5$,$10$,$55/4$,$20$},
ytick={-.533333,-.4,-.25},
yticklabels={$-8/15$,$-2/5$,$-1/4$},
grid=major,
grid style={gray!45,line width=.25pt},
legend style={font=\small,at={(.98,.04)},anchor=south east}
]
\addplot[thick,black,domain=.02:22,samples=250]
{-2*(x+2)/(9*(x+.25))};
\addlegendentry{Euler shape coefficient}
\addplot[black,dashed,domain=0:22] {-.25};
\addlegendentry{Hardy threshold}
\addplot[only marks,mark=*,black]
coordinates {(1,-.5333333333)(13.75,-.25)};
\end{axis}
\end{tikzpicture}
\caption{The symmetric Euler transverse shape coefficient $b_+(\nu)$ (clipped
below the displayed vertical range): supercritical for $0<\nu<55/4$, critical
at $\nu=55/4$, and negative yet strictly subcritical for $\nu>55/4$.}
\label{fig:mass}
\end{figure}

The middle mass ratio controls which side of the Hardy threshold
the transverse shape coefficient lies on (Figures~\ref{fig:unequal-euler}
and~\ref{fig:mass}).

\begin{proposition}[Symmetric-mass Euler threshold]
\label{prop:mass-family}
For the symmetric Euler family $(m,\nu m,m)$, the longitudinal Bessel
coefficients are $\frac49, \qquad \frac{4(\nu+2)}{9(\nu+1/4)},$ while in every transverse spatial direction the coefficients are $-\frac29, \qquad b_+(\nu) = -\frac{2(\nu+2)}{9(\nu+1/4)}.$ Thus the last two coefficients each have multiplicity $d-1$, and
\begin{equation}\label{eq:mass-threshold}
\begin{cases}
0<\nu<55/4
&
\Longrightarrow b_+(\nu)<-1/4,
\\[3pt]
\nu=55/4
&
\Longrightarrow b_+(\nu)=-1/4,
\\[3pt]
\nu>55/4
&
\Longrightarrow b_+(\nu)>-1/4.
\end{cases}
\end{equation}
For $0<\nu<55/4$, the logarithmic density of this cluster is
\begin{equation}\label{eq:mass-density}
\mathcal D_\nu
=
\frac{d-1}{\pi}
\sqrt{\frac{55-4\nu}{144(\nu+1/4)}}.
\end{equation}
\end{proposition}

\begin{proof}
{In each transverse spatial direction the Hessian is $-L_w$, so its
mass-normalized eigenvalues are $-\ell_-$ and $-\ell_+$. In the
longitudinal direction the pair-Hessian radial factor is $2$, so the
corresponding eigenvalues are $2\ell_-$ and $2\ell_+$.} Multiplication
by $2/(9U_0)$ gives
\[
\frac49,\qquad
\frac{4(\nu+2)}{9(\nu+1/4)},\qquad
-\frac29,\qquad
-\frac{2(\nu+2)}{9(\nu+1/4)}.
\]
Moreover,
\begin{align*}
-b_+(\nu)-\frac14
&=
\frac{2(\nu+2)}{9(\nu+1/4)}-\frac14\\
&=
\frac{55-4\nu}{144(\nu+1/4)}.
\end{align*}
Since $\nu>0$, the denominator is positive. This proves
\eqref{eq:mass-threshold}. The coefficient $b_+(\nu)$ has multiplicity
$d-1$, so \Cref{thm:growth} gives \eqref{eq:mass-density}.
\end{proof}

The threshold $\nu=55/4$ is the classical spiral/non-spiral transition for
this symmetric Euler family \cite{Moeckel20}, appearing here directly in
mass-normalized Bessel coordinates for a partial triple embedded in a larger
system. At exact equality $\nu=55/4$, the strict threshold criteria of
\Cref{thm:main} do not classify general Newtonian partial collisions: while
the abstract scalar family in \Cref{prop:critical} realizes both zero and
infinite local index for the same critical coefficient $-1/4$, the exact
homothetic collapsing branch has Morse index zero by \Cref{thm:OP-homothetic},
and the next proposition realizes zero local index in a genuine non-homothetic
five-body partial collision.

\begin{proposition}[A critical Euler triple with two exterior masses]
\label{prop:tidal-euler}
Let $S,R_0>0$. There exists a Newtonian five-body solution in $\R^3$ with
an isolated one-sided triple collision at $T$. The colliding masses
$1,55/4,1$ form a symmetric Euler configuration. The two exterior masses
have mass $S$ and limiting positions $\pm R_0 e_1$.
Write $x=T-t$, let $H=M^{-1/2}D^2U(q)M^{-1/2}$ on the mass-normalized
centre-of-mass space, and let $P$ be the orthogonal projection onto
the two critical transverse bending directions. The solution can be
chosen so that
\begin{equation}\label{eq:tidal-euler-critical}
 \left.P(x^2 H)P\right|_{\operatorname{ran} P}
 =\left(-\frac14-\frac{5S}{4R_0^3}x^2+o(x^2)\right)I_2 .
\end{equation}
The compact-support Morse index on $(T-\varepsilon,T)$ is zero for all
sufficiently small $\varepsilon>0$, with all spatial centre-of-mass
variations allowed.
\end{proposition}

\begin{proof}
Use $x=T-t$ as ejection time, so that primes below denote derivatives
with respect to $x$. Time reversal preserves Newton's equations.
Put $m=55/4$ and $k=m+1/4=14$. We construct the orbit in the
reflection-invariant collinear subspace. We return to the full spatial
variation space when computing its index.

\smallskip\noindent\emph{Construction of the collision orbit.}
The inner positions are $-r,0,r$ and the exterior positions are $-R,R$
on the $e_1$-axis. The mass at $r$ is attracted by the two other inner
masses with acceleration $-m/r^2-1/(2r)^2=-k/r^2$. Summing the remaining
pair forces gives
\begin{align*}
 r''&=-k/r^2+F(r,R),&
 F(r,R)&=S\big[(R-r)^{-2}-(R+r)^{-2}\big],\\
 R''&=G(r,R),&
 G(r,R)&=-(m+S/4)R^{-2}-(R-r)^{-2}-(R+r)^{-2}.
\end{align*}
Introduce the internal radial energy $h=(r')^2/2-k/r$. It satisfies
$h'=r'F$, so the exterior forces change this energy along the orbit.
To prescribe its limit at collision, set $r=u^2$, $x_\sigma=u^2$,
$p=u_\sigma$ and $V=R'$. In these variables solve
\[
 u_\sigma=p,\qquad p_\sigma=(hu+u^3 F)/2,\qquad h_\sigma=2upF,
 \qquad R_\sigma=u^2 V,\qquad V_\sigma=u^2 G,
\]
where $F,G$ are evaluated at $(u^2,R)$. Take
$u(0)=x(0)=0$, $p(0)=\sqrt{k/2}$, $R(0)=R_0$ and $V(0)$ finite.
We choose $h(0)=0$ to isolate the first correction caused by the
exterior masses. The regular system is analytic at these data and
preserves $2p^2-k-hu^2=0$, as differentiation shows.
For small $\sigma>0$, $u>0$, $x_\sigma>0$ and $0<u^2<R$.
It follows that $r'=2p/u$ and $r''=-k/r^2+F$; the last two
equations recover $R''=G$. Thus the original five bodies follow a
Newtonian orbit with just the prescribed triple collision at the endpoint.

\smallskip\noindent\emph{The first correction to the physical radius.}
Along the outgoing branch we can use $r$ as the independent variable.
Writing $f=4S/R_0^3$, we have
\[
 F(r,R)=\frac{4SRr}{(R^2-r^2)^2}=fr+o(r),\qquad
 \frac{\dd h}{\dd r}=F,\qquad h(r)=\frac f2r^2+o(r^2).
\]
Hence $(1+h(v)v/k)^{-1/2}=1-fv^3/(4k)+o(v^3)$. Using $r'>0$ and
integrating the energy identity now gives
\[
 x=\int_0^r\sqrt{\frac{v}{2k}}\left(1+\frac{v h(v)}{k}\right)^{-1/2}\dd v
   =\frac{2r^{3/2}}{3\sqrt{2k}}\left(1-\frac{f}{12k}r^3+o(r^3)\right).
\]
To invert this relation let $r_*=A x^{2/3}$, $A^3=9k/2$. Raising it
to the power $2/3$ gives $r_*=r(1-fr^3/(18k)+o(r^3))$. Since
$r/r_*\to1$ and $r_*^3=(9k/2)x^2$, substitution yields
\[
 r=r_*\left(1+\frac{f}{18k}r_*^3+o(r_*^3)\right)
   =A x^{2/3}\left(1+\frac f4 x^2+o(x^2)\right).
\]

\smallskip\noindent\emph{The two contributions on the bending space.}
Write $H=H_{\rm int}+H_{\rm ext}$ according to whether both endpoints
of a pair belong to the inner triple. In physical displacement coordinates
the bending vectors are
$\eta=(n,-2n/m,n,0,0)$, $n\perp e_1$, in the order
$(-r,0,r,-R,R)$. Their mass-normalized representatives $M^{1/2}\eta$
span $\operatorname{ran}P$. The inner transverse eigenvalue on this
space is $-(m+2)/r^3$, by the pair Laplacian computed above.
Since $(m+2)/A^3=1/4$, its scaled value is
\[
 -\frac{(m+2)x^2}{r^3}
 =-\frac14\left(1+\frac f4x^2+o(x^2)\right)^{-3}
 =-\frac14+\frac{3f}{16}x^2+o(x^2).
\]
For the direct exterior contribution, each inner displacement is
perpendicular to each inner--exterior separation vector. The transverse
pair Hessian therefore gives, with $\|\eta\|_M^2=\sum_i m_i|\eta_i|^2$,
\[
 D^2 U_{\rm ext}(q)[\eta,\eta]
 =-S\sum_{i=1}^{3}m_i|\eta_i|^2
       \left(\frac{1}{|q_i-Re_1|^3}+\frac{1}{|q_i+Re_1|^3}\right)
 =\left(-\frac{2S}{R_0^3}+o(1)\right)\|\eta\|_M^2 .
\]
The error is uniform on the unit bending sphere. Thus the exterior
contribution to the scaled compression is $-(f/2)x^2 I_2+o(x^2)$.
Adding it to the internal correction gives
$3f/16-f/2=-5f/16=-5S/(4R_0^3)$, as asserted in
\eqref{eq:tidal-euler-critical}.

\smallskip\noindent\emph{The index on all spatial variations.}
The preceding compression computes the tidal coefficient. To determine
the index we estimate the entire matrix, including the off-diagonal
coupling to the exterior variables. The inner shape and its axis are
fixed, so $H_{\rm int}=r^{-3}B_*$ for a constant matrix $B_*$ extended
by zero on the exterior variables. All exterior pair Hessians remain
bounded. The radius expansion therefore gives in operator norm
\[
 x^2H=B_0+O(x^2),\qquad B_0=B_*/A^3.
\]
On the twelve-dimensional spatial centre-of-mass space, the internal
eigenvalues of $B_0$ are $4/9,1/2$ longitudinally and
$-2/9,-1/4$ in each of the two transverse directions. The six remaining
eigenvalues are zero. In particular $B_0+I/4\geq0$ on the full space.

Set $s=\log(\ell/x)$ and $W=\sqrt{x}\,v(s)$ in the mass-normalized
physical form. For a compactly supported test on $s>s_0$, integration
of the kinetic cross term gives
\[
 Q[W]=\int_{s_0}^{\infty}
 \left(|v'|^2+\ip{v}{(x^2H+I/4)v}\right)\dd s
 \ \geq\ \int_{s_0}^{\infty}(|v'|^2-Ce^{-2s}|v|^2)\dd s.
\]
The full matrix error thus decays exponentially in logarithmic time. Since $v(s_0)=0$,
$|v(s)|^2\leq(s-s_0)\int_{s_0}^{\infty}|v'|^2\dd s$.
Integrating against $e^{-2s}$ and using
$\int_{s_0}^{\infty}(s-s_0)e^{-2s}\dd s=e^{-2s_0}/4$ yields
\[
 Q[W]\geq \left(1-\frac{C}{4}e^{-2s_0}\right)
                  \int_{s_0}^{\infty}|v'|^2\dd s .
\]
The factor is positive for sufficiently large $s_0$. This proves the
zero-index assertion for the complete one-sided form.
\end{proof}

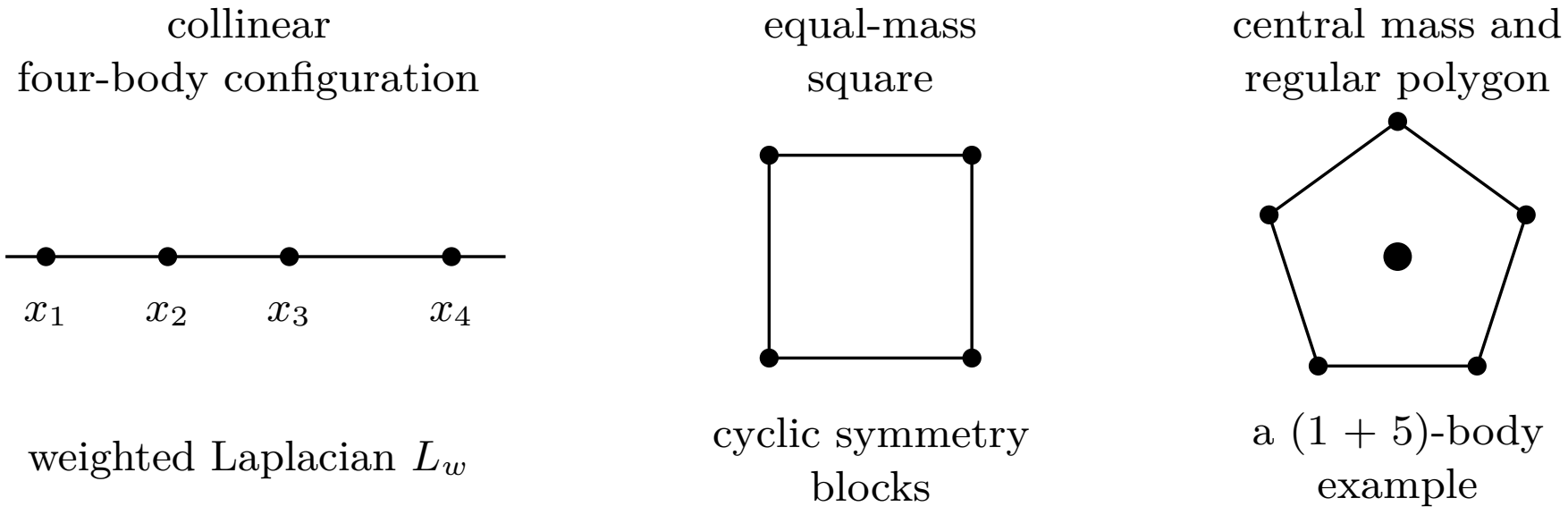
\begin{figure}[!htbp]
\centering

\begin{tikzpicture}[>=Stealth]
 \begin{scope}[shift={(0,0)}]
  \node[align=center,text width=3.7cm] at (1.5,1.5){collinear\\four-body configuration};
  \draw (-.3,0)--(3.4,0);
  \foreach \x/\i in {0/1,.9/2,1.8/3,3/4}{\fill (\x,0) circle (2pt);\node[below=6pt] at (\x,0){$x_{\i}$};}
  \node at (1.5,-1.5){weighted Laplacian $L_w$};
 \end{scope}
 \begin{scope}[shift={(6.1,0)}]
  \node[align=center,text width=3cm] at (0,1.5){equal-mass\\square};
  \draw (-.75,-.75)--(.75,-.75)--(.75,.75)--(-.75,.75)--cycle;
  \foreach \x in {-.75,.75}{\foreach \y in {-.75,.75}{\fill (\x,\y) circle (2pt);}}
  \node[align=center,text width=3cm] at (0,-1.5){cyclic symmetry\\blocks};
 \end{scope}
 \begin{scope}[shift={(10,0)}]
  \node[align=center,text width=3.4cm] at (0,1.5){central mass and\\regular polygon};
  \draw (90:1)--(162:1)--(234:1)--(306:1)--(18:1)--cycle;
  \foreach \a in {90,162,234,306,18}{\fill (\a:1) circle (2pt);}
  \fill (0,0) circle (3pt);
  \node[align=center,text width=3.2cm] at (0,-1.5){a $(1+5)$-body\\example};
 \end{scope}
\end{tikzpicture}
\caption{Classical central-configuration families discussed in Remark~\ref{rem:further-cc-families}: collinear Moulton configurations, the equal-mass square with a central mass, and regular polygons with a central mass, whose spectra reduce via weighted graph Laplacians or discrete Fourier symmetry.}
\label{fig:classical-families}
\end{figure}

\begin{remark}[Further classical families with finite-dimensional reduction]
\label{rem:further-cc-families}
The preceding three-body configurations can be diagonalized completely.
Several larger classical families (Figure~\ref{fig:classical-families})
reduce in the same way to explicit
finite-dimensional spectral problems, although closed formulas for all
eigenvalues are generally unavailable.

For a collinear central configuration $x_1<\cdots<x_N$, define the
weighted graph Laplacian
\[
(L_wv)_i
=
\sum_{j\neq i}
\frac{m_im_j}{|x_i-x_j|^3}(v_i-v_j).
\]
For each spatial direction transverse to the collinear configuration,
the Hessian is $-L_w$, whereas the longitudinal Hessian is $2L_w$.
The translation vector is removed by the centre-of-mass constraint.
After mass normalization, the relevant eigenvalues are those of the
generalized problem $L_wv=\lambda Mv$ on the internal mass space. The corresponding Bessel coefficients are
obtained by multiplication by $-2/(9U_0)$ in transverse directions and
$4/(9U_0)$ in the longitudinal direction. Moulton's theorem
\cite{Moulton10} provides, for every ordering of positive masses, the
corresponding collinear central configuration up to the usual
normalizations.

For equal masses at the vertices of a regular polygon, the combined
action of cyclic label permutation and planar rotation fixes the
configuration. Hence the mass-normalized Hessian commutes with the
cyclic representation. The discrete Fourier transform decomposes the
planar Hessian into finite real Fourier blocks, of dimension at most
four before the trivial translation directions are removed. The same
principle applies to a central mass together with a regular equal-mass
$n$-gon; explicit block formulas for the $(1+n)$-gon family are
developed, for example, in \cite{HLO20}.

Once these finite block spectra have been computed,
\Cref{thm:OP-homothetic} gives the zero/infinite alternative for an
exact homothetic collapsing branch, while the cluster theorems of the
present paper apply the same spectral data to a partial collision
embedded in a larger configuration.

The point is the finite-dimensional reduction, not a universal sign
claim. We do not assert that all Moulton, polygonal, or $(1+n)$-gon
configurations lie on the same side of the Hardy threshold. Their
behaviour must be determined from the corresponding finite spectral
data. General Morse-theoretic information on central configurations can
be found in \cite{Pacella87}.
\end{remark}

\subsection{Simultaneous clusters and what the examples imply}

\begin{figure}[!htbp]
\centering

\begin{tikzpicture}[>=Stealth]
 \begin{scope}[shift={(0,0)}]
  \node[align=center,text width=4.2cm] at (1.35,1.5){binary--binary};
  \foreach \x in {0,.8,2,2.8}{\fill (\x,0) circle (2pt);}
  \draw[dashed] (.4,0) ellipse (.65 and .6);\draw[dashed] (2.4,0) ellipse (.65 and .6);
  \node at (1.35,-1.15){zero Bessel density};
  \node[align=center,text width=4.2cm] at (1.35,-2.1){two binary profile costs\\in $\R^3$};
 \end{scope}
 \begin{scope}[shift={(4.7,0)}]
  \node[align=center,text width=4.2cm] at (1.3,1.5){Euler triple\\+ singleton};
  \draw[thin] (0,0)--(1.6,0);
  \foreach \x in {0,.8,1.6}{\fill (\x,0) circle (2pt);}
  \draw[dashed] (.8,0) ellipse (1.05 and .6);\fill (2.65,.5) circle (2pt);
  \node[align=center,text width=3.8cm] at (1.3,-1.15){equal masses:\\supercritical};
  \node[align=center,text width=4.2cm] at (1.3,-2.1){infinite limiting index};
 \end{scope}
 \begin{scope}[shift={(9.2,0)}]
  \node[align=center,text width=4.2cm] at (1,1.5){Lagrange triple\\+ singleton};
  \draw (0,-.25)--(1,-.25)--(.5,.62)--cycle;
  \foreach \x/\y in {0/-.25,1/-.25,.5/.62}{\fill (\x,\y) circle (2pt);}
  \draw[dashed] (.5,.1) ellipse (.85 and .8);\fill (2.3,.45) circle (2pt);
  \node[align=center,text width=3.8cm] at (1,-1.15){equal masses:\\subcritical};
  \node[align=center,text width=4.2cm] at (1,-2.1){no local Bessel\\obstruction};
 \end{scope}
\end{tikzpicture}
\caption{Three partial-collision patterns in the four-body problem, contrasting the supercritical equal-mass Euler triple, the strictly subcritical Lagrange triple, and simultaneous binary clusters whose index cost appears at the regularization scale.}
\label{fig:four-body}
\end{figure}
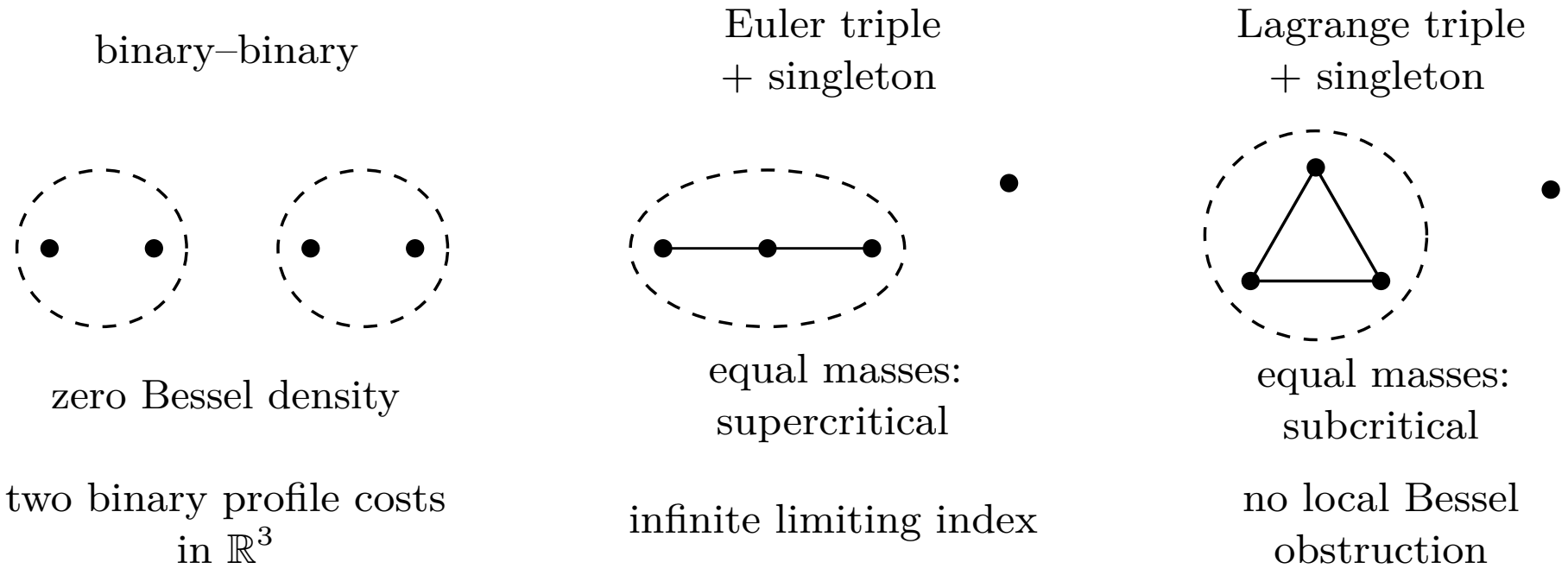

Figure~\ref{fig:four-body} compares three partial-collision patterns in the
four-body problem. Suppose that $r$ separated equal-mass Euler triples collapse at distinct
spatial points at the same collision time, and that every other cluster
is strictly subcritical. Since the singular matrix is the direct sum of
the cluster matrices and the external interaction is bounded,
\Cref{thm:growth} gives $\mathcal D = \frac{r(d-1)}{\pi}\sqrt{\frac{17}{60}}.$ For a mixture of symmetric Euler triples $(m,\nu m,m)$ with
$0<\nu<55/4$, one sums the individual contributions
\eqref{eq:mass-density}.

Binary clusters satisfy $\mathcal D(B_{\rm bin})=0$ because all their Bessel coefficients lie above $-1/4$. This does not
mean that binary collisions have zero cost in a regularization index:
the concentrated Tanaka--Yu directions occur on a different scale, as
explained in \Cref{sec:variational}.

\begin{center}
\small
\begin{tabular}{@{}>{\raggedright\arraybackslash}p{.30\linewidth}>{\raggedright\arraybackslash}p{.22\linewidth}>{\raggedright\arraybackslash}p{.39\linewidth}@{}}
\toprule
Cluster & Smallest Bessel coefficient & Conclusion\\
\midrule
Binary, arbitrary masses
& $-2/9$ &
Strictly subcritical; the second variation is coercive sufficiently
close to the collision. No Bessel supercritical obstruction.
\\[5pt]
Equal-mass Euler triple
& $-8/15$ &
Supercritical. Infinite compact-support index for $d\ge2$.
\\[5pt]
Symmetric Euler triple $(m,\nu m,m)$
& $-\frac{2(\nu+2)}{9(\nu+1/4)}$ &
Supercritical and infinite index for $0<\nu<55/4$.
\\[8pt]
Critical symmetric Euler triple, $\nu=55/4$
& $-1/4$ &
Not classified in general by the strict threshold criteria of \Cref{thm:main};
abstract scalar models realize both $0$ and $+\infty$ (\Cref{prop:critical}).\par\smallskip
Zero index holds on the exact homothetic collapsing branch
(\Cref{thm:OP-homothetic}) and on a sufficiently short collision
tail in the Newtonian five-body example (Proposition~\ref{prop:tidal-euler}).
\\
\bottomrule
\end{tabular}
\normalsize
\end{center}

These examples do not by themselves produce a global collision-free
existence theorem. Such a conclusion requires a classification of all
collision patterns allowed by the variational construction and an upper
bound for the same admissible Morse index. In particular,
\Cref{cor:combined,thm:additive-binary} combine the present
multiple-cluster obstruction with the binary approximation-index
estimate. Higher-order strictly subcritical clusters remain outside
that binary argument, and in dimension two the Tanaka--Yu transverse
binary estimate gives no positive cost.

\section{Scalar Bessel domains and endpoint conventions}\label{app:technical}
\phantomsection\label{app:domains}

We summarize the exact scalar Bessel model from \cite[Section~8]{HPW} and
\cite{Zettl}, noting that the two classical thresholds play distinct roles:
$-1/4$ governs semiboundedness and logarithmic oscillation, whereas $3/4$
governs the limit-point/limit-circle classification. For
$L_b=-\mathrm d^2/\mathrm dx^2+b/x^2$ on $(0,\varepsilon)$, the homogeneous
solutions ($L_b u=0$) are
\[
\begin{array}{c|c}
b>-1/4 & x^{1/2+\nu},\ x^{1/2-\nu},\quad \nu=\sqrt{b+1/4}\\[3pt]
b=-1/4 & x^{1/2},\ x^{1/2}\log x\\[3pt]
b<-1/4 & x^{1/2}\cos(\kappa\log x),\ x^{1/2}\sin(\kappa\log x),
\quad\kappa=\sqrt{-b-1/4}.
\end{array}
\]
Because the smaller branch in the first row belongs to $L^2(0,\varepsilon)$
precisely when $\nu<1$ while both branches in the remaining rows are square
integrable, the singular endpoint $x=0$ is limit-circle for $b<3/4$ and
limit-point for $b\ge3/4$; in particular, the binary coefficients $-2/9$ and
$4/9$ (corresponding to $\nu=1/6$ and $5/6$) are both limit-circle. When
$b>-1/4$, Hardy's inequality identifies the Friedrichs form domain with
$H_0^1(0,\varepsilon)$ and selects the principal branch $x^{1/2+\nu}$, whereas
the non-principal branch fails to belong to $H_0^1$ (including the constant
branch at $b=0$, which has nonzero trace).

At the critical value $b=-1/4$ the $H_0^1$-coercive Hardy margin disappears
and the closed form domain requires separate analysis, while for $b<-1/4$ any
negative test function $u$ and its dilates $u_h(x)=u(x/h)$ satisfy
\[
\frac{q_b[u_h]}{\|u_h\|_{L^2}^2}
=h^{-2}\frac{q_b[u]}{\|u\|_{L^2}^2}\longrightarrow-\infty,
\]
so the quadratic form is not semibounded and admits no Friedrichs realization
(for other selfadjoint realizations in the supercritical regime, see
\cite[Theorem~8.7]{HPW}).

The minimal operator is the graph closure of $L_b$ on $C_c^\infty(0,\varepsilon)$
and the maximal domain is
$D(L_{b,\max})=\{u\in L^2:u,u'\in AC_{\rm loc}(0,\varepsilon),\ L_bu\in L^2\}$,
with endpoint limits of the Wronskian $[u,v]=u'\overline v-u\overline{v'}$
matching the $(p,q)$ symplectic form \eqref{eq:omega} so that
$\langle u,Lv\rangle-\langle Lu,v\rangle=[u,v](\varepsilon)-[u,v](0)$
whenever the endpoint limits exist. Selfadjoint boundary conditions correspond
to Lagrangian subspaces of the boundary quotient \cite[Sections~2--4]{HPW};
throughout this paper, finite-index singular realizations use the subcritical
Friedrichs condition and regular truncations use Dirichlet conditions, while
\Cref{sec:maslov} records the boundary correction for other realizations.

\end{document}